\documentclass[12pt]{article}

\usepackage{amssymb}
\usepackage[T1]{fontenc}
\usepackage{amsfonts,amsmath,amsthm,mathtools}
\usepackage[margin=28mm]{geometry}
\usepackage{lmodern,microtype}
\usepackage[hidelinks]{hyperref}
\allowdisplaybreaks[1]
\def\IR{{\mathbb R}}

\def\IK{{\mathbb K}}
\def\IZ{{\mathbb Z}}

\newcommand{\Teich}{\mathcal T_g}
\newcommand{\Mod}{\operatorname{Mod}_g}

\newcommand{\Q}{\mathcal Q}

\newcommand{\cF}{\mathcal F}

\DeclareMathOperator{\loc}{loc}
\DeclareMathOperator{\id}{id}
\DeclareMathOperator{\Ext}{Ext}
\DeclareMathOperator{\Area}{Area}
\DeclareMathOperator{\sys}{sys}
\DeclareMathOperator{\midp}{mid}

\newtheorem{theorem}{Theorem}[section]
\newtheorem{lemma}[theorem]{Lemma}
\newtheorem{corollary}[theorem]{Corollary}
\newtheorem{proposition}[theorem]{Proposition}
\newtheorem{conjecture}[theorem]{Conjecture}

\theoremstyle{definition}

\newtheorem{remark}[theorem]{Remark}

\numberwithin{equation}{section}
 
\title{From harmonic maps to Teichm\"uller maps:\\
optimal metrics for mean distortion}
\author{Gaven Martin \& Cong Yao\thanks{\tiny
Work of both authors partially supported by the New Zealand Marsden Fund. C. Yao is partially supported by  the Young Scientist Program of the Ministry of Science and Technology of China (No. 2021YFA1002200), the National Natural Science Foundation of China (No. 12401096, No. 12101362), the Natural Science Foundation of Shandong Province (No. ZR2024QA035, No. ZR2022YQ01), the Fundamental Research Funds for the Central Universities.
\newline
Institute for Advanced Study,
Massey University,  Auckland,
New Zealand.
\newline
email: g.j.martin@massey.ac.nz  \newline
Research Center for Mathematics and Interdisciplinary Sciences, Shandong University, 266237, Qingdao and Frontiers Science Center for Nonlinear Expectations, Ministry of Education, P. R. China. \newline
email:  c.yao@sdu.edu.cn
\newline
\textbf{Keywords.} Teichm\"uller theory, quasiconformal,  finite distortion, extremal mappings, harmonic maps, extremal length, calculus of variations
\newline
\textbf{MSC Subject.}  30C62 30F60 31A05 32G15 49J10 58E20 } }
\date{}
\begin{document}
\maketitle
\begin{abstract}
For marked closed hyperbolic surfaces $X,Y$ and $1\leq p<\infty$, let
$E_p(X,Y)$ be the least $L^p$ norm of the distortion of a homeomorphism
$Y\to X$ in the marked class (Ahlfors' problem). We prove that Ahlfors'
problem is dual to the problem of Gerstenhaber and Rauch: $E_p$ is the
maximum, over conformal metrics on $Y$ whose density has unit $L^{p'}$
norm, $p'=p/(p-1)$ with $p'=\infty$ at $p=1$, of the least Dirichlet
energy of maps $X\to Y$.
There is no duality gap, and the saddle point is unique and smooth: the
optimal metric $\widehat\sigma_p$ is an explicit conformal rescaling of
the hyperbolic metric, the inverse $h_p$ of the $L^p$ minimiser is the
harmonic map for it, and its Hopf differential is the normalised
Ahlfors--Hopf differential $\Psi_p$. Letting $p\to\infty$ gives the
Gerstenhaber--Rauch principle with an explicit smooth maximising
family. For $X\ne Y$, these metrics converge to the terminal
Teichm\"uller flat metric, with an explicit first curvature correction
that changes sign near every zero. Relative entropy determines the
$1/p$ correction to the area-normalised root energy; the
area-normalised Gerstenhaber--Rauch values converge with error
$o(1/p)$.

Several consequences follow. The map $Y\mapsto\Psi_p(X,Y)$ is a
homeomorphism of Teichm\"uller space onto $Q(X)$ for every
$p\in[1,\infty]$, a diffeomorphism for finite $p$, jointly continuous in
$(p,X,Y)$; these coordinates interpolate between Wolf's harmonic
coordinates and Teichm\"uller's. The energy satisfies
$d_XE_p=-4\Psi_p$ and a support inequality by extremal length functions,
from which $1/E_p(\,\cdot\,,Y)$ is plurisuperharmonic on Teichm\"uller
space for every $p\in[1,\infty]$, strictly so at every finite exponent.
A collar inequality bounds hyperbolic
lengths on $Y$ below by a power of $1/E_p$, sharply. For any two
surfaces, $X\mapsto E_p(X,Y_1)+E_p(X,Y_2)$ has a unique critical point,
nondegenerate and smoothly dependent on the data at finite exponents.
This gives canonical diffeomorphisms $Y_1\to Y_2$ for finite $p$, beginning
with the minimal Lagrangian map of Schoen and Labourie at $p=1$ and
converging to the Teichm\"uller map as $p\to\infty$, and a homeomorphism
$T^*\Teich\to\Teich\times\Teich$ for every $p$, a diffeomorphism for
finite $p$.
\end{abstract}

\section{Introduction}\label{sec:intro}
In 1953 Ahlfors \cite{Ah} proposed to reach Teichm\"uller's theorem by
minimising the $L^p$ mean of the distortion of a homeomorphism between
two Riemann surfaces and letting $p\to\infty$. A year later
Gerstenhaber and Rauch \cite{GR} proposed a different variational
route: fix a conformal metric on the target surface, minimise the
Dirichlet energy over maps into it, and then maximise over all
conformal metrics of unit area. The value of this max--min problem
should be the extremal distortion, and the extremal should be the
Teichm\"uller map. For closed surfaces, Ahlfors' problem was solved in
Part I \cite{MYI}: for every $1\leq p<\infty$ there is a unique
minimiser, it is a smooth diffeomorphism, and the minimisers converge
to the Teichm\"uller map. For the Gerstenhaber--Rauch principle see
Reich \cite{Reich}, Kuwert \cite{Kuwert} and Mese \cite{Mese}.

The theme of this paper is that these two programmes are the two
sides of a single saddle-point problem, at every finite exponent. Ahlfors'
$L^p$ problem is the Gerstenhaber--Rauch problem in which the area
constraint on the metric is replaced by an $L^{p'}$ constraint on its
density, $p'=p/(p-1)$. There is no duality gap, the saddle point is
unique, and it is smooth. The optimal metric is an explicit conformal
rescaling $\widehat\sigma_p$ of the hyperbolic metric of the target,
the inverse of the $L^p$ minimiser is the harmonic map for it, and
the Hopf differential of that harmonic map is the Ahlfors--Hopf
differential of Part I in a natural normalisation. As $p$ runs from
$1$ to $\infty$, for a fixed nonconformal pair, the optimal metrics
deform the hyperbolic metric into the singular flat metric of the
terminal Teichm\"uller differential,
and the harmonic maps deform the harmonic diffeomorphism between the
two hyperbolic surfaces into the Teichm\"uller map.
Three classical structures attached to harmonic maps and to
Teichm\"uller maps are thereby joined by a one-parameter family:
Wolf's harmonic coordinates and Teichm\"uller's coordinates on
Teichm\"uller space; the plurisubharmonic energy function of Tromba
and the plurisubharmonic function $\cosh(2d_T)$; and the minimal
Lagrangian map of Schoen and Labourie and the Teichm\"uller map
between two surfaces.

Pan and Wolf \cite{PW} obtain harmonic-to-Teichm\"uller limits of rays
and disks by letting conformal structures diverge along harmonic-map
rays; their discussion in Section~1.8 also relates those limits to
Gerstenhaber--Rauch. Here the pair $(X,Y)$ is fixed while the
distortion exponent varies, and the target density is selected by a
finite-exponent max--min problem. Once Part I supplies the smooth
diffeomorphism, the classical minimisation theorem of Coron and
H\'elein \cite[Theorem~3$'$]{CH} and H\"older's
inequality explain the saddle point. Our comparison across source
surfaces retains a positive conformal remainder; it gives strict
plurisubharmonicity and nondegeneracy of the midpoint. We now describe
the results.

\subsection{The \texorpdfstring{$L^p$}{Lp} problem and the normalised differential}
Let $F$ be a closed oriented surface of genus $g\geq2$, and let
$\Teich$ denote its Teichm\"uller space. All hyperbolic metrics have
curvature $-1$, and their common area is
\[
 A=4\pi(g-1).
\]
Points of $\Teich$ are marked surfaces. Maps between them are taken in
the homotopy class prescribed by the markings. Write
\[
 Q(X)=H^0(X,K_X^2),\qquad
 \Q=\{(X,q):X\in\Teich,\ q\in Q(X)\}=T^*\Teich.
\]
The complex dimension of each fibre is $3g-3$. For
$q=\varphi(z)\,dz^2$, set $\|q\|_1=\int_X|\varphi(z)|\,dA_z$.
This norm is invariant under conformal changes of coordinate.

We use the closed-surface theorems of Part I \cite{MYI}; no assertion
about punctured surfaces is needed here. For $1\leq p<\infty$, let
\[
 f_p:Y\longrightarrow X,\qquad h_p=f_p^{-1}:X\longrightarrow Y
\]
be the unique forward minimiser and its inverse. Thus
\begin{equation}\label{eq:energy}
 G_p=G_p(X,Y)
 =\min_{f:Y\to X}\int_Y\IK_f^p\,d\sigma_Y,
 \qquad
 \IK_f=\frac{|f_z|^2+|f_{\bar z}|^2}
 {|f_z|^2-|f_{\bar z}|^2}.
\end{equation}
The competitors are orientation-preserving Sobolev homeomorphisms of
finite distortion in the marked homotopy class. Part I proves that
$f_p,h_p$ are smooth diffeomorphisms. We write
\begin{equation}\label{eq:root-energy}
 E_p(X,Y)=G_p(X,Y)^{1/p}=\min_{f:Y\to X}\|\IK_f\|_{L^p(Y,\sigma_Y)},
 \qquad
 R_p(X,Y)=A^{-1/p}E_p(X,Y),
\end{equation}
for the root energy and its area-normalised form. Thus $R_p\geq1$ is
the $L^p$ mean of the distortion of the minimiser for the probability
measure $\sigma_Y/A$, and $p\mapsto R_p$ is nondecreasing \cite{MYI}.
The inverse $h_p$ has holomorphic Ahlfors--Hopf differential
\begin{equation}\label{eq:AH}
 \Theta_p(X,Y)=
 p\IK_{h_p}^{p-1}\rho_Y(h_p)(h_p)_z
            \overline{(h_p)_{\bar z}}\,dz^2\in Q(X),
 \qquad d\sigma_Y=\rho_Y\,dA.
\end{equation}
In particular, at $p=1$ the inverse $h_1$ is the harmonic
diffeomorphism from $X$ to $Y$, and $\Theta_1$ is its Hopf differential.

Our normalisation is
\begin{equation}\label{eq:Psi}
 \boxed{\displaystyle
 \Psi_p(X,Y)=\frac{\Theta_p(X,Y)}
                    {pG_p(X,Y)^{\,1-1/p}}.}
\end{equation}
The denominator is positive, including when $X=Y$. The differential
vanishes precisely on this diagonal. Notice that $\Psi_1=\Theta_1$.
The normalisation preserves phase as well as size; it does not pass
to complex projective space.

Let $h_T:X\to Y$ be the marked Teichm\"uller extremal. When $X\ne Y$,
write
\[
 \mu_{h_T}=k\frac{\overline{\Phi_T}}{|\Phi_T|},\qquad
 \|\Phi_T\|_1=1,\qquad 0<k<1.
\]
The usual maximal quasiconformal dilatation and our distortion are
\begin{equation}\label{eq:Teich-data}
 K_{\rm qc}=e^{2d_T(X,Y)},\qquad
 M=M(X,Y)=\frac{K_{\rm qc}+K_{\rm qc}^{-1}}2
         =\cosh(2d_T(X,Y)).
\end{equation}
Define
\begin{equation}\label{eq:Psi-infty}
 \Psi_\infty(X,Y)=
 \begin{cases}
 \displaystyle\frac12\sqrt{M(X,Y)^2-1}\,\Phi_T(X,Y),
       &X\ne Y,\\[4pt]
 0,&X=Y.
 \end{cases}
\end{equation}
The coefficient in the first line is
$\frac12\sinh(2d_T)=k/(1-k^2)$.
Equip $[1,\infty]$ with its usual compact topology, for example using
$1/p$ as a coordinate.
We also put $E_\infty=R_\infty=M$.

\subsection{Coordinates}
\begin{theorem}[Joint continuity and coordinates]\label{thm:main}
The map
\[
 [1,\infty]\times\Teich\times\Teich\longrightarrow\Q,\qquad
 (p,X,Y)\longmapsto (X,\Psi_p(X,Y))
\]
is continuous. For finite $p$ it is real $C^\infty$, with one-sided
interpretation at $p=1$. Its convergence as $p\to\infty$ is uniform
on compact sets of pairs $(X,Y)$, in every spatial $C^k$ norm under
local smooth identifications of the quadratic-differential bundle.

For every $X\in\Teich$ and every $p\in[1,\infty]$,
\[
 \Psi_p^X:\Teich\longrightarrow Q(X),\qquad
 Y\longmapsto\Psi_p(X,Y),
\]
is a homeomorphism. For every finite $p$, its real differential
$D_Y\Psi_p^X$ is an isomorphism at every $Y$, including $Y=X$,
and $\Psi_p^X$ is a real $C^\infty$ diffeomorphism.
The map retaining the parameters,
\begin{equation}\label{eq:total-map}
 (p,X,Y)\longmapsto(p,X,\Psi_p(X,Y)),
\end{equation}
is a homeomorphism from $[1,\infty]\times\Teich\times\Teich$
onto $[1,\infty]\times\Q$.
Its restriction to $[1,\infty)\times\Teich\times\Teich$ is a
real $C^\infty$ diffeomorphism onto $[1,\infty)\times\Q$,
with smoothness up to the boundary $p=1$.
\end{theorem}

At $p=1$, the fibre statement is Wolf's theorem
\cite[Theorem 3.1]{Wolf}. At $p=\infty$, it is the classical
Teichm\"uller parametrisation followed by a radial homeomorphism.
The new finite-exponent injectivity argument is in
Section~\ref{sec:injectivity}; it compares the scalar curvature
equations of two targets across the zeros of their common
differential. The linearised argument in
Theorem~\ref{thm:nondegenerate} proves nondegeneracy without a
simple-zero assumption. Properness and the inverse-function theorem
then give the parameter-dependent inverse in \eqref{eq:total-map}.
The raw differentials $\Theta_p$ have no finite limit off the
diagonal: $\|\Theta_p\|_1^{1/p}\to M>1$. This is why the
normalisation \eqref{eq:Psi} is needed, and the next theorem explains
what it means.

\subsection{Duality}
For $1\leq p<\infty$ define a conformal metric on $Y$ by
\begin{equation}\label{eq:intro-metric}
 \widehat\sigma_p=\omega_p\sigma_Y,\qquad
 \omega_p=\frac{\IK_{f_p}^{\,p-1}}{E_p^{\,p-1}},
 \qquad\text{so that}\qquad
 \int_Y\omega_p^{p'}\,d\sigma_Y=1\quad(p>1).
\end{equation}
For a nonnegative bounded Borel function $\omega$ on $Y$ and a map
$H:X\to Y$ of class $W^{1,2}$ we write
\[
 D_{\omega\sigma_Y}(H)=\int_X\omega(H)\rho_Y(H)
 \bigl(|H_w|^2+|H_{\bar w}|^2\bigr)\,dA_w
\]
for the Dirichlet energy of $H$ into the conformal metric
$\omega\sigma_Y$, in the normalisation of Part I. If $g:Y\to X$ is a
diffeomorphism, then $D_{\omega\sigma_Y}(g^{-1})
=\int_Y\omega\,\IK_g\,d\sigma_Y$.

\begin{theorem}[Duality]\label{thm:intro-duality}
Let $1<p<\infty$ and $X,Y\in\Teich$. Let $\mathcal H_p$ be the class of
orientation-preserving homeomorphisms $g:Y\to X$ of finite distortion
in the marked class with $\IK_g\in L^p(\sigma_Y)$.
\begin{enumerate}
\item[\textup{(i)}] \textup{(Saddle point.)} For every
 $g\in\mathcal H_p$ and every measurable $\omega\geq0$ with
 $\|\omega\|_{L^{p'}(\sigma_Y)}\leq1$,
 \[
 \int_Y\omega\,\IK_{f_p}\,d\sigma_Y\ \leq\ E_p(X,Y)
 =\int_Y\omega_p\IK_{f_p}\,d\sigma_Y\ \leq\
 \int_Y\omega_p\IK_g\,d\sigma_Y .
 \]
 Equality holds on the left only for $\omega=\omega_p$, and on the
 right only for $g=f_p$.
\item[\textup{(ii)}] \textup{(No duality gap.)}
 \[
 E_p(X,Y)=\min_{g\in\mathcal H_p}\|\IK_g\|_{L^p(\sigma_Y)}
 =\max_{\substack{\omega\geq0\\\|\omega\|_{L^{p'}(\sigma_Y)}\leq1}}
 \ \inf_{g\in\mathcal H_p}
 \int_Y\omega\,\IK_g\,d\sigma_Y ,
 \]
 and $\omega_p$ is the only maximiser.
\item[\textup{(iii)}] \textup{(Harmonic maps.)} The map
 $h_p:X\to(Y,\widehat\sigma_p)$ is harmonic with Hopf differential
 $\Psi_p(X,Y)$, and it is the unique minimiser of the Dirichlet
 energy $D_{\widehat\sigma_p}$ among all continuous maps $X\to Y$ of
 class $W^{1,2}$ in the marked class. Its energy is $E_p(X,Y)$.
\item[\textup{(iv)}] \textup{(Dirichlet duality.)} If $\mathcal M(X,Y)$
 denotes the continuous $W^{1,2}$ maps in the marked class, then
 \[
 E_p(X,Y)=
 \max_{\substack{\omega\in C^\infty(Y),\ \omega>0\\
                  \|\omega\|_{L^{p'}(\sigma_Y)}=1}}
       \ \inf_{H\in\mathcal M(X,Y)}D_{\omega\sigma_Y}(H).
 \]
 The unique maximising density is $\omega_p$, and its unique
 minimising map is $h_p$.
\end{enumerate}
\end{theorem}

At $p=1$ the weight is $\omega_1\equiv1$ and the statement reduces to
the minimising property of the harmonic diffeomorphism. At
$p=\infty$ it is the Gerstenhaber--Rauch principle, which we recover
with additional information.

\begin{corollary}[The Gerstenhaber--Rauch principle]\label{cor:intro-GR}
For a bounded Borel function $\omega\geq0$ on $Y$ which is not almost
everywhere zero, let $\mathfrak r_X(\omega)$ be the infimum of
$\int_Y\omega\,\IK_g\,d\sigma_Y/\int_Y\omega\,d\sigma_Y$ over
quasiconformal homeomorphisms $g:Y\to X$ in the marked class. Then
\[
 R_p(X,Y)\ \leq\ \mathfrak r_X(\omega_p)\ \leq\
 \sup_\omega\mathfrak r_X(\omega)\ =\ M(X,Y)=\cosh(2d_T(X,Y)).
\]
The smooth metrics $\widehat\sigma_p$ are a maximising family. If
$X\ne Y$ they converge to the unit-area flat metric
$|\Phi_T^Y|=r_T\sigma_Y$ of the terminal Teichm\"uller differential on
$Y$, and
\[
 \log M-\log R_p=\frac{D_\infty}{p}+o\Bigl(\frac1p\Bigr),\qquad
 D_\infty=\int_Y r_T\log(A\,r_T)\,d\sigma_Y>0 .
\]
For the Gerstenhaber--Rauch values themselves,
\[
 0\leq\log M-\log\mathfrak r_X(\omega_p)=o(1/p).
\]
\end{corollary}

The number $D_\infty$ is the relative entropy of the flat area
measure $|\Phi_T^Y|$ with respect to normalised hyperbolic area.
The convergence of the metrics is smooth away from the zeros of
$\Phi_T^Y$ and holds in every $L^r$, $r<\infty$; see
Theorem~\ref{thm:flat-metric} and
Proposition~\ref{prop:bounded-density}. The curvature of
$\widehat\sigma_p$ is negative for $p$ near $1$, but
$(p-1)$ times the curvature converges to an explicit profile which
takes both signs in every neighbourhood of every terminal zero
(Theorem~\ref{thm:curvature-profile}). Thus the smooth optimal metrics
develop the cone points of the Gerstenhaber--Rauch extremal metric
through regions of positive curvature.

\subsection{The energy as a function of the source}
Here $T^*\Teich$ is identified with $\Q$ by the pairing
$\langle q,\mu\rangle=\operatorname{Re}\int_Xq\mu$. For a measured
foliation $\cF$ on the underlying surface, $\Ext_X(\cF)$ denotes its
extremal length on $X$. For $q\in Q(X)$ we write $\cF_v(q)$ for the
vertical measured foliation of $q$, with transverse measure
$|\operatorname{Re}\sqrt q\,|$, so that $\Ext_X(\cF_v(q))=\|q\|_1$.

\begin{theorem}[First variation and support inequality]
\label{thm:intro-support}
Let $Y\in\Teich$.
\begin{enumerate}
\item[\textup{(i)}] For $1\leq p<\infty$ the function $E_p(\,\cdot\,,Y)$
 is smooth and $\Psi_p(X,Y)=-\tfrac14d_XE_p(X,Y)$. The same formula
 holds at $p=\infty$, where $E_\infty(\,\cdot\,,Y)=\cosh(2d_T(\,\cdot\,,Y))$
 is of class $C^1$.
\item[\textup{(ii)}] For $1\leq p\leq\infty$ and all $X,X'\in\Teich$,
 \begin{equation}\label{eq:intro-support}
 E_p(X',Y)\ \geq\ E_p(X,Y)
 +2\bigl(\Ext_{X'}(\cF)-\Ext_X(\cF)\bigr),
 \qquad \cF=\cF_v(\Psi_p(X,Y)).
 \end{equation}
 For finite $p$ there is $\varepsilon_p(X,Y)>0$ such that the right
 side can be increased by
 $\varepsilon_p(X,Y)(E_1(X',X)-A)$. In particular equality in
 \eqref{eq:intro-support} holds only when $X'=X$ at finite $p$.
\item[\textup{(iii)}] For $1\leq p\leq\infty$ the function
 $1/E_p(\,\cdot\,,Y)$ is plurisuperharmonic on $\Teich$. In particular
 $\log E_p(\,\cdot\,,Y)$ and $E_p(\,\cdot\,,Y)$ are plurisubharmonic.
 All three assertions are strict for finite $p$.
\end{enumerate}
\end{theorem}

Both sides of \eqref{eq:intro-support} agree to first order at $X'=X$,
by \textup{(i)} and Gardiner's formula for the variation of extremal
length. Thus, for finite $p$, the smooth function $E_p(\,\cdot\,,Y)$ is touched from
below at every point by an extremal length function, and
\textup{(iii)} follows from Miyachi's theorem \cite{Miy} on extremal
length functions, with strictness at finite exponents supplied by the
positive conformal remainder. At $p=1$, plurisubharmonicity of the energy is due
to Tromba \cite{Tromba} and plurisuperharmonicity of its reciprocal to
Kim, Wan and Zhang \cite{KWZ}; at $p=\infty$, \textup{(iii)} follows
from Krushkal's theorem that $\log\tanh d_T(\,\cdot\,,Y)$ is
plurisubharmonic \cite{Kru,Miy2}, and the differentiability in
\textup{(i)} is Earle's theorem \cite{Earle}, of which we obtain a new
proof. For $1<p<\infty$ these statements are new. Since the optimal
metrics acquire positive curvature, they are not within reach of the
curvature conditions of \cite{Tol}.

The H\"older step behind \eqref{eq:intro-support} can be used with
any test metric. Choosing one supported in the collar of a short
geodesic bounds hyperbolic lengths on the target from below.

\begin{proposition}[Collar inequality]\label{prop:intro-collar}
Let $1\leq p<\infty$, let $\gamma$ be a simple closed geodesic of
length $\ell$ on $Y$, and let $w_\ell=\operatorname{arcsinh}(1/\sinh(\ell/2))$
be the half-width of its standard collar. Then
\[
 E_p(X,Y)\ \geq\ \frac12\,\Ext_X(\gamma)\,
 \mathcal I_p(\ell)^{1+1/p}\,\ell^{-(p-1)/p},
 \qquad
 \mathcal I_p(\ell)=\int_{-w_\ell}^{w_\ell}
 \frac{ds}{\cosh^{(p-1)/(p+1)}s}.
\]
\end{proposition}

For $p>1$ the integral $\mathcal I_p(\ell)$ increases to a finite
limit $\mathcal I_p$ as $\ell\to0$, so a curve on $Y$ can be short
only polynomially in the energy: $\ell\geq c\,E_p^{-p'}$. For harmonic
maps the corresponding bound is exponential, since
$\mathcal I_1(\ell)=2w_\ell\sim2\log(4/\ell)$. The inequality is
asymptotically sharp: for the model problem from a hyperbolic collar
onto a flat cylinder, whose minimisers are rotationally symmetric by
\cite{MMJ}, the two sides agree to leading order as $\ell\to0$
(Proposition~\ref{prop:collar-model}). We discuss in
Section~\ref{sec:questions} what this suggests about the
compactifications of $\Teich$ defined by the coordinates $\Psi_p^X$.

\subsection{Midpoints and minimal maps}
The graphs $\{(X,\Psi_p(X,Y)):X\in\Teich\}$ are exact Lagrangian
sections of $T^*\Teich$ by Theorem~\ref{thm:intro-support}\,(i). The
graph for $Y_1$ meets the negative of the graph for $Y_2$ at the
critical points of $X\mapsto E_p(X,Y_1)+E_p(X,Y_2)$. At $p=1$ this is
Schoen's variational description of the minimal Lagrangian
diffeomorphism between two hyperbolic surfaces \cite{Sch,Lab}; at
$p=\infty$ a critical point is the midpoint of the Teichm\"uller
geodesic from $Y_1$ to $Y_2$.

\begin{theorem}[$L^p$ midpoints]\label{thm:intro-midpoint}
Let $Y_1,Y_2\in\Teich$ and $1\leq p\leq\infty$.
\begin{enumerate}
\item[\textup{(i)}] The function
 $X\mapsto E_p(X,Y_1)+E_p(X,Y_2)$ is proper and has exactly one
 critical point $\midp_p(Y_1,Y_2)$, which is its global minimum. The
 map $(p,Y_1,Y_2)\mapsto\midp_p(Y_1,Y_2)$ is continuous on
 $[1,\infty]\times\Teich\times\Teich$, and $\midp_\infty$ is the
 Teichm\"uller midpoint. For finite $p$ the minimum is nondegenerate
 and $\midp_p$ depends smoothly on $(p,Y_1,Y_2)$, with one-sided
 smoothness at $p=1$.
\item[\textup{(ii)}] The map
 \[
 \mathcal P_p:\Q\longrightarrow\Teich\times\Teich,\qquad
 (X,q)\longmapsto\bigl((\Psi_p^X)^{-1}(q),(\Psi_p^X)^{-1}(-q)\bigr),
 \]
 is a homeomorphism, with inverse
 $(Y_1,Y_2)\mapsto(Z,\Psi_p(Z,Y_1))$, $Z=\midp_p(Y_1,Y_2)$.
 For finite $p$ it is a smooth diffeomorphism, jointly with the
 exponent.
\item[\textup{(iii)}] For $p<\infty$ and $Z=\midp_p(Y_1,Y_2)$, the map
 $m_p=h_p(Z,Y_2)\circ h_p(Z,Y_1)^{-1}:Y_1\to Y_2$ is a diffeomorphism
 whose graph is a minimal surface in the product of the two optimal
 metrics $\widehat\sigma_p(Z,Y_1)\oplus\widehat\sigma_p(Z,Y_2)$. The
 map $m_1$ is the minimal Lagrangian diffeomorphism of Schoen and
 Labourie, and $m_p$ converges uniformly to the Teichm\"uller map as
 $p\to\infty$. At finite exponents the maps depend smoothly on
 $(p,Y_1,Y_2)$ in every spatial $C^k$ topology in smooth metric slices.
\end{enumerate}
\end{theorem}

For $1<p<\infty$ the two target metrics depend on the unknown
midpoint, so uniqueness is not a consequence of uniqueness of minimal
graphs for fixed metrics \cite{Mar}. The proof again uses duality: the
H\"older step turns the problem into a saddle-point problem whose
inner part is governed by Minsky's inequality for extremal lengths.
The retained conformal remainder bounds the Hessian at the midpoint
below by a positive multiple of the Weil--Petersson metric.

\subsection{Organisation}
Sections~\ref{sec:finite}--\ref{sec:proper} prove
Theorem~\ref{thm:main}. Section~\ref{sec:harmonic-metrics} introduces
the optimal metric and proves Theorem~\ref{thm:intro-duality} and the
first part of Corollary~\ref{cor:intro-GR}; the argument rests on a
decomposition of the pulled-back metric into a conformal part and the
square of the transverse measure of the vertical foliation, and on a
Dirichlet principle for measured foliations.
Section~\ref{sec:support} contains the first variation, the support
inequality and its consequences, Section~\ref{sec:collar} the collar
inequality and the collar--cylinder model, and
Section~\ref{sec:midpoints} the midpoint theorem.
Section~\ref{sec:flat} describes the optimal metrics as $p\to\infty$:
convergence to the terminal flat metric, the curvature profile, and
the entropy expansion and the cancellation in the area-normalised
Gerstenhaber--Rauch values that complete Corollary~\ref{cor:intro-GR},
as well as the first correction to the pointwise distortion.
Section~\ref{sec:questions} relates the constructions to the geometry
of generating functions on $\Teich\times\Teich$, records the
transport between the coordinate systems, and discusses degeneration
and open problems.

\section{Smooth dependence at finite exponents}\label{sec:finite}
We first record the parameter extension of the argument in Part I.
Use smooth local slices of hyperbolic metrics on the fixed underlying
surface $F$; see \cite{Tromba}. In such slices the metrics and their
complex structures vary smoothly. The spaces $Q(X)$ form a smooth
finite-rank bundle: they are the kernels of the smoothly varying
elliptic $\bar\partial$ operators on $K_X^2$, and their dimension is
constant by Riemann--Roch.

\begin{proposition}\label{prop:finite-smooth}
For finite $p$, the minimisers $f_p,h_p$, the energy $G_p$, and the
differentials $\Theta_p,\Psi_p$ depend smoothly on the exponent and
both marked conformal structures. The maps depend smoothly in every
spatial $C^k$ topology.
\end{proposition}
\begin{proof}
Fix $(p_0,X_0,Y_0)$ and its forward minimiser $f_*$. In the smooth
metric slices, regard all maps as maps of $F$. Parametrise nearby
maps by $f_V=\Xi_V\circ f_*$, where $\Xi_V$ is the exponential chart
at the identity for a fixed smooth background metric and
$V\in C^{2,\alpha}(TF)$ is small.
The functional
\[
 \mathcal J(p,X,Y,V)=
 \int_{(F,\sigma_Y)}\IK(f_V;\sigma_Y,\sigma_X)^p\,d\sigma_Y
\]
is smooth near $(p_0,X_0,Y_0,0)$. Positivity of the Jacobian is an
open condition there. Represent its first variation using a fixed
background $L^2$ pairing. Its Euler--Lagrange operator is a smooth
map from the parameter space times $C^{2,\alpha}$ to $C^{0,\alpha}$.

At the base point its derivative in $V$ is exactly the Hessian
operator of Part I, Section 4.1. That operator is strongly elliptic,
self-adjoint and coercive; the absence of holomorphic vector fields
on a genus $g\geq2$ surface removes its kernel. Lax--Milgram and
Schauder regularity give an isomorphism
$C^{2,\alpha}(TF)\to C^{0,\alpha}(TF)$.
The implicit-function theorem therefore produces a smooth local
branch of critical diffeomorphisms for all the parameters.
The comparison theorem of Part I identifies each member with the
unique minimiser. Repeating the argument in higher H\"older spaces,
and using uniqueness to identify the branches, proves the asserted
spatial regularity. At $p_0=1$ extend the functional temporarily to
real exponents in a neighbourhood of $1$ and restrict the resulting
branch to $p\geq1$.

Differentiating the inverse identity gives smooth dependence of
$h_p$. Integration and \eqref{eq:AH} give smoothness of $G_p$ and
$\Theta_p$. Since $G_p\geq A>0$, \eqref{eq:Psi} is smooth even on
the diagonal.
\end{proof}

\section{Uniform estimates as the metrics vary}\label{sec:uniform}
The forward source in this paper is $Y$. The following observation
provides the uniformity needed at $p=\infty$.

\begin{lemma}[Uniform distortion estimate]\label{lem:uniform}
For every $\varepsilon>0$ there is $C_\varepsilon$ such that
\begin{equation}\label{eq:uniform-L}
 L_p(X,Y)^p\leq 1+C_\varepsilon\sqrt p\,G_p(X,Y),
 \qquad L_p(X,Y)=\|\IK_{f_p}\|_\infty,\qquad p\geq2,
\end{equation}
whenever the hyperbolic injectivity radius of $Y$ is at least
$\varepsilon$. The constant is independent of $X$ and $p$. Under the
same hypotheses,
\begin{equation}\label{eq:uniform-weight}
 \sup_Y\IK_{f_p}^{\,p-1}\sqrt{\IK_{f_p}^2-1}
 \leq C_\varepsilon\,G_p(X,Y),\qquad p\geq2.
\end{equation}
\end{lemma}
\begin{proof}
At every point of $Y$ choose an embedded hyperbolic disk of radius
smaller than $\varepsilon$. Its uniformising coordinate identifies
fixed nested disks with disks in the unit disk, and the metric
density is exactly
\[
 \eta(z)=\frac4{(1-|z|^2)^2}.
\]
Thus the radii, cutoff bounds, positive lower bound for $\eta$, and
all density bounds used below are independent of the surface and
the centre. The target metric does not enter the local
forward-distortion equation, since distortion is conformally
invariant on the target.

We recall the quantitative part of Part I, Section 4.2, to specify
the dependence of the constant. Put $B=\IK_{f_p}^p-1$. The local
potential $F$, with a cutoff Cauchy antiderivative $\zeta$, satisfies
\[
 F_z=p\IK_{f_p}^{p-1}\sqrt{\IK_{f_p}^2-1}\,\eta
       \frac{\overline{\mu_{f_p}}}{|\mu_{f_p}|},
 \qquad F_{\bar z}=B\eta+\zeta,
\]
with the first expression interpreted as zero when $\mu_{f_p}=0$.
Its scalar inverse equation has radial Lipschitz constant at most
$\kappa(p)^{-1}$, where
\[
 \kappa(p)=2\sqrt{p-1}\quad(p\geq2).
\]
In particular this constant is at most $1/2$. The initial local
$L^1$ bounds are bounded by $CpG_p$ for $F_z$, and by $CG_p$ for
$B\eta$ and the source of $\zeta$.
Choose fixed exponents $s_-<2<s_+$ close enough to $2$ that
$\frac12\|\mathcal S\|_{L^{s_\pm}\to L^{s_\pm}}<1$, where
$\mathcal S$ is the Beurling transform.
The inversion at the exponent $s_-<2$ is legitimate because $F$ is
smooth: for a cutoff $\chi$, the function $(\chi F)_{\bar z}$ is
known beforehand to lie in $L^{s_-}$, so only the a priori estimate
is at issue.
The two cutoff inversions at these exponents, followed by one
differentiation of the equation, give on a smaller fixed disk
\[
 \|F\|_{W^{2,s_+}}\leq CpG_p,\qquad
 \|F_z\|_\infty\leq CpG_p.
\]
As in Part I, only the first radial derivative enters this step;
no higher radial derivatives with potentially growing $p$-bounds
are used.
Since $|F_z|=p\IK_{f_p}^{p-1}\sqrt{\IK_{f_p}^2-1}\,\eta$ and
$\eta\geq4$, the second of these bounds is
\eqref{eq:uniform-weight} at the centre.
The scalar relation also gives
$|F_z|\geq\kappa(p)B\eta$. Consequently
$B\leq C(p/\kappa(p))G_p\leq C\sqrt p\,G_p$ at the centre.
Every constant used here depends only on the fixed disk radii and
the universal density $\eta$. Taking the centre to be an arbitrary
point proves \eqref{eq:uniform-L} and \eqref{eq:uniform-weight}.
\end{proof}

On a compact subset $\mathcal K\subset\Teich\times\Teich$, the
injectivity radii of $Y$ have a common positive lower bound, and
$M(X,Y)$ is bounded. We henceforth take $C$ uniform on such a set.
The Teichm\"uller competitor and minimality of maximal distortion give
\begin{equation}\label{eq:basic-squeeze}
 A\leq G_p\leq AM^p,\qquad M\leq L_p,\qquad
 L_p\leq M(1+CA\sqrt p)^{1/p}.
\end{equation}
Since $1\leq G_p/A$, \eqref{eq:uniform-L} also gives
\begin{equation}\label{eq:root-squeeze}
 \frac{M}{(A^{-1}+C\sqrt p)^{1/p}}
 \leq G_p^{1/p}\leq A^{1/p}M.
\end{equation}
It follows that, uniformly on $\mathcal K$,
\begin{equation}\label{eq:uniform-roots}
 L_p\longrightarrow M,\qquad G_p^{1/p}\longrightarrow M.
\end{equation}

\section{The joint limit at infinity}\label{sec:joint}
\subsection{The size of the normalised differential}
For a smooth orientation-preserving map $h$,
\[
 |h_z h_{\bar z}|=\frac{J_h}{2}\sqrt{\IK_h^2-1}.
\]
Changing variables by $h_p$ in \eqref{eq:AH} gives the exact identity
\begin{equation}\label{eq:norm-identity}
 \|\Theta_p\|_1
 =\frac p2\int_Y\IK_{f_p}^{p}
                \sqrt{1-\IK_{f_p}^{-2}}\,d\sigma_Y.
\end{equation}
Define the probability measure
$d\nu_p=G_p^{-1}\IK_{f_p}^p\,d\sigma_Y$ and set
$w(t)=\sqrt{1-t^{-2}}$ for $t\geq1$. Then
\begin{equation}\label{eq:norm-Psi}
 \|\Psi_p\|_1=\frac{G_p^{1/p}}2\int_Y w(\IK_{f_p})\,d\nu_p.
\end{equation}

\begin{lemma}[Uniform amplitude limit]\label{lem:amplitude}
Uniformly on every compact set $\mathcal K$ of marked pairs,
\[
 \|\Psi_p(X,Y)\|_1\longrightarrow
 \frac12\sqrt{M(X,Y)^2-1}.
\]
This includes pairs approaching the diagonal.
\end{lemma}
\begin{proof}
Write $M_*=\max_{\mathcal K}M$. For $0<\delta<1$, the set
$\{\IK_{f_p}\leq M-\delta\}$ is empty if $M-\delta<1$.
Otherwise \eqref{eq:root-squeeze} gives
\begin{align*}
 \nu_p\{\IK_{f_p}\leq M-\delta\}
 &\leq \frac{A(M-\delta)^p}{G_p}\\
 &\leq A(A^{-1}+C\sqrt p)
                 (1-\delta/M_*)^p\longrightarrow0
\end{align*}
uniformly on $\mathcal K$. On the complement, the distortion lies
between $M-\delta$ and $L_p$, and $\sup_{\mathcal K}|L_p-M|\to0$.
The function $w$ is uniformly continuous on the common bounded
distortion range. First let $p\to\infty$ and then $\delta\to0$ to
obtain
$\int w(\IK_{f_p})\,d\nu_p-w(M)\to0$ uniformly.
Combine this with \eqref{eq:uniform-roots} and \eqref{eq:norm-Psi}.
\end{proof}

\subsection{The direction when the limiting pair is nonconformal}
\begin{lemma}\label{lem:joint-direction}
Suppose $p_j\to\infty$, $X_j\to X$, $Y_j\to Y$, and $X\ne Y$.
Then, in local smooth bundle identifications,
\[
 \frac{\Theta_{p_j}(X_j,Y_j)}
      {\|\Theta_{p_j}(X_j,Y_j)\|_1}
 \longrightarrow\Phi_T(X,Y)
\]
in every spatial $C^k$ norm.
\end{lemma}
\begin{proof}
Use smooth hyperbolic metric representatives converging on the
underlying surface. By \eqref{eq:basic-squeeze}, $f_j=f_{p_j}$ and
$h_j=f_j^{-1}$ have a common quasiconformal bound. Quasiconformal
compactness in a fixed marked homotopy class gives subsequential
uniform convergence of both maps, with mutually inverse limits.
For completeness, a common normalisation can be obtained from
equivariant universal-cover lifts: the prescribed isomorphism of
covering groups fixes the correspondence of attracting fixed
points, and three such points normalise the disk maps. Smoothly
convergent metrics give convergent marked group representations,
so the usual normal-family argument applies; see \cite{AIM}.

The limit has maximal distortion at most
$\lim_j L_{p_j}(X_j,Y_j)=M(X,Y)$.
It remains in the marked class, since sufficiently close maps into
a fixed closed surface are homotopic. Teichm\"uller uniqueness
therefore identifies the limits as $f_T:Y\to X$ and $h_T:X\to Y$.
This identifies every subsequential limit.

We also need convergence of derivatives. Use the Dirichlet
normalisation
\[
 D(h)=\int_X\rho_Y(h)(|h_z|^2+|h_{\bar z}|^2)\,dA_z.
\]
Change of variables gives
$D(h_j)\leq A L_{p_j}$ and $D(f_j)\leq A L_{p_j}$, whereas the
Teichm\"uller limits have Dirichlet energy exactly $AM(X,Y)$.
Weak lower semicontinuity and \eqref{eq:uniform-roots} show convergence
of both Dirichlet energies. Uniform convergence of the maps and
smooth convergence of the metrics allow their energy quadratic
forms to be compared with the limiting quadratic forms. Weak
convergence together with equality of these Hilbert norms gives
strong $W^{1,2}$ convergence. After a further subsequence the first
derivatives converge almost everywhere.

Set $\Phi_j=\Theta_{p_j}/\|\Theta_{p_j}\|_1$.
The unit spheres of the holomorphic quadratic-differential fibres
over a compact parameter neighbourhood are compact, and their
spatial $C^k$ norms are locally equivalent to any bundle norm.
Thus a subsequence converges smoothly to a holomorphic
$\Phi\in Q(X)$ of $L^1$ norm one.

To compare phases, choose smoothly varying local $(1,0)$ coframes
for the source and target complex structures. Strong derivative
convergence and uniform convergence of the maps imply almost
everywhere convergence of the complex derivative coefficients.
The limiting Teichm\"uller Jacobian is positive almost everywhere.
Hence $\mu_{h_j}\to\mu_{h_T}$ almost everywhere in these frames.
The Ahlfors--Hopf equation gives, off the zero set of $\Phi_j$,
\[
 \mu_{h_j}=|\mu_{h_j}|\frac{\overline{\Phi_j}}{|\Phi_j|}.
\]
The limiting coefficient has modulus $k>0$. Off the finite zero
sets of $\Phi$ and $\Phi_T$, the two differentials therefore have
the same phase. Their meromorphic ratio $\Phi/\Phi_T$ is positive
real on this open set, so is a positive constant. Their norms fix
that constant as one. Every convergent subsequence has this limit,
which proves the assertion.
\end{proof}

\begin{proof}[Proof of the continuity assertion in Theorem~\ref{thm:main}]
Finite-parameter smoothness is Proposition~\ref{prop:finite-smooth}.
For a sequence with $p_j\to\infty$ and limiting pair $X\ne Y$,
combine Lemmas~\ref{lem:amplitude} and~\ref{lem:joint-direction}.
If the limiting pair lies on the diagonal, Lemma~\ref{lem:amplitude}
instead gives $\|\Psi_{p_j}\|_1\to0$, without choosing a direction.
Local equivalence of norms in the holomorphic bundle gives
convergence to zero in every spatial $C^k$ norm.

The endpoint map itself is continuous: the classical
Teichm\"uller differential varies continuously off the diagonal,
and its coefficient $\frac12\sinh(2d_T)$ tends to zero on the
diagonal. This also follows from the same quasiconformal
compactness and phase argument applied to Teichm\"uller extremals.
The sequential argument proves joint continuity at all points
with $p=\infty$. Uniform convergence on compact sets follows by
contradiction, taking a convergent subsequence of pairs where
uniform convergence fails.
\end{proof}

In particular the raw differentials do not have a finite endpoint
off the diagonal. Indeed \eqref{eq:norm-identity} implies
$\|\Theta_p\|_1/(pG_p)\to\frac12\sqrt{1-M^{-2}}>0$, and hence
$\|\Theta_p\|_1^{1/p}\to M>1$. This explains why the scaling in
\eqref{eq:Psi} is needed.

\section{Injectivity and nondegeneracy}\label{sec:injectivity}
Fix $X$ and $1<p<\infty$. Suppose that two targets $Y_1,Y_2$ have
the same normalised differential
\[
 \Psi_p(X,Y_1)=\Psi_p(X,Y_2)=q.
\]
Write $h_i:X\to Y_i$ for the inverse minimisers and
\begin{equation}\label{eq:c}
 G_i=G_p(X,Y_i),\qquad c_i=G_i^{(p-1)/p}>0.
\end{equation}
Equation \eqref{eq:Psi} says that $\Theta_i/p=c_iq$.
If $q=0$, \eqref{eq:AH} and positivity of $(h_i)_z$ in modulus
imply that both maps are conformal. Both targets then represent
$X$ in $\Teich$. Hence assume $q\ne0$.

\subsection{The scalar curvature equation}
Off the zero set $Z(q)$ define the invariant positive function
\[
 v_i=\log\frac{|(h_i)_z|}{|(h_i)_{\bar z}|}.
\]
Then $\IK_{h_i}=\coth v_i$. A finite quasiconformal bound for each
map gives a positive lower bound for $v_i$; it tends to infinity
at the zeros of $q$.
In a natural coordinate $q=dw^2$, $w=x+iy$, the equation
$\Theta_i/p=c_iq$ implies
\[
 \rho_{Y_i}(h_i)(h_i)_w\overline{(h_i)_{\bar w}}
       =c_i\tanh^{p-1}v_i>0.
\]
Thus the pullback hyperbolic metric $g_i=h_i^*\sigma_{Y_i}$ is diagonal:
\begin{equation}\label{eq:pullback-metric}
 g_i=2c_i\tanh^{p-1}v_i
 \bigl((\cosh v_i+1)\,dx^2+(\cosh v_i-1)\,dy^2\bigr).
\end{equation}

For a diagonal metric $E\,dx^2+F\,dy^2$, its curvature is
\[
 -\frac1{2\sqrt{EF}}
 \left\{\partial_x\left(\frac{F_x}{\sqrt{EF}}\right)
       +\partial_y\left(\frac{E_y}{\sqrt{EF}}\right)\right\}.
\]
Applying this formula to \eqref{eq:pullback-metric}, whose curvature
is $-1$, gives
\begin{equation}\label{eq:curvature}
 \partial_x\bigl(\alpha_p(v_i)(v_i)_x\bigr)
 +\partial_y\bigl(\beta_p(v_i)(v_i)_y\bigr)
       =2c_i a_p(v_i),
\end{equation}
where
\begin{align}
 \alpha_p(v)&=1+\frac{p-1}{\cosh v(\cosh v+1)},\label{eq:alpha}\\
 \beta_p(v)&=1+\frac{p-1}{\cosh v(\cosh v-1)},\label{eq:beta}\\
 a_p(v)&=2\tanh^{p-1}v\,\sinh v.\label{eq:a}
\end{align}
Indeed $\sqrt{EF}=c_i a_p(v_i)$,
$F_x/\sqrt{EF}=\alpha_p(v_i)(v_i)_x$, and
$E_y/\sqrt{EF}=\beta_p(v_i)(v_i)_y$.
For $v>0$, $\alpha_p,\beta_p\geq1$ and
\[
 \frac{a_p'(v)}{a_p(v)}
 =\frac{p+\sinh^2v}{\sinh v\cosh v}>0.
\]
Moreover, as $v\to\infty$,
\begin{equation}\label{eq:coefficient-decay}
 \alpha_p(v)-1,\ \beta_p(v)-1,\
 \alpha_p'(v),\ \beta_p'(v)=O(e^{-2v}).
\end{equation}

\subsection{Comparison across the zeros}
The apparent singularities of $v_i$ have the same logarithmic part.
To see this, write $q=\varphi(z)\,dz^2$ in an ordinary coordinate
and put
$H_i=\rho_{Y_i}(h_i)|(h_i)_z|^2>0$.
Taking absolute values in $\Theta_i/p=c_iq$ gives
\begin{equation}\label{eq:log-zero}
 v_i+\log|\varphi|
 =\log H_i-\log c_i+(p-1)\log\IK_{h_i}.
\end{equation}
The right side is smooth, including at the zeros. Consequently
\[
 \delta=v_1-v_2
\]
extends as a smooth real function on $X$. At a zero of order $m$,
in a coordinate with $r=|z|$,
\begin{equation}\label{eq:zero-bounds}
 v_i=-m\log r+O(1),\qquad
 |\nabla v_i|=O(r^{-1}),\qquad
 e^{-2v_i}=O(r^{2m}).
\end{equation}

\begin{lemma}[Order in the scalar multiplier]\label{lem:order}
If $c_1\leq c_2$, then $v_1\geq v_2$ on $X\setminus Z(q)$.
\end{lemma}
\begin{proof}
Use the hyperbolic metric $\sigma_X$ as background. Away from
$Z(q)$, let $D_i$ be the symmetric endomorphism with eigenvalues
$\alpha_p(v_i),\beta_p(v_i)$ in the horizontal and vertical
directions of $q$. These directions are globally defined as
unoriented line fields. Their signs do not affect $D_i$.
Equation \eqref{eq:curvature} becomes
\[
 \operatorname{div}_{\sigma_X}(D_i\nabla v_i)
       =2c_i|q|_{\sigma_X}a_p(v_i).
\]
Here, if $\sigma_X=\rho_X|dz|^2$,
$|q|_{\sigma_X}=|\varphi|/\rho_X$.

Define the bounded vector field
\[
 b=\left(\int_0^1 D'(v_2+t\delta)\,dt\right)\nabla v_2
\]
off $Z(q)$, where $D(v)$ has the same horizontal and vertical
eigenlines and eigenvalues $\alpha_p(v),\beta_p(v)$.
Then
\[
 D_1\nabla v_1-D_2\nabla v_2=D_1\nabla\delta+b\delta.
\]
The coefficient $D_1$ is uniformly elliptic, with lower bound one.
Near a zero, \eqref{eq:coefficient-decay}--\eqref{eq:zero-bounds}
give
$D_i-I=O(r^{2m})$ and $b=O(r^{2m-1})$.
In particular $D_i$ extend continuously by $I$, and $b$ is bounded.

Subtracting the equations gives, on the whole closed surface in
the weak sense,
\begin{equation}\label{eq:difference}
 \operatorname{div}_{\sigma_X}
       (D_1\nabla\delta+b\delta)=R,\qquad
 R=2|q|_{\sigma_X}
       \bigl(c_1a_p(v_1)-c_2a_p(v_2)\bigr).
\end{equation}
We justify the extension at each zero explicitly. The singular
parts of $\nabla v_1$ and $\nabla v_2$ cancel, leaving the smooth
$\nabla\delta$. The remaining fluxes
$(D_i-I)\nabla v_i$ are $O(r^{2m-1})$, and their integrals around
a circle of radius $r$ tend to zero. The right side is locally
bounded: $|q|_{\sigma_X}c_i a_p(v_i)$ is the area density of
$g_i$ relative to $\sigma_X$. Thus no point-supported term
remains in the difference equation.

Test \eqref{eq:difference} with the Lipschitz function
\[
 \eta_\varepsilon(\delta)
 =\min\{1,\delta^-/\varepsilon\},
 \qquad \delta^-=\max\{-\delta,0\}.
\]
The weak equation, ellipticity and Young's inequality give
\begin{align*}
 \int_X R\eta_\varepsilon(\delta)\,d\sigma_X
 &=\frac1\varepsilon
   \int_{\{-\varepsilon<\delta<0\}}
    \bigl(\langle D_1\nabla\delta,\nabla\delta\rangle
       +\delta\langle b,\nabla\delta\rangle\bigr)\,d\sigma_X\\
 &\geq-\frac{\varepsilon}{2}\int_X|b|^2\,d\sigma_X.
\end{align*}
Letting $\varepsilon\downarrow0$ yields
$\int_{\{\delta<0\}}R\,d\sigma_X\geq0$.
But on this set $v_1<v_2$ and $c_1\leq c_2$.
Strict increase of $a_p$ implies $R<0$ away from the finite zero
set of $q$. If $\delta<0$ anywhere, continuity gives a nonempty
open set and a strictly negative integral, a contradiction.
\end{proof}

\begin{remark}[The equation without the multiplier]\label{rem:multiplier-free}
In a natural coordinate for $\Theta_i/p=c_iq$, instead of one for $q$,
the constant disappears from \eqref{eq:pullback-metric} and
\eqref{eq:curvature}:
\begin{gather*}
 g_i=2\tanh^{p-1}v_i
 \bigl((\cosh v_i+1)\,dx^2+(\cosh v_i-1)\,dy^2\bigr),\\
 \partial_x\bigl(\alpha_p(v_i)(v_i)_x\bigr)
 +\partial_y\bigl(\beta_p(v_i)(v_i)_y\bigr)=2a_p(v_i).
\end{gather*}
This is the $L^p$ form of the equation $\Delta v=4\sinh v$ for
harmonic maps into hyperbolic surfaces. The proof of
Lemma~\ref{lem:order} is local. Let $\Omega\subset X\setminus Z(q)$
be open, and let $v_1,v_2$ be smooth positive solutions of
\eqref{eq:curvature} in $\Omega$ with multipliers $c_1\leq c_2$. If
$v_1\geq v_2$ outside a compact subset of $\Omega$, then
$v_1\geq v_2$ in $\Omega$: the test function
$\eta_\varepsilon(\delta)$ then has compact support in $\Omega$, and
the argument applies without change. With $c_1=c_2$ this is a
comparison principle on subdomains for the equation without the
multiplier.
\end{remark}

\subsection{The normalisation determines the multiplier}
\begin{proposition}[Injectivity]\label{prop:injective}
For every fixed $X$ and $1<p<\infty$, $\Psi_p^X$ is injective.
\end{proposition}
\begin{proof}
Continue with the common nonzero differential $q$. From
\eqref{eq:pullback-metric}, the target area density pulled back
to $X$ is
$2c_i|q|\tanh^{p-1}v_i\,\sinh v_i$.
The inverse energy identity therefore gives
\begin{equation}\label{eq:scalar-energy}
 G_i=2c_i\int_X |q|\cosh v_i.
\end{equation}
Here $|q|$ denotes the invariant measure $|\varphi|\,dA_z$.
The integral is finite: by \eqref{eq:log-zero},
$|\varphi|\cosh v_i$ stays bounded at each zero.
Using \eqref{eq:c}, \eqref{eq:scalar-energy} becomes
\begin{equation}\label{eq:normalisation-scalar}
 c_i^{1/(p-1)}=2\int_X |q|\cosh v_i.
\end{equation}

Relabel the targets so that $c_1\leq c_2$.
Lemma~\ref{lem:order} gives $v_1\geq v_2$. The right sides of
\eqref{eq:normalisation-scalar} are then ordered in the reverse
direction to the left sides. Thus $c_1=c_2$.
Apply Lemma~\ref{lem:order} in both directions to get $v_1=v_2$.
Formula \eqref{eq:pullback-metric} now gives $g_1=g_2$ off $Z(q)$,
and hence everywhere by smoothness. The map
$h_2\circ h_1^{-1}:Y_1\to Y_2$ is an orientation-preserving
hyperbolic isometry in the marking-preserving class. It follows
that $Y_1=Y_2$ in $\Teich$.
The case $q=0$ was handled at the start of the section.
\end{proof}

\subsection{The linearised comparison}
\begin{theorem}[Nondegeneracy at finite exponents]\label{thm:nondegenerate}
For every $X,Y\in\Teich$ and $1\leq p<\infty$, the real
differential
\[
 D_Y\Psi_p^X:T_Y\Teich\longrightarrow Q(X)
\]
is an isomorphism. This includes the conformal diagonal and
differentials with multiple zeros.
\end{theorem}
\begin{proof}
Fix $X,p$, let $Y_t$ be a smooth target variation, and suppose
$\dot q=0$, where $q_t=\Psi_p(X,Y_t)$. Dots denote derivatives
at $t=0$. Set
\[
 c_t=G_p(X,Y_t)^{(p-1)/p},\qquad
 h_t=h_p(X,Y_t),\qquad g_t=h_t^*\sigma_{Y_t}.
\]
By Proposition~\ref{prop:finite-smooth}, these are smooth
families, and $g_t$ are hyperbolic metrics representing $Y_t$.
We prove $\dot Y=0$.

\emph{Off the diagonal, with $p>1$.}
Suppose $q=q_0\ne0$. In a fixed source coordinate write
$q_t=\varphi_t\,dz^2$ and put
\[
 H_t=\rho_{Y_t}(h_t)|(h_t)_z|^2>0,\qquad
 B_t=\rho_{Y_t}(h_t)|(h_t)_{\bar z}|^2.
\]
These densities are smooth in $(t,z)$: $H_t+B_t$ and $H_t-B_t$
are respectively the Dirichlet and Jacobian densities of $g_t$.
Off $Z(q)$ define $v_t=-\log|\mu_{h_t}|$, $w=\dot v$ and
$\gamma=\dot c$. Equation \eqref{eq:log-zero} gives
\begin{equation}\label{eq:linear-zero-extension}
 w=\left.\partial_t\right|_0
 \bigl(\log H_t-\log c_t+(p-1)\log\IK_{h_t}\bigr),
\end{equation}
because $\dot\varphi=0$. The right side extends smoothly across
every zero. Its source-coordinate transformation term is
independent of $t$, so $w$ is a global smooth real function.
This argument does not differentiate the moving logarithmic
singularities globally and allows multiple zeros to split.

Let $D=D_p(v)$ have eigenvalues $\alpha_p(v),\beta_p(v)$ in
the trajectory directions of $q$, as in Lemma~\ref{lem:order},
and set $b=D_p'(v)\nabla v$. Gradients and divergences below
use the fixed metric $\sigma_X$.
Since $\dot q=0$, the trajectory directions and $|q_t|$ have
zero first variation away from $Z(q)$. Linearising
\eqref{eq:curvature} there gives
\begin{equation}\label{eq:linearised-comparison}
 \operatorname{div}(D\nabla w+bw)
 =2|q|_{\sigma_X}
       \bigl(\gamma a_p(v)+c\,a_p'(v)w\bigr)=:\mathcal R.
\end{equation}
Near an order-$m$ zero,
$D-I=O(r^{2m})$ and $b=O(r^{2m-1})$.
Both $|q|_{\sigma_X}a_p(v)$ and
$|q|_{\sigma_X}a_p'(v)$ are bounded; for the latter use
$a_p'/a_p\to1$ as $v\to\infty$.
The flux of $D\nabla w+bw$ around a shrinking circle tends
to zero. Thus \eqref{eq:linearised-comparison} holds weakly
on the whole surface without a point-supported term.

Reverse $t$ if necessary so that $\gamma\geq0$, and test with
$\eta_\varepsilon(w)=\min\{1,w^+/\varepsilon\}$.
Ellipticity $D\geq I$ and Young's inequality give
\begin{align*}
 \int_X\mathcal R\eta_\varepsilon(w)\,d\sigma_X
 &=-\frac1\varepsilon\int_{\{0<w<\varepsilon\}}
  \bigl(\langle D\nabla w,\nabla w\rangle
           +w\langle b,\nabla w\rangle\bigr)\,d\sigma_X\\
 &\leq\frac\varepsilon2\int_X|b|^2\,d\sigma_X.
\end{align*}
Letting $\varepsilon\downarrow0$ yields
$\int_{\{w>0\}}\mathcal R\,d\sigma_X\leq0$.
But $a_p,a_p'>0$, so $\mathcal R>0$ wherever $w>0$ off the
finite zero set. Continuity then implies $w\leq0$ everywhere.

To differentiate the scalar normalisation through moving zeros,
use the smooth density identity
\begin{equation}\label{eq:smooth-normalisation-density}
 |\varphi_t|\cosh v_t
 =\frac{\IK_{h_t}^{p-1}}{2c_t}(H_t+B_t).
\end{equation}
Its derivative off $Z(q)$ is $|\varphi|\sinh v\,w$, since
$\dot\varphi=0$. Differentiating
\eqref{eq:normalisation-scalar} by means of
\eqref{eq:smooth-normalisation-density} therefore gives
\begin{equation}\label{eq:linearised-normalisation}
 \frac{c^{1/(p-1)-1}}{p-1}\,\gamma
 =2\int_X|q|\sinh v\,w.
\end{equation}
Here $|q|$ denotes its area measure. The left side is
nonnegative and the right side nonpositive. Thus $\gamma=0$,
and $w=0$ because
\[
 |q|\sinh v=\frac{\IK_h^{p-1}}{2c}\,h^*d\sigma_Y
\]
extends as a smooth strictly positive measure.

The invariant version of \eqref{eq:pullback-metric} is
\begin{equation}\label{eq:invariant-hyperbolic-pullback}
 g_t=2c_t\tanh^{p-1}v_t
       \bigl(\cosh v_t\,|q_t|+\operatorname{Re}q_t\bigr),
\end{equation}
where $|q_t|$ now denotes the conformal metric
$|\varphi_t||dz|^2$. Since $\dot q=\gamma=w=0$,
$\dot g=0$ off the zeros and hence everywhere by smoothness.
As $g_t$ represents $Y_t$, this proves $\dot Y=0$.

\emph{Off the diagonal, with $p=1$.}
The same smooth extension of $w$ applies. Now $c_t\equiv1$,
$D=I$, $b=0$, and \eqref{eq:linearised-comparison} becomes
\[
 \Delta_{\sigma_X}w
 =4|q|_{\sigma_X}\cosh v\,w.
\]
Its coefficient extends smoothly and positively across the
zeros by \eqref{eq:smooth-normalisation-density}.
Multiplying by $w$ and integrating gives
\[
 -\int_X|\nabla w|^2\,d\sigma_X
 =4\int_X|q|_{\sigma_X}\cosh v\,w^2\,d\sigma_X.
\]
Thus $w=0$, and \eqref{eq:invariant-hyperbolic-pullback}
again gives $\dot g=0$ and $\dot Y=0$.

\emph{On the diagonal, for every finite $p$.}
When $Y_0=X$, we have $g_0=\sigma_X$. Let $Q_t=(g_t)^{2,0}$
be the ordinary Hopf differential. Then
\[
 q_t=c_t^{-1}\IK_{h_t}^{p-1}Q_t,\qquad
 Q_0=0,\quad\IK_{h_0}=1,\quad c_0=A^{1-1/p}.
\]
Consequently $\dot q=c_0^{-1}\dot Q$. Our hypothesis forces
the trace-free part of $\dot g$ to vanish, so
$\dot g=u\sigma_X$. Linearising the constant curvature
condition at this pure-trace variation gives
\[
 0=u-\tfrac12\Delta_{\sigma_X}u.
\]
Integration against $u$ yields
$\int_Xu^2\,d\sigma_X+\tfrac12\int_X|\nabla u|^2\,d\sigma_X=0$.
Hence $u=0$, and again $\dot Y=0$.
The domain and range of $D_Y\Psi_p^X$ have equal real dimension,
so its trivial kernel proves the theorem.
\end{proof}

\begin{corollary}[The derivative on the diagonal]\label{cor:diagonal-derivative}
For $1\leq p<\infty$, if $\mu$ is the harmonic Beltrami representative of a tangent
vector at $X$, then
\begin{equation}\label{eq:diagonal-derivative}
 D_Y\Psi_p^X\big|_{Y=X}[\mu]
 =A^{1/p-1}\rho_X\overline\mu\,dz^2.
\end{equation}
\end{corollary}
\begin{proof}
In the diagonal variation above, $\dot q$ is holomorphic and
\[
 \dot g=2\operatorname{Re}(c_0\dot q)+u\sigma_X.
\]
The first term is trace-free and divergence-free, so its
curvature linearisation vanishes. The same pure-trace equation
therefore gives $u=0$. The tensor $\dot g$ is the harmonic
slice representative of $\dot Y$, namely
$2\operatorname{Re}(\rho_X\overline\mu\,dz^2)$.
Since $c_0=A^{1-1/p}$, the formula follows.
\end{proof}

\section{Properness and global coordinates}\label{sec:proper}
Let $D_{\rm harm}(X,Y)$ be the minimum Dirichlet energy for maps
$X\to Y$ in the marked class, with the normalisation used above.
Thus its minimiser has Hopf differential $\Theta_1(X,Y)$.

\begin{lemma}[Properness bound uniform in the exponent]\label{lem:proper}
For $1\leq p<\infty$,
\begin{align}
 G_p^{1/p}
 &\leq A^{1/p}+2\|\Psi_p(X,Y)\|_1,\label{eq:proper-root}\\
 2\|\Theta_1(X,Y)\|_1
 &\leq D_{\rm harm}(X,Y)
 \leq A+2A^{1-1/p}\|\Psi_p(X,Y)\|_1.\label{eq:proper-harm}
\end{align}
At $p=\infty$ the last bound holds with $A^{1-1/p}=A$.
\end{lemma}
\begin{proof}
For $t\geq1$, $\sqrt{t^2-1}\geq t-1$.
Equation \eqref{eq:norm-identity} and H\"older's inequality give
\begin{align*}
 2\|\Psi_p\|_1
 &\geq
 \frac{G_p-\int_Y\IK_{f_p}^{p-1}\,d\sigma_Y}
      {G_p^{1-1/p}}\\
 &\geq G_p^{1/p}-A^{1/p}.
\end{align*}
For $p=1$ the same formula holds directly, with the integral in
the numerator equal to $A$.
The harmonic map minimises Dirichlet energy, so
\[
 D_{\rm harm}(X,Y)\leq D(h_p)
 =\int_Y\IK_{f_p}\,d\sigma_Y
 \leq A^{1-1/p}G_p^{1/p}.
\]
Combine this with \eqref{eq:proper-root}. The first inequality in
\eqref{eq:proper-harm} is the pointwise inequality
$2|h_z h_{\bar z}|\leq |h_z|^2+|h_{\bar z}|^2$, applied to the
harmonic map.

At infinity, the Teichm\"uller map is a competitor of Dirichlet
energy $AM$. If $r=\|\Psi_\infty\|_1$, then
$M=\sqrt{1+4r^2}\leq1+2r$, which gives the stated bound.
\end{proof}

\begin{proof}[Proof of the fibre homeomorphism assertion]
At $p=1$ we use Wolf's homeomorphism \cite[Theorem 3.1]{Wolf}.
At $p=\infty$, the classical Teichm\"uller coordinates
$Y\mapsto k\Phi_T$ are a homeomorphism of $\Teich$ onto the open
unit ball of $Q(X)$; see for example \cite{IT}.
The radial map $k\mapsto k/(1-k^2)$ takes $[0,1)$
homeomorphically onto $[0,\infty)$, with inverse
\[
 r\longmapsto\frac{2r}{1+\sqrt{1+4r^2}}.
\]
This proves the endpoint assertion for \eqref{eq:Psi-infty}.

Fix now $1<p<\infty$.
If $\|\Psi_p(X,Y_j)\|_1$ is bounded, Lemma~\ref{lem:proper}
bounds $\|\Theta_1(X,Y_j)\|_1$.
Wolf's homeomorphism identifies the latter with a bounded subset
of the finite-dimensional vector space $Q(X)$; the inverse image
of its closed bounding ball is compact.
Thus $\Psi_p^X$ is proper. It is continuous by
Proposition~\ref{prop:finite-smooth} and injective by
Proposition~\ref{prop:injective}.
Both $\Teich$ and $Q(X)$ are real manifolds of dimension $6g-6$.
Invariance of domain makes its image open, and properness makes
the image closed. The image is nonempty and $Q(X)$ is connected,
so it is all of $Q(X)$. A continuous proper bijection is a
homeomorphism.
\end{proof}

For finite $p$, Theorem~\ref{thm:nondegenerate} and the
inverse-function theorem upgrade this global homeomorphism to
a smooth diffeomorphism. In local bundle coordinates, the
derivative of \eqref{eq:total-map} is block triangular with
identity blocks in $p,X$ and the invertible block $D_Y\Psi_p^X$.
Its inverse is therefore jointly smooth for finite parameters.
At $p=1$, the smooth local extension used in
Proposition~\ref{prop:finite-smooth} gives the same conclusion
up to the boundary. This proves the finite-exponent smooth
inverse assertions in Theorem~\ref{thm:main}.

\begin{proof}[Proof of joint inverse continuity in Theorem~\ref{thm:main}]
The map \eqref{eq:total-map} is already a continuous bijection.
Suppose $(p_j,X_j,q_j)\to(p,X,q)$ in $[1,\infty]\times\Q$ and
let $Y_j=(\Psi_{p_j}^{X_j})^{-1}(q_j)$.
The fibre norms of $q_j$ are bounded.
Lemma~\ref{lem:proper} bounds $D_{\rm harm}(X_j,Y_j)$ uniformly,
including if some $p_j=\infty$.

Choose marking-preserving maps $a_j:X\to X_j$ whose
quasiconformal dilatations are uniformly bounded; smooth local
metric slices provide such maps with dilatations tending to one.
Dirichlet energy under precomposition satisfies
\[
 D_{\rm harm}(X,Y_j)
 \leq K_{\rm qc}(a_j)D_{\rm harm}(X_j,Y_j).
\]
This follows directly by bounding the largest eigenvalue of
$Da_jDa_j^t/J_{a_j}$ by $K_{\rm qc}(a_j)$.
Wolf's parametrisation at the fixed source $X$, together with
$2\|\Theta_1(X,Y_j)\|_1\leq D_{\rm harm}(X,Y_j)$, therefore
places all $Y_j$ in a compact subset of $\Teich$.
Every subsequential limit $Y'$ satisfies $\Psi_p(X,Y')=q$ by
joint forward continuity. Fibre injectivity identifies it as
$(\Psi_p^X)^{-1}(q)$. Hence the whole sequence converges, as required.
\end{proof}

\begin{remark}[The unnormalised differential]\label{rem:unnormalised}
The normalisation is not needed at a fixed finite exponent.
Lemma~\ref{lem:order} with $c_1=c_2$, applied in natural coordinates
for a common value of $\Theta_p/p$ as in
Remark~\ref{rem:multiplier-free}, shows that
$Y\mapsto\Theta_p(X,Y)$ is injective. The proof of
Theorem~\ref{thm:nondegenerate}, with $\gamma=0$ and applied to both
$w$ and $-w$, shows that its differential is injective. It is proper: by
\eqref{eq:norm-identity}, $\sqrt{1-t^{-2}}\geq1-t^{-1}$ and
H\"older's inequality,
\[
 \|\Theta_p\|_1
 \geq\frac p2\Bigl(G_p-\int_Y\IK_{f_p}^{\,p-1}\,d\sigma_Y\Bigr)
 \geq\frac p2\bigl(G_p-A^{1/p}G_p^{\,1-1/p}\bigr),
\]
and $G_p\to\infty$ as $Y$ leaves compact sets, because
$2\|\Theta_1\|_1\leq D_{\rm harm}(X,Y)\leq A^{1-1/p}G_p^{1/p}$ by the
proof of Lemma~\ref{lem:proper} and $Y\mapsto\Theta_1(X,Y)$ is proper
by Wolf's theorem. Hence
$Y\mapsto\Theta_p(X,Y)$ is also a diffeomorphism of $\Teich$ onto
$Q(X)$ for every $1\leq p<\infty$. The normalisation \eqref{eq:Psi}
is what makes the family converge as $p\to\infty$, and it is what
identifies the differential with the Hopf differential of the
optimal metric (Section~\ref{sec:harmonic-metrics}) and with the
gradient of the energy $E_p$ (Section~\ref{sec:support}).
\end{remark}

\section{Duality and the optimal metric}\label{sec:harmonic-metrics}
The differential $\Psi_p$ determines both trajectory directions and
their scale. There is a corresponding choice of target metric for
which it is the ordinary Hopf differential. This metric is the
solution of the dual problem, and it gives a geometric
interpretation of the normalisation and of the endpoint $p=\infty$.

\subsection{The canonical target metric}
For $1\leq p<\infty$, put
\begin{equation}\label{eq:effective-metric}
 c_p=G_p^{1-1/p},\qquad
 \omega_p=\frac{\IK_{f_p}^{p-1}}{c_p},\qquad
 \widehat\sigma_p=\omega_p\sigma_Y.
\end{equation}
Thus $\widehat\sigma_p$ is a smooth positive metric in the conformal
class of $Y$, and $\widehat\sigma_1=\sigma_Y$. We use the same
notation for a conformal metric and its area element when the
meaning is clear.

\begin{proposition}\label{prop:harmonic-metric}
The map $h_p:X\to(Y,\widehat\sigma_p)$ is harmonic, with ordinary
Hopf differential $\Psi_p(X,Y)$. Its Dirichlet energy is
\begin{equation}\label{eq:weighted-energy}
 D_{\widehat\sigma_p}(h_p)=G_p^{1/p}.
\end{equation}
For $p>1$, writing $p'=p/(p-1)$, the conformal density satisfies
\begin{equation}\label{eq:dual-weight}
 \int_Y\omega_p^{p'}\,d\sigma_Y=1,
 \qquad
 \operatorname{Area}(Y,\widehat\sigma_p)\leq A^{1/p}.
\end{equation}
\end{proposition}
\begin{proof}
Since $\IK_{f_p}\circ h_p=\IK_{h_p}$, the Hopf differential is
\[
 \omega_p(h_p)\rho_Y(h_p)(h_p)_z
       \overline{(h_p)_{\bar z}}\,dz^2
 =\frac{\Theta_p}{pc_p}=\Psi_p.
\]
It is holomorphic. For completeness, write
$\widehat\sigma_p=\widehat\rho_p(w)|dw|^2$ and set
\[
 T=(h_p)_{z\bar z}
   +(\partial_w\log\widehat\rho_p)(h_p)
                         (h_p)_z(h_p)_{\bar z}.
\]
Differentiating the Hopf coefficient gives
$T\overline{(h_p)_{\bar z}}+(h_p)_z\overline T=0$.
Since $h_p$ is an orientation-preserving diffeomorphism,
$|(h_p)_z|>|(h_p)_{\bar z}|$, and therefore $T=0$.
This is the harmonic map equation.

Changing variables by $h_p$ gives
\[
 D_{\widehat\sigma_p}(h_p)
 =\int_Y\omega_p\IK_{f_p}\,d\sigma_Y
 =\frac{G_p}{c_p}=G_p^{1/p}.
\]
Finally $c_p^{p'}=G_p$, which proves the first identity in
\eqref{eq:dual-weight}; the area bound follows from H\"older's
inequality.
\end{proof}

The weight $\omega_p$ is precisely the nonnegative H\"older dual
weight of $\IK_{f_p}\in L^p(Y,d\sigma_Y)$: it attains equality in
the dual pairing with the unit ball of $L^{p'}$. Thus the same
normalisation that retains the size of $\Psi_p$ selects a canonical
scale for the target metric. At $p=1$, the weight is simply one.
For finite $p$, these metrics depend smoothly on the parameters by
Proposition~\ref{prop:finite-smooth}.

\subsection{Geometry in trajectory coordinates}
Suppose $X\ne Y$, and work away from the zeros of
$q_p=\Psi_p(X,Y)$. Choose a natural coordinate $\zeta=x+iy$ in
which $q_p=d\zeta^2$, and put
\[
 v_p=-\log|\mu_{h_p}|>0,\qquad \IK_{h_p}=\coth v_p.
\]
Multiplying \eqref{eq:pullback-metric} by
$\omega_p\circ h_p=c_p^{-1}\coth^{p-1}v_p$ gives
\begin{align}
 h_p^*\widehat\sigma_p
 &=2(\cosh v_p+1)\,dx^2
   +2(\cosh v_p-1)\,dy^2\notag\\
 &=4\cosh^2(v_p/2)\,dx^2
   +4\sinh^2(v_p/2)\,dy^2.\label{eq:trajectory-metric}
\end{align}
The horizontal and vertical trajectories are therefore the
orthogonal principal directions of stretch into
$(Y,\widehat\sigma_p)$. Their squared stretch factors, measured
relative to $|d\zeta|^2$, differ by the constant four. The entire
remaining local freedom is the scalar field $v_p$. Equivalently,
\begin{equation}\label{eq:effective-pullback}
 h_p^*\widehat\sigma_p
 =2\cosh v_p\,|q_p|+2\operatorname{Re}q_p.
\end{equation}
Here $|q_p|$ denotes the conformal metric
$|\varphi_p(z)||dz|^2$, and $\operatorname{Re}q_p$ the associated
real symmetric tensor. The coordinates for the unit differential
$q_p/\|q_p\|_1$ differ only by a constant scale and define the same
trajectories.

The trajectory images need not individually be geodesics. Rather,
harmonicity says that their covariant accelerations balance:
\[
 \nabla_x(h_p)_x+\nabla_y(h_p)_y=0,
\]
where the connection is that of $\widehat\sigma_p$. This is the
local meaning of the harmonic map equation in the orthogonal
trajectory net.

There is also a scalar curvature description. Let
$\widehat\kappa_p$ be the Gaussian curvature of
$\widehat\sigma_p$. For an orthogonal metric $E\,dx^2+F\,dy^2$,
\[
 \kappa=-\frac{1}{2\sqrt{EF}}
 \left\{\partial_x\left(\frac{F_x}{\sqrt{EF}}\right)
       +\partial_y\left(\frac{E_y}{\sqrt{EF}}\right)\right\}.
\]
In \eqref{eq:trajectory-metric}, $\sqrt{EF}=2\sinh v_p$,
$F_x/\sqrt{EF}=(v_p)_x$, and
$E_y/\sqrt{EF}=(v_p)_y$. Hence
\begin{equation}\label{eq:effective-curvature}
 \widehat\kappa_p\circ h_p
 =-\frac{\Delta v_p}{4\sinh v_p},
 \qquad
 \Delta v_p+4(\widehat\kappa_p\circ h_p)\sinh v_p=0.
\end{equation}
Here $\Delta=\partial_x^2+\partial_y^2$ in the natural coordinate.
At $p=1$, this is the usual equation $\Delta v_1=4\sinh v_1$
for a harmonic map into a hyperbolic surface. The sign at other
exponents is analysed in Section~\ref{sec:curvature-sign}.

\subsection{The conformal part and the tree part}
Formula \eqref{eq:effective-pullback} can be rewritten in a form
that underlies everything in
Sections~\ref{sec:harmonic-metrics}--\ref{sec:midpoints}. In a
natural coordinate $\zeta=x+iy$ for a quadratic differential $q$ we
have $|q|=dx^2+dy^2$ and $\operatorname{Re}q=dx^2-dy^2$, so that
\[
 |q|+\operatorname{Re}q=2\,dx^2=2(\operatorname{Re}\sqrt q\,)^2 .
\]
The symmetric tensor $(\operatorname{Re}\sqrt q\,)^2$ is globally
defined, since $\operatorname{Re}\sqrt q$ is defined up to sign. It
is the square of the transverse measure of the vertical measured
foliation $\cF_v(q)$, and it vanishes at the zeros of $q$.

\begin{lemma}[Decomposition]\label{lem:decomposition}
Let $1\leq p<\infty$, $q=\Psi_p(X,Y)$ and $h=h_p$, and write
$\widehat\sigma_p=\widehat\rho_p(w)|dw|^2$. Then
\begin{equation}\label{eq:decomposition}
 h^*\widehat\sigma_p=\tau_p+4(\operatorname{Re}\sqrt q\,)^2,
 \qquad
 \tau_p=\widehat\rho_p(h)\bigl(|h_z|-|h_{\bar z}|\bigr)^2|dz|^2 .
\end{equation}
The tensor $\tau_p$ is a continuous, strictly positive conformal
metric on $X$, and
\begin{equation}\label{eq:tau-area}
 \Area(X,\tau_p)=E_p-2\|q\|_1 .
\end{equation}
If $X\ne Y$, then $\tau_p=4\sinh^2(v_p/2)\,|q|$ off the zeros of $q$,
and
\begin{equation}\label{eq:energy-area}
 E_p=2\int_X\cosh v_p\,|q|,\qquad
 \Area(Y,\widehat\sigma_p)=2\int_X\sinh v_p\,|q| ,
\end{equation}
where $|q|$ denotes the area measure $|\varphi|\,dA_z$. In all cases
\begin{equation}\label{eq:energy-sandwich}
 2\|\Psi_p\|_1<E_p\leq2\|\Psi_p\|_1+\Area(Y,\widehat\sigma_p)
 \leq2\|\Psi_p\|_1+A^{1/p}.
\end{equation}
\end{lemma}
\begin{proof}
The pullback of a conformal metric is
\[
 h^*\widehat\sigma_p
 =\widehat\rho_p(h)\bigl(|h_z|^2+|h_{\bar z}|^2\bigr)|dz|^2
  +2\operatorname{Re}\bigl(\widehat\rho_p(h)h_z
        \overline{h_{\bar z}}\,dz^2\bigr).
\]
By Proposition~\ref{prop:harmonic-metric} the last term is
$2\operatorname{Re}q$, and $|q|=\widehat\rho_p(h)|h_z||h_{\bar z}||dz|^2$.
Hence
\[
 h^*\widehat\sigma_p
 =\widehat\rho_p(h)\bigl(|h_z|-|h_{\bar z}|\bigr)^2|dz|^2
  +2\bigl(|q|+\operatorname{Re}q\bigr)
 =\tau_p+4(\operatorname{Re}\sqrt q\,)^2 .
\]
Positivity of $\tau_p$ is the inequality $|h_z|>|h_{\bar z}|$, and
continuity is clear. The Dirichlet energy density of $h$ is
$\widehat\rho_p(h)(|h_z|^2+|h_{\bar z}|^2)$, that is, the density of
$\tau_p$ plus twice that of $|q|$; integrating and using
\eqref{eq:weighted-energy} gives \eqref{eq:tau-area}. If $X\ne Y$,
comparison with \eqref{eq:trajectory-metric} gives
$\tau_p=4\sinh^2(v_p/2)|q|$, the Dirichlet density
$2\cosh v_p\,|q|$, and the area density
$4\cosh(v_p/2)\sinh(v_p/2)|q|=2\sinh v_p\,|q|$ for
$h^*\widehat\sigma_p$. This is \eqref{eq:energy-area}. Finally
$0<\cosh v-1<\sinh v$ for $v>0$ gives
$0<\Area(X,\tau_p)<\Area(Y,\widehat\sigma_p)$ when $X\ne Y$, while for
$X=Y$ we have $q=0$ and $\tau_p=h^*\widehat\sigma_p$. With
\eqref{eq:tau-area} and the area bound in \eqref{eq:dual-weight},
which also holds at $p=1$, this proves \eqref{eq:energy-sandwich}.
\end{proof}

The inequalities \eqref{eq:energy-sandwich} sharpen
\eqref{eq:proper-root}. At $p=1$ they are the classical comparison
between the energy of a harmonic map and the norm of its Hopf
differential \cite{Wolf,Min}. We call $\tau_p$ the conformal part
and $4(\operatorname{Re}\sqrt q\,)^2$ the tree part of the
pulled-back metric: the second is the pullback of the metric of the
$\IR$-tree dual to $\cF_v(q)$ with its distances multiplied by two,
under the projection along the leaves. Domination by this tree metric
also underlies the energy comparison for hyperbolic harmonic-map
rays in \cite[Lemma 9.3]{PW}. The master inequality below retains the
positive conformal remainder and applies to every finite exponent.

\subsection{A Dirichlet principle}\label{sec:dirichlet}
Let $q\in Q(X)$ be nonzero, let $X'\in\Teich$, and let
$\chi:X'\to X$ be a continuous map of class $W^{1,2}$ in the homotopy
class determined by the markings. In local coordinates $w$ on $X'$
and $x$ on $X$, with $q=\varphi(x)\,dx^2$, put
\begin{equation}\label{eq:foliation-energy}
 e_q(\chi)
 =|\varphi(\chi)|\bigl(|\chi_w|^2+|\chi_{\bar w}|^2\bigr)
  +2\operatorname{Re}\bigl(\varphi(\chi)\chi_w\chi_{\bar w}\bigr)
 =\Bigl|\sqrt{\varphi(\chi)}\,\chi_w
        +\overline{\sqrt{\varphi(\chi)}\,\chi_{\bar w}}\Bigr|^2 .
\end{equation}
The density $e_q(\chi)\,dA_w$ is invariant under conformal changes of
both coordinates. Where $\varphi(\chi)\ne0$ and $\zeta$ is a natural
coordinate for $q$, it equals
$|\nabla(\operatorname{Re}\zeta\circ\chi)|^2\,dA_w$. Thus
$\int_{X'}e_q(\chi)\,dA_w$ is the Dirichlet integral of the transverse
measure $|\operatorname{Re}\sqrt q\,|$ pulled back by $\chi$. If
$\chi$ is a diffeomorphism, the pulled-back object is a measured
foliation on $X'$ in the class of $\cF_v(q)$, and the following lemma
is the Dirichlet principle (minimal norm property) for measured
foliations \cite{G84,GL}. We need it for Sobolev maps and include a
proof.

\begin{lemma}[Dirichlet principle]\label{lem:dirichlet}
For $q$, $X'$ and $\chi$ as above,
\begin{equation}\label{eq:dirichlet}
 \int_{X'}e_q(\chi)\,dA_w\ \geq\ \Ext_{X'}(\cF_v(q)).
\end{equation}
In particular, if $X'=X$ and $\chi$ is homotopic to the identity,
then $\int_Xe_q(\chi)\,dA_w\geq\|q\|_1$.
\end{lemma}
\begin{proof}
By the theorem of Hubbard and Masur \cite{HM} there is a unique
$q'\in Q(X')$ whose vertical measured foliation is equivalent to
$\cF_v(q)$, transported by the markings, and
$\Ext_{X'}(\cF_v(q))=\|q'\|_1$ \cite{Ke,GM}.

Lift to the universal covers, on which the deck groups are identified
with $\pi_1(F)$ by the markings, and let $\widetilde\chi$ be the
equivariant lift of $\chi$. Let $T_q$ be the $\IR$-tree dual to the
vertical foliation of the lifted differential $\widetilde q$: the
metric space associated with the pseudo-distance
\[
 d_q(a,b)=\inf_\gamma\int_\gamma|\operatorname{Re}\sqrt{\widetilde q}\,|,
\]
the infimum being over paths from $a$ to $b$. Write
$\pi_q:\widetilde X\to T_q$ for the projection, and define $T_{q'}$,
$\pi_{q'}$ in the same way on $\widetilde X'$; see
\cite{Wolf96} and \cite[Section 2.2, p.~78]{GWtrees}.
A nonsingular horizontal trajectory arc of $\widetilde q'$ of
$|q'|^{1/2}$-length $\ell$ projects isometrically to a segment of
$T_{q'}$. Indeed, the complete singular flat metric on the universal
cover has cone angles at least $2\pi$. Its horizontal arcs and the
simple paths in a vertical leaf are geodesics, so a horizontal arc cannot
meet the same vertical leaf twice: that would give a geodesic bigon.
The projection therefore has no backtracking, and its length is its
transverse measure, namely $\ell$. Further, equivalence of the two
measured foliations gives an equivariant isometry
$\iota:T_q\to T_{q'}$: isotopies and Whitehead moves do not change
the metric tree or its deck-group action
\cite[Section 2.2, p.~78]{GWtrees}.

The maps $U=\pi_{q'}$ and
$V=\iota\circ\pi_q\circ\widetilde\chi$ from $\widetilde X'$ to $T_{q'}$
are continuous and equivariant for the same action. Their distance
descends to the compact surface $X'$, so
$D=\sup d_{T_{q'}}(U,V)<\infty$. Let $\beta:[0,\ell]\to\widetilde X'$
be a horizontal arc of $\widetilde q'$, parametrised by arclength,
along which $\widetilde\chi$ is absolutely continuous. Since $\pi_q$
does not increase the transverse measure,
\begin{equation}\label{eq:length-area-arc}
 \ell-2D\leq d_{T_{q'}}\bigl(V(\beta(0)),V(\beta(\ell))\bigr)
 \leq\int_{\widetilde\chi\circ\beta}
        |\operatorname{Re}\sqrt{\widetilde q}\,|
 \leq\int_0^\ell\epsilon(\beta(s))\,ds ,
\end{equation}
where $\epsilon\geq0$ is defined by
$\epsilon^2|q'|=e_q(\chi)\,dA_w$; in a natural coordinate
$\xi+i\eta$ for $q'$ the integrand of the middle integral is
$|\partial_\xi(\operatorname{Re}\zeta\circ\chi)|\leq\epsilon$, and it
vanishes where $\chi$ meets a zero of $q$.

To integrate \eqref{eq:length-area-arc} over the arcs, pass to the
double cover of $X'$ on which $q'$ is the square of a holomorphic
one-form. Its horizontal unit-speed flow $\Phi_s$ preserves the area
$|q'|$ and is defined for all time off a set of measure zero.
By the absolute continuity of Sobolev functions on almost every line
of a natural coordinate chart, \eqref{eq:length-area-arc} applies to
$s\mapsto\Phi_s(z)$, $0\leq s\leq\ell$, for almost every $z$. Fubini's
theorem and invariance of the area give
\[
 (\ell-2D)\|q'\|_1
 \leq\int_{X'}\int_0^\ell\epsilon(\Phi_s(z))\,ds\,|q'|(z)
 =\ell\int_{X'}\epsilon\,|q'| ,
\]
where the factor two from the double cover has been cancelled.
Divide by $\ell$ and let $\ell\to\infty$. The Cauchy--Schwarz
inequality then gives
\[
 \|q'\|_1^2\leq\Bigl(\int_{X'}\epsilon\,|q'|\Bigr)^2
 \leq\|q'\|_1\int_{X'}\epsilon^2|q'|
 =\|q'\|_1\int_{X'}e_q(\chi)\,dA_w ,
\]
which is \eqref{eq:dirichlet}. If $X'=X$ then $q'=q$.
\end{proof}

When $X'=X$, the degree formula gives
$\int_X|\varphi(\chi)|J_\chi\,dA_w=\|q\|_1$, and therefore
\begin{equation}\label{eq:RS-relation}
 \int_Xe_q(\chi)\,dA_w-\|q\|_1
 =2\int_X\Bigl\{|\varphi(\chi)||\chi_{\bar w}|^2
   +\operatorname{Re}\bigl(\varphi(\chi)\chi_w\chi_{\bar w}\bigr)
   \Bigr\}\,dA_w .
\end{equation}
The right side is twice the Reich--Strebel functional of
\cite[Section 2.5]{MYI}. For monotone $\chi$,
Lemma~\ref{lem:dirichlet} with $X'=X$ is therefore the Reich--Strebel
comparison proved there by approximation with homeomorphisms.

\subsection{The master inequality}
\begin{proposition}[Master inequality]\label{prop:master}
Let $1\leq p<\infty$, $X,Y\in\Teich$, $q=\Psi_p(X,Y)$, $h=h_p(X,Y)$ and
$\widehat\sigma_p=\widehat\sigma_p(X,Y)$. Let $X'\in\Teich$ and let
$H:X'\to Y$ be a continuous map of class $W^{1,2}$ in the marked
class. Put $\chi=h^{-1}\circ H:X'\to X$ and write
$\tau_p=\tau_p(x)|dx|^2$. Then
\begin{equation}\label{eq:master-identity}
 D_{\widehat\sigma_p}(H)=\Area(X,\tau_p)
 +2\int_{X'}\tau_p(\chi)|\chi_{\bar w}|^2\,dA_w
 +2\int_{X'}e_q(\chi)\,dA_w ,
\end{equation}
and consequently
\begin{equation}\label{eq:master}
 D_{\widehat\sigma_p}(H)\ \geq\ E_p(X,Y)
 +2\bigl(\Ext_{X'}(\cF_v(q))-\Ext_X(\cF_v(q))\bigr)
 +2\int_{X'}\tau_p(\chi)|\chi_{\bar w}|^2\,dA_w .
\end{equation}
If $q=0$, the terms involving $q$ are understood to be zero.
\end{proposition}
\begin{proof}
Since $h^{-1}$ is smooth, $\chi$ is continuous, of class $W^{1,2}$,
and of degree one. The Dirichlet density of $H=h\circ\chi$ for
$\widehat\sigma_p$ is one half of the trace, with respect to
$|dw|^2$, of $\chi^*(h^*\widehat\sigma_p)$. By
\eqref{eq:decomposition} this is the sum of the corresponding
quantities for $\tau_p$ and for $4(\operatorname{Re}\sqrt q\,)^2$.
The first is
\[
 \tau_p(\chi)\bigl(|\chi_w|^2+|\chi_{\bar w}|^2\bigr)
 =\tau_p(\chi)J_\chi+2\tau_p(\chi)|\chi_{\bar w}|^2 ,
\]
and the second is $2e_q(\chi)$, by the description of $e_q$ in a
natural coordinate; at points mapped to zeros of $q$ both sides
vanish. The degree formula
$\int_{X'}\tau_p(\chi)J_\chi\,dA_w=\Area(X,\tau_p)$ holds for
continuous $W^{1,2}$ maps of degree one and continuous two-forms: it
holds for smooth maps, and $\chi$ is a limit of smooth maps uniformly
and in $W^{1,2}$. This proves \eqref{eq:master-identity}.
Lemma~\ref{lem:dirichlet}, \eqref{eq:tau-area} and
$\Ext_X(\cF_v(q))=\|q\|_1$ give \eqref{eq:master}.
\end{proof}

With $X'=X$, \eqref{eq:master-identity} and \eqref{eq:RS-relation}
give the exact formula
$D_{\widehat\sigma_p}(H)-D_{\widehat\sigma_p}(h_p)
=2\int_X\tau_p(\chi)|\chi_{\bar w}|^2+4\mathcal R_q(\chi)$, where
$\mathcal R_q$ is the Reich--Strebel functional. This is the identity
behind the comparison theorems of Part I, at $p=1$ and for the metric
$\widehat\sigma_p$.

\subsection{The duality theorem}
We need one standard fact about inverses.

\begin{lemma}[Inverse energy]\label{lem:inverse-energy}
Let $g:Y\to X$ be an orientation-preserving homeomorphism of finite
distortion with $\IK_g\in L^1(\sigma_Y)$. Then $H=g^{-1}$ belongs to
$W^{1,2}(X,Y)$, and for every bounded Borel function $\omega\geq0$ on
$Y$,
\begin{equation}\label{eq:inverse-energy}
 D_{\omega\sigma_Y}(H)\leq\int_Y\omega\,\IK_g\,d\sigma_Y .
\end{equation}
\end{lemma}
\begin{proof}
The inverse of a planar Sobolev homeomorphism of finite distortion
with integrable distortion is a $W^{1,2}$ homeomorphism of finite
distortion \cite[Theorem 1.3]{HK}; see also \cite{AIMO,HKO}. Thus
$DH=0$ almost everywhere on $\{J_H=0\}$. A planar $W^{1,2}$
homeomorphism satisfies Lusin's condition $N$ and the area formula;
see \cite[Section 2.2, p.~235]{HKO}. At a point $w$ where $H$ is
differentiable with $J_H(w)>0$, the map $g$ is differentiable at
$H(w)$ with the inverse derivative, so
$\IK_g(H(w))=\IK_H(w)$ for almost every such $w$. Therefore
\[
 D_{\omega\sigma_Y}(H)
 =\int_{\{J_H>0\}}\omega(H)\rho_Y(H)\IK_HJ_H\,dA_w
 =\int_{H(\{J_H>0\})}\omega\,\IK_g\,d\sigma_Y ,
\]
which is at most the right side of \eqref{eq:inverse-energy}.
\end{proof}

For the metric formulation, write
\[
 \mathcal M(X,Y)=\{H\in C^0(X,Y)\cap W^{1,2}(X,Y):
                  H\text{ is in the marked class}\}
\]
and, for $1\leq p<\infty$, put
\[
 \mathcal W_p(Y)=\{\omega\in C^\infty(Y):\omega>0,
                   \ \|\omega\|_{L^{p'}(\sigma_Y)}=1\},
 \qquad p'=\begin{cases}p/(p-1),&p>1,\\ \infty,&p=1.\end{cases}
\]
Only smooth positive metrics are needed in the outer maximisation.

\begin{theorem}[Duality]\label{thm:duality}
Let $1<p<\infty$ and $X,Y\in\Teich$.
\begin{enumerate}
\item[\textup{(i)}] The map $h_p:X\to(Y,\widehat\sigma_p)$ is the
 unique minimiser of $D_{\widehat\sigma_p}$ among all continuous maps
 $X\to Y$ of class $W^{1,2}$ in the marked class, and
 $D_{\widehat\sigma_p}(h_p)=E_p(X,Y)$.
\item[\textup{(ii)}] For every orientation-preserving homeomorphism
 $g:Y\to X$ of finite distortion in the marked class with
 $\IK_g\in L^1(\sigma_Y)$,
 \[
 \int_Y\omega_p\IK_g\,d\sigma_Y\geq
 \int_Y\omega_p\IK_{f_p}\,d\sigma_Y=E_p(X,Y),
 \]
 with equality only for $g=f_p$.
\item[\textup{(iii)}] For every measurable $\omega\geq0$ with
 $\|\omega\|_{L^{p'}(\sigma_Y)}\leq1$,
 \[
 \int_Y\omega\,\IK_{f_p}\,d\sigma_Y\leq E_p(X,Y),
 \]
 with equality only for $\omega=\omega_p$ almost everywhere.
\item[\textup{(iv)}] With $\mathcal H_p$ the class of competitors of
 Theorem~\ref{thm:intro-duality},
 \[
 E_p(X,Y)=\min_{g\in\mathcal H_p}\|\IK_g\|_{L^p(\sigma_Y)}
 =\max_{\substack{\omega\geq0\\\|\omega\|_{L^{p'}(\sigma_Y)}\leq1}}\
   \inf_{g\in\mathcal H_p}\int_Y\omega\,\IK_g\,d\sigma_Y ,
 \]
 and the maximum is attained only at $\omega=\omega_p$ almost
 everywhere.
\item[\textup{(v)}] The same value is the Dirichlet max--min over
 smooth conformal metrics:
 \begin{equation}\label{eq:dirichlet-duality}
 E_p(X,Y)=\max_{\omega\in\mathcal W_p(Y)}\
       \inf_{H\in\mathcal M(X,Y)}D_{\omega\sigma_Y}(H).
 \end{equation}
 The unique maximising density is $\omega_p$, and the unique
 minimiser for that metric is $h_p$.
\end{enumerate}
In particular Theorem~\ref{thm:intro-duality} holds.
\end{theorem}
\begin{proof}
(i) Apply Proposition~\ref{prop:master} with $X'=X$. For a competitor
$H$, \eqref{eq:master} reads
\[
 D_{\widehat\sigma_p}(H)\geq E_p(X,Y)
 +2\int_X\tau_p(\chi)|\chi_{\bar w}|^2\,dA_w ,
 \qquad\chi=h_p^{-1}\circ H ,
\]
and $D_{\widehat\sigma_p}(h_p)=E_p$ by \eqref{eq:weighted-energy}.
If equality holds, then $\chi_{\bar w}=0$ almost everywhere, because
$\tau_p>0$. By Weyl's lemma $\chi$ is holomorphic, and it has degree
one. It is therefore a conformal automorphism of $X$ homotopic to the
identity, hence the identity, and $H=h_p$.

(ii) By Lemma~\ref{lem:inverse-energy}, $H=g^{-1}$ is an admissible
competitor in (i) and
$\int_Y\omega_p\IK_g\,d\sigma_Y\geq D_{\widehat\sigma_p}(H)\geq E_p$.
Equality forces $H=h_p$. The value at $g=f_p$ is $G_p/c_p=E_p$.

(iii) This is H\"older's inequality,
$\int_Y\omega\,\IK_{f_p}\leq\|\omega\|_{p'}\|\IK_{f_p}\|_p$. Equality
requires $\omega^{p'}$ to be proportional to $\IK_{f_p}^p$ and
$\|\omega\|_{p'}=1$, that is, $\omega=\omega_p$ by
\eqref{eq:dual-weight}.

(iv) For every admissible $\omega$, (iii) gives
$\inf_g\int_Y\omega\,\IK_g\leq\int_Y\omega\,\IK_{f_p}\leq E_p$, and
for $\omega=\omega_p$ the infimum equals $E_p$ by (ii). If the
infimum for some $\omega$ equals $E_p$, then
$\int_Y\omega\,\IK_{f_p}\geq E_p$, and (iii) gives
$\omega=\omega_p$ almost everywhere.

(v) For every $\omega\in\mathcal W_p(Y)$, the smooth map $h_p$ is a
competitor, and change of variables and H\"older's inequality give
\[
 \inf_{H\in\mathcal M(X,Y)}D_{\omega\sigma_Y}(H)
 \leq D_{\omega\sigma_Y}(h_p)
 =\int_Y\omega\,\IK_{f_p}\,d\sigma_Y
 \leq E_p(X,Y).
\]
For $\omega=\omega_p$, (i) gives equality and the unique minimiser
$h_p$. If another smooth positive density attains the maximum, both
inequalities in this display are equalities, so (iii) implies
$\omega=\omega_p$ almost everywhere, hence everywhere by continuity.
\end{proof}

The inequality in (ii) can also be read off from Part I: it is the
intermediate inequality in the proof of the comparison lemma
\cite[Lemma 1]{MYI}, before convexity of $t\mapsto t^p$ is used, and
that proof needs only $\IK_g\in L^1$. Statement (i) is also an
instance of the theorem of Coron and H\'elein
\cite[Theorem 3$'$, p.~184]{CH} that a harmonic diffeomorphism
between closed Riemannian surfaces of genus at least two is the
unique energy minimiser in its homotopy class, with no curvature
hypothesis. Thus Part I, Coron--H\'elein and H\"older's inequality
already give the finite-exponent duality. The proof above also gives
the stability estimate and the comparison between different source
surfaces in \eqref{eq:master}.

\begin{proposition}[The exponent one]\label{prop:duality-one}
Let $\mathcal H_1$ be the marked orientation-preserving
homeomorphisms $g:Y\to X$ of finite distortion with
$\IK_g\in L^1(\sigma_Y)$. Then
\begin{align}
 E_1(X,Y)
 &=\min_{H\in\mathcal M(X,Y)}D_{\sigma_Y}(H)\notag\\
 &=\max_{\omega\in\mathcal W_1(Y)}\
       \inf_{H\in\mathcal M(X,Y)}D_{\omega\sigma_Y}(H)\notag\\
 &=\max_{0\leq\omega\leq1}\
       \inf_{g\in\mathcal H_1}\int_Y\omega\,\IK_g\,d\sigma_Y .
       \label{eq:duality-one}
\end{align}
The first minimum is attained only by $h_1$, and the last two
maxima only by $\omega=1$ (almost everywhere for measurable
weights). The corresponding minimum in $g$ is attained only by
$f_1$.
\end{proposition}
\begin{proof}
The proof of Theorem~\ref{thm:duality}\,(i), using
\eqref{eq:master}, applies without change at $p=1$ and proves the
first equality and its uniqueness assertion. The inverse-energy
lemma then gives
$\int_Y\IK_g\,d\sigma_Y\geq E_1$, with equality only for $g=f_1$.
For any measurable $0\leq\omega\leq1$,
\[
 \int_Y\omega\,\IK_{f_1}\,d\sigma_Y\leq E_1,
 \qquad
 E_1-\int_Y\omega\,\IK_{f_1}\,d\sigma_Y
   =\int_Y(1-\omega)\IK_{f_1}\,d\sigma_Y.
\]
Since $\IK_{f_1}\geq1$, equality holds only when $\omega=1$
almost everywhere. Testing the two infima with $h_1$ and $f_1$,
respectively, proves their upper bounds and uniqueness of a
maximising weight. The choice $\omega=1$ attains both bounds by
the first part of the proof. For smooth weights, almost-everywhere
equality is everywhere equality.
\end{proof}

\subsection{The Gerstenhaber--Rauch principle}
For a bounded Borel function $\omega\geq0$ on $Y$ which is not almost
everywhere zero, let
\[
 \mathfrak r_X(\omega)=\inf_g
 \frac{\int_Y\omega\,\IK_g\,d\sigma_Y}{\int_Y\omega\,d\sigma_Y},
\]
the infimum being over quasiconformal homeomorphisms $g:Y\to X$ in
the marked class. For smooth positive $\omega$ this is the least
Dirichlet energy, per unit area of the metric $\omega\sigma_Y$, of the
inverses of such maps.

\begin{corollary}[Gerstenhaber--Rauch principle]\label{cor:GR}
For $1\leq p<\infty$,
\begin{equation}\label{eq:GR-chain}
 R_p(X,Y)\ \leq\ \mathfrak r_X(\omega_p)\ \leq\
 \sup_\omega\mathfrak r_X(\omega)\ \leq\ M(X,Y).
\end{equation}
Consequently $\sup_\omega\mathfrak r_X(\omega)=M
=\frac12(K_{\rm qc}+K_{\rm qc}^{-1})$. This supremum is unchanged
if the weights are restricted to smooth positive functions, and
\begin{equation}\label{eq:GR-dirichlet}
 \sup_{\substack{\omega\in C^\infty(Y),\ \omega>0\\
                 \int_Y\omega\,d\sigma_Y=1}}
 \ \inf_{H\in\mathcal M(X,Y)}D_{\omega\sigma_Y}(H)=M(X,Y).
\end{equation}
The smooth unit-area metrics
$\widehat\sigma_p/\Area(Y,\widehat\sigma_p)$ form a maximising
family in \eqref{eq:GR-dirichlet}. If $X\ne Y$, neither supremum
is attained by a smooth positive metric.
\end{corollary}
\begin{proof}
By Theorem~\ref{thm:duality}\,(ii) and
Proposition~\ref{prop:duality-one}, the
infimum defining $\mathfrak r_X(\omega_p)$ is attained at $f_p$ and
$\mathfrak r_X(\omega_p)=E_p/\int_Y\omega_p\,d\sigma_Y$. The area
bound in \eqref{eq:dual-weight} gives
$\mathfrak r_X(\omega_p)\geq A^{-1/p}E_p=R_p$. For the last
inequality in \eqref{eq:GR-chain}, the Teichm\"uller map $f_T$ has
$\IK_{f_T}=M$ almost everywhere, so
$\int_Y\omega\,\IK_{f_T}\,d\sigma_Y=M\int_Y\omega\,d\sigma_Y$ for
every $\omega$. Since $\omega_p$ is smooth and positive and
$R_p\to M$ by \eqref{eq:uniform-roots}, restriction to such weights
does not change the supremum.

For the Dirichlet formulation, the unit-area weight
$\widetilde\omega_p=\omega_p/\int_Y\omega_p\,d\sigma_Y$ has minimum
energy $E_p/\int_Y\omega_p\,d\sigma_Y\geq R_p$ by
Theorem~\ref{thm:duality}\,(i), also at $p=1$ by
Proposition~\ref{prop:duality-one}. Conversely, the inverse
Teichm\"uller map $h_T$ is an admissible competitor and has energy
$M\int_Y\omega\,d\sigma_Y$ for every smooth positive $\omega$.
This proves \eqref{eq:GR-dirichlet} and the assertion about the
maximising family.

It remains to prove nonattainment by smooth positive metrics when
$X\ne Y$. Suppose that such a metric $\omega\sigma_Y$ attains
one of the two suprema. The map $h_T$ attains the upper bound just
used; it must therefore minimise energy in the corresponding
competitor class. In either class, postcomposition of $h_T$ by a
smooth target diffeomorphism supported away from the terminal zeros
is an admissible variation. Thus $h_T$ is harmonic away from the
zeros. Let $\Phi_T^X,\Phi_T^Y$ be the unit initial and terminal
Teichm\"uller differentials, with the phases and area-preserving
natural coordinates used in \eqref{eq:unit-affine}. In these
coordinates,
\[
 \eta\circ h_T(\zeta)=a\zeta+b\overline\zeta+\text{constant},
 \qquad a=\cosh d_T(X,Y),\quad b=\sinh d_T(X,Y)>0.
\]
Write $\omega\sigma_Y=\lambda(\eta)|d\eta|^2$ off the terminal
zeros. The Hopf differential of $h_T$ is then
$ab\lambda(h_T(\zeta))\,d\zeta^2$. Its quotient by
$\Phi_T^X=d\zeta^2$ is holomorphic and positive real, hence
constant on the connected complement of the initial zeros.
Consequently $\omega\sigma_Y$ is a positive constant multiple of
$|\Phi_T^Y|$ off the terminal zeros. Both tensors are continuous on
$Y$, so this equality extends across the zeros. But
$\Phi_T^Y$ has total zero order $4g-4>0$, contradicting strict
positivity of $\omega\sigma_Y$.
\end{proof}

Formula \eqref{eq:GR-dirichlet} is the Dirichlet formulation of
Gerstenhaber and Rauch \cite{GR}. For $X\ne Y$, the convergence of
$\widehat\sigma_p$ to the unit-area terminal flat metric, and the
rate $\log M-\log R_p=D_\infty/p+o(1/p)$, are proved in
Section~\ref{sec:flat}. The corresponding values
$\mathfrak r_X(\omega_p)$ have error $o(1/p)$ by
Corollary~\ref{cor:GR-rate}. Thus the smooth metrics form a maximising
family whose limit is singular; they are not smooth maximisers of
the endpoint problem.

\begin{remark}[Cross inequalities]\label{rem:cross}
Theorem~\ref{thm:duality}\,(ii) says that
$\int_Y\IK_{f_p}^{\,p-1}(\IK_g-\IK_{f_p})\,d\sigma_Y\geq0$ for every
competitor $g$. With $g=f_T$ this shows that the mean of
$\IK_{f_p}$ with respect to the area of $\widehat\sigma_p$ is at most
$M$, although $\sup\IK_{f_p}\geq M$. With $g=f_r$ it gives
$\int_Y\IK_{f_p}^{\,p-1}\IK_{f_r}\,d\sigma_Y\geq G_p$ for all
$p,r\in[1,\infty)$.
\end{remark}

\begin{remark}[Other integrands]\label{rem:integrands}
The argument is not special to powers. Let $\mathcal A$ be a convex
function of class $C^\infty$ on $[1,\infty)$ with $\mathcal A'>0$,
and define its Legendre transform on this domain by
\[
 \mathcal A^*(s)=\sup_{t\geq1}\{st-\mathcal A(t)\}.
\]
Suppose that $f:Y\to X$ is a smooth diffeomorphism in the marked
class whose inverse $h$ has holomorphic Ahlfors--Hopf differential
\[
 q=\mathcal A'(\IK_h)\rho_Y(h)h_z\overline{h_{\bar z}}\,dz^2,
\]
as for the exponential integrands of \cite{MY3}. Set
$\omega_* =\mathcal A'(\IK_f)$, which is smooth and strictly
positive. The calculation in
Proposition~\ref{prop:harmonic-metric} shows that $h$ is harmonic
for $\omega_*\sigma_Y$, with Hopf differential $q$.
The decomposition and Dirichlet-principle proof of
Theorem~\ref{thm:duality}\,(i)--(ii) then applies to this metric.
In particular $h$ is its unique energy minimiser in
$\mathcal M(X,Y)$, and
\begin{equation}\label{eq:general-weighted-comparison}
 \int_Y\omega_*\IK_g\,d\sigma_Y
 \geq\int_Y\omega_*\IK_f\,d\sigma_Y
\end{equation}
for every marked finite-distortion homeomorphism $g$ with
$\IK_g\in L^1$, with equality only for $g=f$.

For precision, let $\mathcal H_{\mathcal A}$ consist of such
homeomorphisms with finite $\mathcal A$-energy, and put
\[
 \mathcal W_{\mathcal A}
 =\{\omega\in L^\infty(Y):\omega\geq0,
                    \ \mathcal A^*(\omega)\in L^1(\sigma_Y)\}.
\]
Finite $\mathcal A$-energy implies $\IK_g\in L^1$, since
$\mathcal A(t)\geq\mathcal A(1)+\mathcal A'(1)(t-1)$.
For these classes all terms in the following formula are defined:
\begin{equation}\label{eq:general-duality}
 \min_{g\in\mathcal H_{\mathcal A}}
       \int_Y\mathcal A(\IK_g)\,d\sigma_Y
 =\max_{\omega\in\mathcal W_{\mathcal A}}\
       \inf_{g\in\mathcal H_{\mathcal A}}
       \int_Y\bigl(\omega\,\IK_g-\mathcal A^*(\omega)\bigr)
                       \,d\sigma_Y .
\end{equation}
The minimum is attained only by $f$, and the maximum is attained at
$\omega_*$. Indeed, convexity and
\eqref{eq:general-weighted-comparison} give
\[
 \int_Y\bigl(\mathcal A(\IK_g)-\mathcal A(\IK_f)\bigr)\,d\sigma_Y
 \geq\int_Y\omega_*(\IK_g-\IK_f)\,d\sigma_Y\geq0,
\]
with equality only for $g=f$. For any
$\omega\in\mathcal W_{\mathcal A}$, testing the inner infimum with
$f$ and applying Fenchel--Young gives the opposite max--min bound.
Finally
$\mathcal A^*(\omega_*)=\omega_*\IK_f-\mathcal A(\IK_f)$ is
bounded, so $\omega_*\in\mathcal W_{\mathcal A}$; at this weight
\eqref{eq:general-weighted-comparison} gives equality in
\eqref{eq:general-duality}.
\end{remark}

\section{The energy as a function of the source}\label{sec:support}
We now fix the target $Y$ and study $X\mapsto E_p(X,Y)$. The duality
theorem used the optimal metric of the pair $(X,Y)$ to test maps
from the same surface $X$. Testing maps from another surface $X'$
with the same metric gives a support inequality for the energy.

\subsection{The source derivative}
Here $T^*\Teich$ denotes the real cotangent bundle, identified
with $\Q$ by the pairing
\begin{equation}\label{eq:cotangent-pairing}
 \langle q,\mu\rangle
 =\operatorname{Re}\int_X q\mu,
\end{equation}
where $\mu$ represents a tangent vector to $\Teich$ at $X$.
Let $\vartheta$ be the tautological one-form and
$\Omega=-d\vartheta$ the canonical symplectic form.
The harmonic-energy first variation at $p=1$ is classical;
see \cite[Theorem 3.11]{DW}. The same calculation for the inverse
distortion energy gives the following formula at every finite
exponent.

\begin{theorem}[The source derivative of the root energy]\label{thm:energy-gradient}
Fix $Y$ and $1\leq p<\infty$, and recall that
$E_p(X,Y)=G_p(X,Y)^{1/p}$.
For every tangent Beltrami differential $\mu$ at $X$,
\begin{align}
 d_XG_p[\mu]
 &=-4\operatorname{Re}\int_X\Theta_p(X,Y)\mu,
       \label{eq:energy-first-variation}\\
 d_XE_p[\mu]
 &=-4\operatorname{Re}\int_X\Psi_p(X,Y)\mu.
       \label{eq:root-first-variation}
\end{align}
Consequently the graph
\begin{equation}\label{eq:lagrangian-graph}
 \mathcal L_{p,Y}
 =\{(X,\Psi_p(X,Y)):X\in\Teich\}
\end{equation}
is a smooth exact Lagrangian submanifold of $T^*\Teich$, with
primitive $-E_p(\,\cdot\,,Y)/4$.
\end{theorem}
\begin{proof}
For a fixed diffeomorphism $h:X\to Y$, the inverse energy is
\[
 I_p(h;g)=\int_X\IK_{g,h}^{p}J_{g,h}\,dA_g,
\]
where $g$ is a representative source metric and $J_{g,h}$ is the
Jacobian relative to $g$ and $\sigma_Y$. The measure
$J_{g,h}\,dA_g=h^*d\sigma_Y$ is independent of the source
metric. The energy is conformally invariant in $g$, so a variation
of the source conformal structure can be represented locally by
\[
 g_t=s_t|dz+t\mu\,d\bar z|^2+O(t^2).
\]
Write $e_{g,h}=\IK_{g,h}J_{g,h}$ for the Dirichlet energy density,
with the normalisation of this paper. Differentiating the inverse
metric matrix gives
\begin{equation}\label{eq:dirichlet-density-variation}
 \left.\frac{d}{dt}\right|_0(e_{g_t,h}\,dA_{g_t})
 =-4\operatorname{Re}
   \bigl(\rho_Y(h)h_z\overline{h_{\bar z}}\,\mu\bigr)\,dA_z.
\end{equation}
In particular, the derivative of the conformal factor $s_t$
cancels. Since $J_{g_t,h}\,dA_{g_t}$ is fixed, the variation
of $\IK_{g_t,h}^{p}J_{g_t,h}\,dA_{g_t}$ is
$p\IK_{g,h}^{p-1}$ times \eqref{eq:dirichlet-density-variation}.
Integrating and taking $h=h_p$ gives
$-4\operatorname{Re}\int_X\Theta_p\mu$.

Proposition~\ref{prop:finite-smooth} permits differentiation of
the minimum along any smooth source variation. The contribution
from varying $h_p$ vanishes by stationarity, leaving exactly the
fixed-map derivative just computed. This proves
\eqref{eq:energy-first-variation}. The chain rule and
\eqref{eq:Psi} give \eqref{eq:root-first-variation}.

If $s_{p,Y}(X)=(X,\Psi_p(X,Y))$ is the graph section, then
\[
 s_{p,Y}^*\vartheta=-\tfrac14d_XE_p(\,\cdot\,,Y),
 \qquad s_{p,Y}^*\Omega=0.
\]
The graph has half the dimension of $T^*\Teich$, so it is
Lagrangian, and the first identity proves exactness.
\end{proof}

For each finite $p$, these graphs are disjoint and cover $\Q$:
at each $X$, Theorem~\ref{thm:main} identifies every $q\in Q(X)$
with a unique target $Y$. The same theorem makes
\begin{equation}\label{eq:product-coordinates}
 \mathcal C_p:\Teich\times\Teich\longrightarrow T^*\Teich,
 \qquad \mathcal C_p(X,Y)=(X,\Psi_p(X,Y)),
\end{equation}
a smooth diffeomorphism. Hence the graphs form a smooth foliation
by exact Lagrangian submanifolds, transverse to the cotangent
fibres. This foliation depends smoothly on every finite exponent,
including one-sided dependence at $p=1$.

\subsection{The diagonal and properness}
\begin{corollary}\label{cor:critical}
Let $1\leq p<\infty$ and $Y\in\Teich$. The only critical point of
$E_p(\,\cdot\,,Y)$ is $X=Y$. It is the global minimum,
$E_p(Y,Y)=A^{1/p}$, and it is nondegenerate: for harmonic Beltrami
differentials $\mu,\nu$ at $Y$,
\begin{equation}\label{eq:source-hessian}
 \operatorname{Hess}_XE_p(\,\cdot\,,Y)\big|_{X=Y}[\mu,\nu]
 =4A^{1/p-1}g_{\rm WP}(\mu,\nu),
 \qquad
 g_{\rm WP}(\mu,\nu)
   =\operatorname{Re}\int_Y\rho_Y\mu\overline\nu\,dA_z .
\end{equation}
\end{corollary}
\begin{proof}
By \eqref{eq:root-first-variation} the critical points are the zeros
of $\Psi_p(\,\cdot\,,Y)$, and $\Psi_p$ vanishes precisely on the
diagonal. Since $\IK\geq1$, $E_p\geq A^{1/p}$ with equality only for a
conformal map. The Hessian at the critical point is
$-4\langle D_X\Psi_p[\mu],\nu\rangle$. Because $\Psi_p(X,X)=0$ for all
$X$, the derivatives of $\Psi_p$ in the two variables are intrinsically
defined on the diagonal and $D_X\Psi_p=-D_Y\Psi_p$ there.
Corollary~\ref{cor:diagonal-derivative} gives
$D_X\Psi_p[\mu]=-A^{1/p-1}\rho_Y\overline\mu\,dz^2$, and
\eqref{eq:source-hessian} follows.
\end{proof}

\begin{lemma}[Properness in the source]\label{lem:source-proper}
For every compact set $\mathcal K_0\subset\Teich$ there is $c_0>0$
such that, for all $Y\in\mathcal K_0$, all $X\in\Teich$ and all
$1\leq p\leq\infty$,
\begin{equation}\label{eq:source-proper}
 E_p(X,Y)\geq c_0A^{1/p-1}e^{2d_T(X,Y)} .
\end{equation}
\end{lemma}
\begin{proof}
Let $p<\infty$ and $h=h_p(X,Y)$. Changing variables and using
H\"older's inequality,
\[
 D_{\sigma_Y}(h)=\int_Y\IK_{f_p}\,d\sigma_Y\leq A^{1-1/p}E_p(X,Y).
\]
Let $\gamma$ be a simple closed curve. Consider the conformal metric
on $X$ whose length element is the operator norm of $Dh$ for
$\sigma_Y$. Every curve in the class of $\gamma$ has length at least
$\ell_Y(\gamma)$ in this metric, and its area is at most
$2D_{\sigma_Y}(h)$. The definition of extremal length gives
\[
 D_{\sigma_Y}(h)\geq\frac{\ell_Y(\gamma)^2}{2\Ext_X(\gamma)},
\]
which is Minsky's inequality \cite{Min}. The functions
$\ell_Y(\,\cdot\,)^2$ and $\Ext_Y(\,\cdot\,)$ extend continuously to
measured foliations, are homogeneous of degree two and are positive
off zero. By compactness of the projective space of measured
foliations there is $c_1>0$ with $\ell_Y(\gamma)^2\geq c_1\Ext_Y(\gamma)$
for all $\gamma$ and all $Y\in\mathcal K_0$. Kerckhoff's formula
\cite{Ke},
\begin{equation}\label{eq:kerckhoff}
 e^{2d_T(X,Y)}=\sup_\gamma\frac{\Ext_Y(\gamma)}{\Ext_X(\gamma)},
\end{equation}
now gives $D_{\sigma_Y}(h)\geq\frac{c_1}2e^{2d_T(X,Y)}$, and
\eqref{eq:source-proper} follows with $c_0=c_1/2$. The case
$p=\infty$ follows by letting $p\to\infty$.
\end{proof}

\begin{remark}\label{rem:fischer-tromba}
By Corollary~\ref{cor:critical} and Lemma~\ref{lem:source-proper},
$E_p(\,\cdot\,,Y)$ is a proper smooth function on $\Teich$ with a
single critical point, which is a nondegenerate minimum. This gives,
for each finite $p$, a proof that $\Teich$ is a cell. At $p=1$ it is
the proof of Fischer and Tromba \cite{FT}.
\end{remark}

\subsection{The support inequality}
The conformal part of the optimal metric gives a positive remainder
in the support inequality. For $1\leq p<\infty$ define
\begin{equation}\label{eq:conformal-coercivity}
 \varepsilon_p(X,Y)=\min_X\frac{\tau_p(X,Y)}{\sigma_X}>0,
\end{equation}
where $\tau_p$ is the conformal metric of
Lemma~\ref{lem:decomposition}. The ratio is a continuous positive
function on the compact surface $X$, so its minimum is positive.
We use no differentiability of this minimum with respect to the
parameters.

\begin{theorem}[Support inequality]\label{thm:support}
Let $1\leq p\leq\infty$ and $X,X',Y\in\Teich$, and put
$\cF=\cF_v(\Psi_p(X,Y))$. Then
\begin{equation}\label{eq:support}
 E_p(X',Y)\ \geq\ E_p(X,Y)
 +2\bigl(\Ext_{X'}(\cF)-\Ext_X(\cF)\bigr).
\end{equation}
Equality holds for $X'=X$, and for finite $p$ only for $X'=X$.
More precisely, for $1\leq p<\infty$,
\begin{align}\label{eq:support-coercive}
 E_p(X',Y)\ \geq{}& E_p(X,Y)
 +2\bigl(\Ext_{X'}(\cF)-\Ext_X(\cF)\bigr)\notag\\
 &+\varepsilon_p(X,Y)\bigl(E_1(X',X)-A\bigr).
\end{align}
If $X=Y$ the extremal length terms are zero; in this case
$\varepsilon_p(X,X)=A^{1/p-1}$.
\end{theorem}
\begin{proof}
Let $p<\infty$. Put $\omega=\omega_p(X,Y)$ and
$\widehat\sigma=\omega\sigma_Y$, and let $H=h_p(X',Y):X'\to Y$, a
smooth diffeomorphism in the marked class. Since
$\|\omega\|_{L^{p'}(\sigma_Y)}=1$ for $p>1$, and $\omega\equiv1$ for
$p=1$, H\"older's inequality and a change of variables give
\[
 E_p(X',Y)=\|\IK_{f_p(X',Y)}\|_{L^p(\sigma_Y)}
 \geq\int_Y\omega\,\IK_{f_p(X',Y)}\,d\sigma_Y
 =D_{\widehat\sigma}(H).
\]
Apply \eqref{eq:master} to $H$, with
$\chi=h_p(X,Y)^{-1}\circ H:X'\to X$. Write
$\sigma_X=\rho_X(z)|dz|^2$. The degree-one change of variables gives
\[
 D_{\sigma_X}(\chi)-A
 =2\int_{X'}\rho_X(\chi)|\chi_{\bar w}|^2\,dA_w .
\]
The harmonic map $h_1(X',X):X'\to X$ minimises this Dirichlet energy
in the marked class, with minimum $E_1(X',X)$. Consequently
\begin{align}\label{eq:conformal-defect-bound}
 2\int_{X'}\tau_p(\chi)|\chi_{\bar w}|^2\,dA_w
 &\geq\varepsilon_p(X,Y)\bigl(D_{\sigma_X}(\chi)-A\bigr)\notag\\
 &\geq\varepsilon_p(X,Y)\bigl(E_1(X',X)-A\bigr).
\end{align}
Together with \eqref{eq:master}, this proves
\eqref{eq:support-coercive}. Since $E_1(X',X)\geq A$, with equality
if and only if $X'=X$, it also proves \eqref{eq:support} and its
asserted equality case for finite $p$. When $X=Y$, the minimiser is
conformal, $G_p=A$ and $\omega_p=A^{1/p-1}$. Its pullback metric has
no tree part, so $\tau_p=A^{1/p-1}\sigma_X$, as asserted.

For $p=\infty$, let $p\to\infty$ in \eqref{eq:support}. The energies
converge by \eqref{eq:uniform-roots}, and
$\Psi_p(X,Y)\to\Psi_\infty(X,Y)$ in $Q(X)$ by Theorem~\ref{thm:main}.
The map $q\mapsto\cF_v(q)$ from $Q(X)$ to the space of measured
foliations is continuous \cite{HM}, extremal length is continuous on
the product of $\Teich$ with that space \cite{Ke}, and
$\Ext_X(\cF_v(q))=\|q\|_1$.
\end{proof}

\begin{remark}\label{rem:support-checks}
(a) Both sides of \eqref{eq:support} have the same differential at
$X'=X$. Indeed, Gardiner's formula \cite{G84,GM} for the variation of
extremal length is
\begin{equation}\label{eq:gardiner}
 d_X\Ext_X(\cF_v(q))[\mu]=-2\operatorname{Re}\int_Xq\mu ,
\end{equation}
where on the left the measured foliation is held fixed, and
$d_XE_p[\mu]=-4\operatorname{Re}\int_X\Psi_p\mu$ by
\eqref{eq:root-first-variation}.

(b) At $p=\infty$ the inequality is an elementary consequence of
Kerckhoff's formula \eqref{eq:kerckhoff}. The case $X=Y$ is immediate.
Otherwise let $K=e^{2d_T(X,Y)}$ and
$e_0=\Ext_X(\cF)=\frac14(K-K^{-1})$. By \eqref{eq:unit-affine} the
Teichm\"uller map carries $\cF$ to $(e_0/K)^{1/2}$ times the vertical
foliation of the unit terminal differential on $Y$, so
$\Ext_Y(\cF)=e_0/K$. With $r=\Ext_{X'}(\cF)/e_0$, Kerckhoff's formula
gives $e^{2d_T(X',Y)}\geq\max\{rK,(rK)^{-1}\}$, and then
\[
 \cosh(2d_T(X',Y))-\cosh(2d_T(X,Y))-2e_0(r-1)
 \geq\frac{(r-1)^2}{2rK}\geq0 .
\]

(c) At $p=1$, \eqref{eq:support} is a statement about harmonic maps
into a fixed hyperbolic surface: the energy of the harmonic map from
$X'$ exceeds the energy of the harmonic map from $X$ by at least
twice the increase of the extremal length of the vertical foliation
of the Hopf differential at $X$.
\end{remark}

\subsection{Plurisubharmonicity}
Extremal length functions are plurisubharmonic on $\Teich$ by Liu and
Su \cite{LiuSu}, and Miyachi \cite[Theorems 5.2 and 5.3]{Miy} proved
the stronger statement that, for every nonzero measured foliation
$\cF$,
\begin{equation}\label{eq:miyachi}
 X\longmapsto-\frac1{\Ext_X(\cF)}
 \quad\text{is plurisubharmonic on }\Teich .
\end{equation}
The support inequality transfers this to the energy, and its
positive harmonic-energy remainder makes the conclusion strict at
every finite exponent.

\begin{theorem}[Strict plurisubharmonicity at finite exponents]
\label{thm:psh}
Let $1\leq p\leq\infty$ and $Y\in\Teich$. Then $X\mapsto1/E_p(X,Y)$ is
plurisuperharmonic on $\Teich$, and $\log E_p(\,\cdot\,,Y)$ and
$E_p(\,\cdot\,,Y)$ are plurisubharmonic. All three conclusions are
strict for finite $p$.

More precisely, let $p<\infty$ and let $t\mapsto X_t$ be a
holomorphic disc with $X_0=X$ and tangent vector represented by the
harmonic Beltrami differential $\mu$ at $X$. If $X\ne Y$, then
\begin{align}\label{eq:levi}
 \left.\frac{\partial^2}{\partial t\,\partial\bar t}
 E_p(X_t,Y)\right|_{t=0}
 \ \geq{}&
 \frac{4\,\bigl|\int_X\Psi_p(X,Y)\mu\bigr|^2}
      {\|\Psi_p(X,Y)\|_1}\notag\\
 &+2\varepsilon_p(X,Y)\|\mu\|_{\rm WP}^2.
\end{align}
For every $X$, including $X=Y$,
\begin{equation}\label{eq:strict-reciprocal-levi}
 \left.\frac{\partial^2}{\partial t\,\partial\bar t}
 \left(-\frac1{E_p(X_t,Y)}\right)\right|_{t=0}
 \ \geq\
 \frac{2\varepsilon_p(X,Y)}{E_p(X,Y)^2}\|\mu\|_{\rm WP}^2.
\end{equation}
\end{theorem}
\begin{proof}
First let $p<\infty$ and $X\ne Y$. Write $q=\Psi_p(X,Y)$,
$\cF=\cF_v(q)$, $u(t)=E_p(X_t,Y)$, $e(t)=\Ext_{X_t}(\cF)$ and
$\varepsilon=\varepsilon_p(X,Y)$. Define the smooth function
\[
 a(t)=E_1(X_t,X)-A.
\]
Corollary~\ref{cor:critical}, at exponent one and with target $X$,
gives $a(0)=0$, $da(0)=0$ and
\begin{equation}\label{eq:harmonic-diagonal-levi}
 \partial_t\partial_{\bar t}a(0)=2\|\mu\|_{\rm WP}^2.
\end{equation}
Indeed the real tangent vectors of the disc are $\mu$ and $i\mu$,
and the complex Hessian at a critical point is one quarter of the
sum of the real Hessians in these directions. Each real Hessian is
$4\|\mu\|_{\rm WP}^2$ by \eqref{eq:source-hessian}.

Set $v(t)=u(t)-\varepsilon a(t)$. The strengthened support
inequality \eqref{eq:support-coercive} gives
\begin{equation}\label{eq:touching}
 v(t)-v(0)\geq2\bigl(e(t)-e(0)\bigr).
\end{equation}
The function $e$ is of class $C^1$, and Gardiner's formula
\eqref{eq:gardiner} gives
$\partial_te(0)=-\int_Xq\mu$. Put $\beta=-1/e$; it is $C^1$ and
subharmonic by \eqref{eq:miyachi}. With $e_0=e(0)=\|q\|_1$ and
$\varphi(s)=-1/s$, we have $e=\varphi(\beta)$,
$\varphi'(\beta(0))=e_0^2$ and
$\varphi''(\beta(0))=2e_0^3$. Taylor's theorem for $\varphi$ yields
\[
 e(t)-e(0)\geq e_0^2\bigl(\beta(t)-\beta(0)\bigr)
 +e_0^3\bigl(\beta(t)-\beta(0)\bigr)^2
 -C|\beta(t)-\beta(0)|^3
\]
for small $t$. Average over $|t|=r$. The first term has nonnegative
mean. Since
\[
 \beta(t)-\beta(0)
 =2\operatorname{Re}\bigl(\partial_t\beta(0)t\bigr)+o(|t|),
 \qquad
 \partial_t\beta(0)=\frac{\partial_te(0)}{e_0^2},
\]
the mean of the second term is
$2|\partial_te(0)|^2r^2/e_0+o(r^2)$, and the last term is $O(r^3)$.
The mean of $v$ is
$v(0)+r^2\partial_t\partial_{\bar t}v(0)+o(r^2)$.
Averaging \eqref{eq:touching}, dividing by $r^2$ and letting $r\to0$
therefore gives
\[
 \partial_t\partial_{\bar t}v(0)
 \geq\frac{4|\partial_te(0)|^2}{e_0}
 =\frac{4|\int_Xq\mu|^2}{\|q\|_1}.
\]
Restoring $\varepsilon a$ and using
\eqref{eq:harmonic-diagonal-levi} proves \eqref{eq:levi}.
This argument uses only the $C^1$ regularity and subharmonicity of
$\beta$, so it also applies when the Hubbard--Masur differential has
multiple zeros.

By \eqref{eq:root-first-variation},
$\partial_tu(0)=-2\int_Xq\mu$, and
$2\|q\|_1<u(0)$ by \eqref{eq:energy-sandwich}. Hence
\[
 \partial_t\partial_{\bar t}u(0)
 -\frac{2|\partial_tu(0)|^2}{u(0)}
 \geq
 \left(\frac1{\|q\|_1}-\frac2{u(0)}\right)|\partial_tu(0)|^2
 +2\varepsilon\|\mu\|_{\rm WP}^2
 \geq2\varepsilon\|\mu\|_{\rm WP}^2.
\]
The identity
\[
 \partial_t\partial_{\bar t}\left(-\frac1u\right)
 =\frac1{u^2}\left(
 \partial_t\partial_{\bar t}u-\frac{2|\partial_tu|^2}{u}\right)
\]
proves \eqref{eq:strict-reciprocal-levi} off the diagonal.

At $X=Y$ we have $q=0$,
$\varepsilon_p(X,X)=A^{1/p-1}$ and $\partial_tu(0)=0$.
Corollary~\ref{cor:critical} gives
\[
 \partial_t\partial_{\bar t}u(0)
 =2A^{1/p-1}\|\mu\|_{\rm WP}^2
 =2\varepsilon_p(X,X)\|\mu\|_{\rm WP}^2,
\]
so \eqref{eq:strict-reciprocal-levi} also holds there, with equality.
It is strictly positive for every nonzero tangent vector. Thus
$-1/E_p$ is strictly plurisubharmonic for finite $p$. If
$r=-1/E_p<0$, then
$\log E_p=-\log(-r)$ and $E_p=-1/r$; both are compositions of $r$
with smooth increasing convex functions whose derivatives are
strictly positive on $(-\infty,0)$. Their Levi forms are therefore
positive definite as well.

Finally, $1/E_p(\,\cdot\,,Y)\to1/E_\infty(\,\cdot\,,Y)$ locally
uniformly by \eqref{eq:uniform-roots}. Locally uniform limits of
plurisuperharmonic functions are plurisuperharmonic. Applying the
same increasing convex functions to $-1/E_\infty$ gives the stated
plurisubharmonicity of $\log E_\infty$ and $E_\infty$.
\end{proof}

At $p=1$ the strict plurisubharmonicity of the energy is Tromba's
theorem \cite{Tromba}, and the plurisuperharmonicity of its reciprocal
was proved by Kim, Wan and Zhang \cite{KWZ}; both are obtained by
computing second variations. For targets of nonpositive Hermitian
curvature plurisubharmonicity is due to Toledo \cite{Tol}.
Theorem~\ref{thm:curvature-profile} below shows that the optimal
metrics $\widehat\sigma_p$ have points of positive curvature for
large $p$, so the curvature hypotheses of those results fail. Here
strictness instead comes from the positive conformal part
$\tau_p$, through \eqref{eq:conformal-defect-bound}.
At $p=\infty$ the reciprocal statement is equivalent to the
plurisuperharmonicity of $1/\cosh(2d_T(\,\cdot\,,Y))$. This also
follows from Krushkal's theorem that
$\log\tanh d_T(\,\cdot\,,Y)$ is plurisubharmonic \cite{Kru,Miy2}:
indeed $-1/\cosh(2d_T)=\tanh(\log\tanh d_T)$, and $\tanh$ is convex
and increasing on $(-\infty,0]$; the value at $X=Y$ follows by
continuity.

\subsection{An envelope formula}
\begin{corollary}\label{cor:envelope}
For $1\leq p\leq\infty$ and $X',Y\in\Teich$,
\begin{equation}\label{eq:envelope-ext}
 E_p(X',Y)=\max_{X\in\Teich}
 \Bigl\{2\Ext_{X'}\bigl(\cF_v(\Psi_p(X,Y))\bigr)+b_p(X,Y)\Bigr\},
\end{equation}
where $b_p(X,Y)=E_p(X,Y)-2\|\Psi_p(X,Y)\|_1$,
and the maximum is attained at $X=X'$, uniquely when $p<\infty$.
For finite $p$ the constant $b_p(X,Y)$ is the area of the conformal
part $\tau_p$ of
Lemma~\ref{lem:decomposition}, and $0<b_p(X,Y)\leq A^{1/p}$.
\end{corollary}
\begin{proof}
This is Theorem~\ref{thm:support}, including its strict equality
case for finite $p$, together with
$\Ext_X(\cF_v(q))=\|q\|_1$, \eqref{eq:tau-area} and
\eqref{eq:energy-sandwich}.
\end{proof}

Thus $E_p(\,\cdot\,,Y)$ is an upper envelope of extremal length
functions shifted by bounded constants. This is the finite-exponent
counterpart of Kerckhoff's formula, and every property of extremal
length functions that is preserved by suprema passes to the energy.

\subsection{The endpoint \texorpdfstring{$p=\infty$}{p = infinity}: Earle's theorem}
\begin{proposition}\label{prop:earle}
For every $Y\in\Teich$ the function
$E_\infty(\,\cdot\,,Y)=\cosh(2d_T(\,\cdot\,,Y))$ is of class $C^1$ on
$\Teich$, and
\begin{equation}\label{eq:earle}
 d_XE_\infty(X,Y)[\mu]=-4\operatorname{Re}\int_X\Psi_\infty(X,Y)\mu .
\end{equation}
Consequently the Teichm\"uller distance is of class $C^1$ on
$\Teich\times\Teich$ off the diagonal, and for $X\ne Y$
\begin{equation}\label{eq:earle-distance}
 d_Xd_T(X,Y)[\mu]=-\operatorname{Re}\int_X\Phi_T(X,Y)\mu .
\end{equation}
\end{proposition}
\begin{proof}
By \eqref{eq:uniform-roots}, $E_p(\,\cdot\,,Y)\to E_\infty(\,\cdot\,,Y)$
locally uniformly. By Theorem~\ref{thm:energy-gradient} and
Theorem~\ref{thm:main}, the differentials
$d_XE_p=-4\Psi_p(\,\cdot\,,Y)$ converge locally uniformly to the
continuous one-form $-4\Psi_\infty(\,\cdot\,,Y)$. Hence the limit is of
class $C^1$ with this differential. Off the diagonal,
$d_T=\frac12\operatorname{arccosh}E_\infty$ and
$\Psi_\infty=\frac12\sinh(2d_T)\Phi_T$ give
\eqref{eq:earle-distance}. The right side is continuous in $(X,Y)$
off the diagonal, and $d_T$ is symmetric, so both partial
differentials are continuous.
\end{proof}

The differentiability of the Teichm\"uller distance is Earle's theorem
\cite{Earle}. The proof just given is independent of it: the
continuity statement of Theorem~\ref{thm:main} at $p=\infty$ uses only
Teichm\"uller's existence and uniqueness theorem and quasiconformal
compactness. The energy $E_\infty(\,\cdot\,,Y)$ is not of class $C^2$
at $X=Y$, as its second-order behaviour there is governed by the
Teichm\"uller norm, which is not induced by an inner product; see
Section~\ref{sec:questions}.

\section{Short curves: a collar inequality}\label{sec:collar}
The H\"older step in the proof of Theorem~\ref{thm:support} works
with any test weight in the unit ball of $L^{p'}(\sigma_Y)$. A weight
supported in the collar of a short geodesic bounds the energy from
below in terms of hyperbolic length on the target and extremal
length on the source.

\subsection{The inequality}
Let $\gamma$ be a simple closed geodesic of length $\ell$ on $Y$. By
the collar theorem in its sharp form (see \cite{Beardon}, and also
\cite[Chapter 4]{Buser}), the set of points at distance less than
\[
 w_\ell=\operatorname{arcsinh}\frac1{\sinh(\ell/2)}
\]
from $\gamma$ is an embedded annulus $C_\gamma$, isometric to
\begin{equation}\label{eq:collar-metric}
 C_\ell=(-w_\ell,w_\ell)\times\IR/\IZ,\qquad
 \sigma=ds^2+\ell^2\cosh^2s\,d\theta^2 .
\end{equation}
For $1\leq p\leq\infty$ put
\begin{equation}\label{eq:collar-integral}
 \mathcal I_p(\ell)=\int_{-w_\ell}^{w_\ell}
 \frac{ds}{\cosh^{a}s},\qquad a=\frac{p-1}{p+1},
\end{equation}
with $a=1$ for $p=\infty$. Thus $\mathcal I_1(\ell)=2w_\ell$ and
$\mathcal I_\infty(\ell)=2\arctan(1/\sinh(\ell/2))$. For $1<p\leq\infty$
the integrals increase, as $\ell\downarrow0$, to the finite limit
\begin{equation}\label{eq:collar-constant}
 \mathcal I_p=\int_{-\infty}^{\infty}\frac{ds}{\cosh^as}
 =\sqrt\pi\,
 \frac{\Gamma\bigl(\frac{p-1}{2(p+1)}\bigr)}
      {\Gamma\bigl(\frac{p}{p+1}\bigr)},
 \qquad\mathcal I_\infty=\pi ,
\end{equation}
whereas $\mathcal I_1(\ell)=2\log(4/\ell)+o(1)$.

\begin{proposition}[Collar inequality]\label{prop:collar}
Let $1\leq p<\infty$ and let $\gamma$ be a simple closed geodesic of
length $\ell$ on $Y$. For every orientation-preserving homeomorphism
$g:Y\to X$ of finite distortion in the marked class with
$\IK_g\in L^p(\sigma_Y)$,
\begin{equation}\label{eq:collar}
 \|\IK_g\|_{L^p(\sigma_Y)}\ \geq\
 \frac12\,\Ext_X(\gamma)\,\mathcal I_p(\ell)^{1+1/p}\,\ell^{-(p-1)/p}.
\end{equation}
In particular the same lower bound holds for $E_p(X,Y)$, and
$M(X,Y)\geq\frac12\Ext_X(\gamma)\,\mathcal I_\infty(\ell)/\ell$.
\end{proposition}
\begin{proof}
On the collar \eqref{eq:collar-metric} define
\[
 \omega=\cosh^{-2a}s,\qquad
 U(s)=\int_{-w_\ell}^s\cosh^{-a}\sigma\,d\sigma ,
\]
and let $\omega=0$ on the rest of $Y$. The area element of the collar
is $\ell\cosh s\,ds\,d\theta$, and $1-2ap'=-a$ when $p>1$, so
\[
 \|\omega\|_{L^{p'}(\sigma_Y)}^{p'}
 =\ell\int_{-w_\ell}^{w_\ell}\cosh^{1-2ap'}s\,ds
 =\ell\,\mathcal I_p(\ell).
\]
For $p=1$ we have $\omega=1$ on the collar and
$\|\omega\|_\infty=1$. The function $U$ increases from $0$ to
$\mathcal I_p(\ell)$ and $|dU|_{\sigma}=\omega^{1/2}$.

Let $H=g^{-1}$, which is a homeomorphism of class $W^{1,2}$ by
Lemma~\ref{lem:inverse-energy}, and let
$\mathcal A=H^{-1}(C_\gamma)\subset X$. This is an open annulus
homotopic to $\gamma$. The function
$\phi=U\circ s\circ H$ is continuous, belongs to $W^{1,2}(\mathcal A)$,
and tends to $0$ and to $\mathcal I_p(\ell)$ at the two ends of
$\mathcal A$. By the Dirichlet principle on the annulus,
and because every curve in $\mathcal A$ homotopic to its core is a
curve on $X$ in the class of $\gamma$,
\[
 \int_{\mathcal A}|\nabla\phi|^2\,dA_w
 \geq\frac{\mathcal I_p(\ell)^2}{\operatorname{mod}(\mathcal A)}
 \geq\mathcal I_p(\ell)^2\,\Ext_X(\gamma),
\]
where $\operatorname{mod}(\mathcal A)$ is the reciprocal of the
extremal length of the family of curves in $\mathcal A$ homotopic to
its core. On the other hand
$|\nabla\phi|^2\leq\omega(H)\,\|DH\|^2_{\sigma_Y}
\leq2\omega(H)\rho_Y(H)(|H_w|^2+|H_{\bar w}|^2)$ almost everywhere,
where $\|DH\|_{\sigma_Y}$ is the operator norm. Hence, by
\eqref{eq:inverse-energy} and H\"older's inequality,
\[
 \frac12\,\mathcal I_p(\ell)^2\,\Ext_X(\gamma)
 \leq D_{\omega\sigma_Y}(H)
 \leq\int_Y\omega\,\IK_g\,d\sigma_Y
 \leq\bigl(\ell\,\mathcal I_p(\ell)\bigr)^{1/p'}\|\IK_g\|_{L^p(\sigma_Y)} ,
\]
with the factor $(\ell\,\mathcal I_p(\ell))^{1/p'}$ replaced by $1$
when $p=1$. This is \eqref{eq:collar}. The statement for $M$ follows
by applying \eqref{eq:collar} to $E_p$ and letting $p\to\infty$.
\end{proof}

\begin{corollary}[Short curves]\label{cor:short-curves}
Let $1<p<\infty$. If $\gamma$ is a simple closed geodesic on $Y$ of
length at most one, then
\begin{equation}\label{eq:short-curves}
 \ell_Y(\gamma)\ \geq\
 \left(\frac{\Ext_X(\gamma)\,\mathcal I_p(1)^{1+1/p}}
            {2E_p(X,Y)}\right)^{p'} .
\end{equation}
In particular the systole of $Y$ satisfies
$\sys(Y)\geq\min\{1,c\,E_p(X,Y)^{-p'}\}$, where $c>0$ depends only on
$p$ and on the least extremal length of a simple closed curve on $X$.
For $p=1$,
\begin{equation}\label{eq:short-curves-harmonic}
 \sinh\frac{\ell_Y(\gamma)}2\ \geq\
 \frac1{\sinh\sqrt{E_1(X,Y)/(2\Ext_X(\gamma))}} .
\end{equation}
\end{corollary}
\begin{proof}
The integral $\mathcal I_p(\ell)$ is decreasing in $\ell$, so
$\mathcal I_p(\ell)\geq\mathcal I_p(1)$ for $\ell\leq1$, and
\eqref{eq:collar} can be solved for $\ell$. For $p=1$,
\eqref{eq:collar} reads $E_1\geq2w_\ell^2\Ext_X(\gamma)$, and
$\sinh(\ell/2)=1/\sinh w_\ell$.
\end{proof}

Thus a closed curve on the target can be short only if the energy is
large, and for $p>1$ at most polynomially short, with the dual
exponent $p'$. For harmonic maps the bound
\eqref{eq:short-curves-harmonic} is exponential,
$\ell\gtrsim4\exp(-\sqrt{E_1/(2\Ext_X(\gamma))})$, and
Proposition~\ref{prop:collar-model} below shows that both rates are
attained. At $p=\infty$ the bound of
Proposition~\ref{prop:collar} also follows from Kerckhoff's formula
\eqref{eq:kerckhoff}, since the extremal length of $\gamma$ on $Y$ is
at most that of the core of its collar, $\ell/\mathcal I_\infty(\ell)$;
the content of the proposition is at finite exponents.
In terms of the coordinates of Theorem~\ref{thm:main},
\eqref{eq:energy-sandwich} and \eqref{eq:short-curves} give, for
$\|q\|_1=1$ and $Y_t=(\Psi_p^X)^{-1}(tq)$,
\begin{equation}\label{eq:ray-lower}
 \ell_{Y_t}(\gamma)\ \geq\
 \left(\frac{\Ext_X(\gamma)\,\mathcal I_p(1)^{1+1/p}}
            {2(2t+A^{1/p})}\right)^{p'}
\end{equation}
whenever the left side is at most one. We return to this in
Section~\ref{sec:questions}.

\subsection{The collar--cylinder model}
The inequality \eqref{eq:collar} is asymptotically sharp. To see
this we solve the model problem in which $Y$ is replaced by the
collar $C_\ell$ of \eqref{eq:collar-metric}, with its hyperbolic
area, and $X$ by the flat cylinder
\[
 Z_m=(0,m)\times\IR/\IZ
\]
of circumference one and height $m$. The closed curves around $Z_m$
have extremal length $1/m$. Let $\mathfrak G_p(\ell,m)$ be the
infimum of $\int_{C_\ell}\IK_g^p\,d\sigma$ over orientation-preserving
homeomorphisms $g:C_\ell\to Z_m$ of finite distortion.

\begin{proposition}[Collar--cylinder model]\label{prop:collar-model}
Let $1\leq p<\infty$, $\ell>0$ and $m>0$. Then
\begin{equation}\label{eq:model-two-sided}
 1\ \leq\
 \frac{\mathfrak G_p(\ell,m)^{1/p}}
      {\frac1{2m}\,\mathcal I_p(\ell)^{1+1/p}\,\ell^{-(p-1)/p}}
 \ \leq\ 1+t_*^2,
 \qquad
 t_*=\frac{m}{\mathcal I_p(\ell)}\,\ell^{\frac{p-1}{p+1}}
 \Bigl(\ell\coth\frac\ell2\Bigr)^{\frac2{p+1}} .
\end{equation}
In particular, for fixed $m$,
\begin{equation}\label{eq:model-asymptotic}
 \mathfrak G_p(\ell,m)\sim
 2^{-p}\,\mathcal I_p(\ell)^{p+1}\,m^{-p}\,\ell^{-(p-1)}
 \qquad(\ell\to0),
\end{equation}
and \eqref{eq:collar} is asymptotically an equality. Moreover the
infimum is attained, and the minimisers are precisely the
rotationally symmetric maps
$g_0(s,\theta)=(u(s),\theta+\theta_0)$ and their compositions with
the symmetry $(s,\theta)\mapsto(-s,-\theta)$, where, in the conformal
coordinate $x=\int_0^s d\sigma/(\ell\cosh\sigma)$ of the collar, the
stretch $t=du/dx$ is determined by
\begin{equation}\label{eq:model-EL}
 \ell^2\cosh^2s\;\Bigl(\frac{t+t^{-1}}2\Bigr)^{p-1}
 \bigl(1-t^{-2}\bigr)=\alpha ,
\end{equation}
and the constant $\alpha$ is fixed by $\int u'\,ds=m$.
\end{proposition}
\begin{proof}
The lower bound is the proof of Proposition~\ref{prop:collar}, with
$X$ replaced by $Z_m$ and $\Ext_X(\gamma)$ by $1/m$: for a competitor
$g$ with inverse $H$, the function $U\circ s\circ H$ on $Z_m$ takes
the values $0$ and $\mathcal I_p(\ell)$ on the two ends, so its
Dirichlet integral is at least $\mathcal I_p(\ell)^2/m$.

For the upper bound take $g(s,\theta)=(u(s),\theta)$ with $u$
increasing from $0$ to $m$. In the conformal coordinate $x$ the
collar has metric $\ell^2\cosh^2s\,(dx^2+d\theta^2)$ and
$g=u+i\theta$, so that
\[
 \IK_g=\frac12\Bigl(t+\frac1t\Bigr),\qquad
 t=\frac{du}{dx}=\ell\cosh s\,u'(s).
\]
Choose $t=c\,(\ell\cosh s)^{2/(p+1)}$. Then
$u'=c\,(\ell\cosh s)^{-a}$ and the condition $\int u'\,ds=m$ gives
$c=m\,\ell^{a}/\mathcal I_p(\ell)$. Moreover
$t\leq c\,(\ell\cosh w_\ell)^{2/(p+1)}=t_*$, because
$\cosh w_\ell=\coth(\ell/2)$. Therefore
\begin{align*}
 \int_{C_\ell}\IK_g^p\,d\sigma
 &=2^{-p}\int_{-w_\ell}^{w_\ell}t^{-p}(1+t^2)^p\,\ell\cosh s\,ds\\
 &\leq2^{-p}(1+t_*^2)^p\,c^{-p}
   \int_{-w_\ell}^{w_\ell}(\ell\cosh s)^{-a}\,ds
 =(1+t_*^2)^p\,2^{-p}\,m^{-p}\,
   \mathcal I_p(\ell)^{p+1}\,\ell^{-(p-1)} ,
\end{align*}
which is the upper bound in \eqref{eq:model-two-sided}. For fixed
$m$ we have $t_*\to0$ as $\ell\to0$: for $p>1$ because
$\mathcal I_p(\ell)\to\mathcal I_p$ and $\ell\coth(\ell/2)\to2$, and
for $p=1$ because $\mathcal I_1(\ell)=2w_\ell\to\infty$. This gives
\eqref{eq:model-asymptotic}.

It remains to prove existence and identify the exact minimisers. In
the coordinate $z=x+i\theta$ the problem is to minimise
$\iint\IK(z,g)^p\lambda(x)\,dx\,d\theta$, where
\[
 \lambda(x)=\ell^2\cosh^2s=\ell^2\sec^2(\ell x).
\]
This is the weighted Gr\"otzsch problem of \cite{MMJ}. We first check
that the one-dimensional Euler--Lagrange equation has a solution for
every prescribed cylinder height $m>0$, including $p=1$.
For $p>1$ the function
\[
 F_p(t)=\Bigl(\frac{t+t^{-1}}2\Bigr)^{p-1}(1-t^{-2}),\qquad t>0,
\]
is strictly increasing from $-\infty$ to $\infty$: with
$K(t)=(t+t^{-1})/2$,
\[
 F_p'(t)=\frac{p-1}{2}K(t)^{p-2}(1-t^{-2})^2
                         +2K(t)^{p-1}t^{-3}>0.
\]
Thus $t_\alpha(x)=F_p^{-1}(\alpha/\lambda(x))$ is smooth and positive.
On the fixed compact $x$-interval, $\lambda$ is bounded above and
below by positive constants. Consequently
$\alpha\mapsto\int t_\alpha(x)\,dx$ is continuous and strictly
increasing from zero to infinity. It takes the value $m$ exactly
once, and integration of $u_x=t_\alpha$ gives the required
diffeomorphism.

For $p=1$ the derivative of the power integrand is bounded, so the
existence assertion of \cite[Corollary~6.5]{MMJ} does not apply
directly. Equation \eqref{eq:model-EL} instead gives
\[
 t_\alpha(x)=\left(1-\frac{\alpha}{\lambda(x)}\right)^{-1/2},
 \qquad \alpha<\ell^2=\min\lambda.
\]
Its integral is again continuous and strictly increasing, and tends
to zero as $\alpha\to-\infty$. As $\alpha\uparrow\ell^2$ the functions
increase to $1/|\sin(\ell x)|$, whose integral diverges at $x=0$.
Monotone convergence therefore shows that every $m>0$ occurs, with
a unique $\alpha<\ell^2$. Thus the potential obstruction to existence
at $p=1$ does not occur for this collar weight.

If $\alpha=0$, then $t\equiv1$ and $m$ is the length of the
$x$-interval. The map $u(x)+i\theta$ is conformal and minimises the
energy because $\IK_g\geq1$ for every competitor. Equality forces
conformality, so the end-preserving minimisers differ only by a
rotation. For $\alpha\ne0$, the weighted comparison and equality
argument of \cite[Theorem~4.22]{MMJ}, with
\cite[Corollary~6.5]{MMJ} for $p>1$, proves minimality of
$u(x)+i\theta$. The rectangular comparison
applies to the cylinder as follows. For an end-preserving competitor,
choose its lift with imaginary increment one under
$\theta\mapsto\theta+1$. Finite distortion energy and the area
inequality imply integrability of its first derivatives by
Cauchy--Schwarz, using $|Dg|^2=2\IK_gJ_g$. End preservation gives
the real boundary traces. These boundary values give
$\iint\operatorname{Re}g_x=m$, and periodicity gives the stronger
slice identity
\[
 \int_0^1\operatorname{Im}g_\theta(x,\theta)\,d\theta=1
 \quad\text{for almost every }x.
\]
The latter identity permits the weights depending on $x$ in that
comparison; the area inequality gives $\iint J_g\leq m$. These are
the boundary identities used in its proof, so the same comparison
and equality conditions hold for the periodic lifts. They force
$g=u(x)+i(\theta+\theta_0)$. The distortion convention of \cite{MMJ}
is twice ours; for powers this only changes the constant $\alpha$.
Finally an end-interchanging orientation-preserving competitor is
reduced to this case by $(s,\theta)\mapsto(-s,-\theta)$, an isometry
of the collar. This proves the asserted list of minimisers.
\end{proof}

The inverse $h_0$ of the symmetric minimiser has constant
Ahlfors--Hopf differential: in the coordinate $z=a+ib$ of $Z_m$,
\[
 \frac{\Theta_p}{p}=\IK_{h_0}^{\,p-1}\lambda\,(h_0)_z
 \overline{(h_0)_{\bar z}}\,dz^2=-\frac{\alpha}4\,dz^2 ,
\]
so \eqref{eq:model-EL} is the Ahlfors--Hopf equation, and for
$\alpha<0$ the closed curves around the cylinder are vertical
trajectories. Here $v=-\log|\mu_{h_0}|=\log\frac{1+t}{1-t}$. When the
collar is long compared with the cylinder, $t$ is small and
\eqref{eq:model-EL} gives the profile
\[
 t\approx\Bigl(\frac{\ell^2\cosh^2s}{2^{p-1}|\alpha|}\Bigr)^{1/(p+1)}
 \quad(p>1),\qquad
 t=\Bigl(1+\frac{|\alpha|}{\ell^2\cosh^2s}\Bigr)^{-1/2}\quad(p=1).
\]
Equivalently, in the natural coordinate of $\Theta_p/p$ the function
$v$ depends on one variable and solves the ordinary differential
equation $(\alpha_p(v)v')'=2a_p(v)$ of Remark~\ref{rem:multiplier-free}.
For small $v$ this is $v''\approx\frac{8}{p+1}v^p$ when $p>1$, with
algebraically decaying solutions, in contrast with the exponential
decay of the solutions of $v''=4\sinh v$ at $p=1$. This is the
mechanism behind the polynomial rate in \eqref{eq:short-curves}:
\begin{equation}\label{eq:pinching-laws}
 \ell\asymp E_p^{-p'}\quad(1<p<\infty),\qquad
 \ell\asymp E_\infty^{-1}\quad(p=\infty),\qquad
 \log\frac1\ell\asymp\sqrt{E_1}\quad(p=1)
\end{equation}
in the model, for fixed $m$.

\section{\texorpdfstring{$L^p$}{Lp} midpoints and minimal maps}\label{sec:midpoints}
By Theorem~\ref{thm:energy-gradient} the graph $\mathcal L_{p,Y}$ is an
exact Lagrangian section of $T^*\Teich$. A point of
$\mathcal L_{p,Y_1}\cap(-\mathcal L_{p,Y_2})$ is a surface $X$ with
\begin{equation}\label{eq:midpoint-equation}
 \Psi_p(X,Y_1)+\Psi_p(X,Y_2)=0,
\end{equation}
that is, a critical point of
\begin{equation}\label{eq:sum-energy}
 \mathsf J_p(X)=\mathsf J_p(X;Y_1,Y_2)=E_p(X,Y_1)+E_p(X,Y_2).
\end{equation}
At $p=1$ equation \eqref{eq:midpoint-equation} asks for two harmonic
maps from a common surface with opposite Hopf differentials. This is
Schoen's construction \cite{Sch} of the minimal Lagrangian
diffeomorphism between two hyperbolic surfaces, found independently
by Labourie \cite{Lab}. At $p=\infty$, by
Proposition~\ref{prop:earle}, \eqref{eq:midpoint-equation} says that
$X$ is the midpoint of the Teichm\"uller geodesic segment from $Y_1$ to
$Y_2$. We show that at every exponent there is exactly one such
surface.

\subsection{Two targets}
For $q\in Q(X)$ let $\cF_h(q)=\cF_v(-q)$ be the horizontal measured
foliation, with transverse measure $|\operatorname{Im}\sqrt q\,|$. The
geometric intersection number of the two foliations is
$i(\cF_v(q),\cF_h(q))=\|q\|_1$.

\begin{lemma}[Two-target inequality]\label{lem:two-target}
Let $1\leq p<\infty$ and suppose that $Z,Y_1,Y_2\in\Teich$ satisfy
$\Psi_p(Z,Y_1)=q=-\Psi_p(Z,Y_2)$. For $i=1,2$ put
$\widehat\sigma_i=\widehat\sigma_p(Z,Y_i)$, $h_i=h_p(Z,Y_i)$ and let
$\tau_i$ be the conformal part of $h_i^*\widehat\sigma_i$. Let
$X'\in\Teich$ and let $H_i:X'\to Y_i$ be continuous maps of class
$W^{1,2}$ in the marked classes, with $\chi_i=h_i^{-1}\circ H_i$. Then
\begin{equation}\label{eq:two-target}
 D_{\widehat\sigma_1}(H_1)+D_{\widehat\sigma_2}(H_2)\ \geq\
 E_p(Z,Y_1)+E_p(Z,Y_2)
 +2\sum_{i=1}^2\int_{X'}\tau_i(\chi_i)|(\chi_i)_{\bar w}|^2\,dA_w .
\end{equation}
\end{lemma}
\begin{proof}
If $q=0$ this is two applications of \eqref{eq:master}. Otherwise
\eqref{eq:master} for the two pairs gives
\begin{align*}
 \sum_iD_{\widehat\sigma_i}(H_i)\geq{}&\sum_iE_p(Z,Y_i)
 +2\bigl(\Ext_{X'}(\cF_v(q))+\Ext_{X'}(\cF_h(q))-2\|q\|_1\bigr)\\
 &+2\sum_i\int_{X'}\tau_i(\chi_i)|(\chi_i)_{\bar w}|^2\,dA_w ,
\end{align*}
since $\cF_v(-q)=\cF_h(q)$ and
$\Ext_Z(\cF_v(q))=\Ext_Z(\cF_h(q))=\|q\|_1$. By the inequality of the
arithmetic and geometric means and Minsky's inequality
\cite[Lemma 5.1]{Min},
\begin{align*}
 \Ext_{X'}(\cF_v(q))+\Ext_{X'}(\cF_h(q))
 &\geq2\bigl(\Ext_{X'}(\cF_v(q))\Ext_{X'}(\cF_h(q))\bigr)^{1/2}\\
 &\geq2\,i(\cF_v(q),\cF_h(q))=2\|q\|_1 .
\end{align*}
\end{proof}

\begin{corollary}[Quantitative minimum and nondegeneracy]
\label{cor:midpoint-nondegenerate}
Let $1\leq p<\infty$ and suppose that $Z$ is a critical point of
$\mathsf J_p(\,\cdot\,;Y_1,Y_2)$. Put
\[
 \varepsilon_i=\varepsilon_p(Z,Y_i)
 =\min_Z\frac{\tau_p(Z,Y_i)}{\sigma_Z}>0,
 \qquad i=1,2.
\]
Then, for every $X'\in\Teich$,
\begin{equation}\label{eq:midpoint-coercive}
 \mathsf J_p(X')-\mathsf J_p(Z)
 \geq(\varepsilon_1+\varepsilon_2)
       \bigl(E_1(X',Z)-A\bigr).
\end{equation}
In particular $Z$ is the unique global minimum, and its Hessian is
positive definite:
\begin{equation}\label{eq:midpoint-hessian}
 \operatorname{Hess}_Z\mathsf J_p[\mu,\mu]
 \geq4(\varepsilon_1+\varepsilon_2)\|\mu\|_{\rm WP}^2
 \qquad(\mu\in T_Z\Teich).
\end{equation}
\end{corollary}
\begin{proof}
The first-variation formula \eqref{eq:root-first-variation} gives
$\Psi_p(Z,Y_1)=-\Psi_p(Z,Y_2)$. For $i=1,2$ put
$\omega_i=\omega_p(Z,Y_i)$, $\widehat\sigma_i=\omega_i\sigma_{Y_i}$,
$H_i=h_p(X',Y_i)$ and
$\chi_i=h_p(Z,Y_i)^{-1}\circ H_i:X'\to Z$.
H\"older's inequality on each $Y_i$ and
Lemma~\ref{lem:two-target} give
\begin{align}\label{eq:midpoint-chain}
 \mathsf J_p(X')
 &\geq\sum_i\int_{Y_i}\omega_i\IK_{f_p(X',Y_i)}\,d\sigma_{Y_i}
 =\sum_iD_{\widehat\sigma_i}(H_i)\notag\\
 &\geq\mathsf J_p(Z)
 +2\sum_i\int_{X'}\tau_i(\chi_i)
                         |(\chi_i)_{\bar w}|^2\,dA_w .
\end{align}
For each $i$, estimate \eqref{eq:conformal-defect-bound}, with $X=Z$,
bounds its last integral (including the factor two) below by
$\varepsilon_i(E_1(X',Z)-A)$. This proves
\eqref{eq:midpoint-coercive}. Since $E_1(X',Z)>A$ whenever $X'\ne Z$,
the global minimum is unique.

Both sides of \eqref{eq:midpoint-coercive} are smooth in $X'$ and
vanish to first order at $X'=Z$. Along any smooth real curve through
$Z$ with tangent $\mu$, their second-order Taylor expansions give
\[
 \operatorname{Hess}_Z\mathsf J_p[\mu,\mu]
 \geq(\varepsilon_1+\varepsilon_2)
 \operatorname{Hess}_{X'}E_1(X',Z)|_{X'=Z}[\mu,\mu].
\]
The latter Hessian is $4\|\mu\|_{\rm WP}^2$ by
Corollary~\ref{cor:critical}, proving \eqref{eq:midpoint-hessian}.
\end{proof}

\subsection{The midpoint theorem}
\begin{theorem}[$L^p$ midpoints]\label{thm:midpoint}
Let $Y_1,Y_2\in\Teich$ and $1\leq p\leq\infty$.
\begin{enumerate}
\item[\textup{(i)}] The function $\mathsf J_p$ of
 \eqref{eq:sum-energy} is proper and has exactly one critical point
 $\midp_p(Y_1,Y_2)$, which is its unique global minimum and is
 nondegenerate for finite $p$. The map
 $(p,Y_1,Y_2)\mapsto\midp_p(Y_1,Y_2)$ is continuous on
 $[1,\infty]\times\Teich\times\Teich$ and smooth for finite $p$,
 with one-sided smoothness at $p=1$. The point
 $\midp_\infty(Y_1,Y_2)$ is the midpoint of the Teichm\"uller geodesic
 segment from $Y_1$ to $Y_2$.
\item[\textup{(ii)}] The map
 \begin{equation}\label{eq:pair-map}
 \mathcal P_p:\Q\longrightarrow\Teich\times\Teich,\qquad
 \mathcal P_p(X,q)=\bigl((\Psi_p^X)^{-1}(q),(\Psi_p^X)^{-1}(-q)\bigr),
 \end{equation}
 is a homeomorphism, with inverse
 $(Y_1,Y_2)\mapsto(Z,\Psi_p(Z,Y_1))$, $Z=\midp_p(Y_1,Y_2)$.
 For finite $p$ it is a diffeomorphism; the map and its inverse
 depend smoothly on $p$, with one-sided smoothness at $1$.
\item[\textup{(iii)}] Let $p<\infty$, $Z=\midp_p(Y_1,Y_2)$ and
 \[
 m_p=m_p(Y_1,Y_2)=h_p(Z,Y_2)\circ h_p(Z,Y_1)^{-1}:Y_1\longrightarrow Y_2 .
 \]
 Then $m_p$ is a diffeomorphism in the marked class and depends
 smoothly on $(p,Y_1,Y_2)$, in every spatial $C^k$ topology in smooth
 local metric slices, with one-sided smoothness at $p=1$.
 It satisfies $m_p(Y_2,Y_1)=m_p(Y_1,Y_2)^{-1}$, and its graph is a minimal
 surface in $Y_1\times Y_2$ with the product of the optimal metrics
 $\widehat\sigma_p(Z,Y_1)\oplus\widehat\sigma_p(Z,Y_2)$. The map $m_1$
 is the minimal Lagrangian diffeomorphism of Schoen and Labourie, and
 $m_p$ converges uniformly to the Teichm\"uller map $Y_1\to Y_2$ as
 $p\to\infty$.
\end{enumerate}
\end{theorem}
\begin{proof}
\emph{Finite exponents.} The function $\mathsf J_p$ is smooth by
Proposition~\ref{prop:finite-smooth} and proper by
Lemma~\ref{lem:source-proper}. It therefore has a minimum, which is
a critical point. Corollary~\ref{cor:midpoint-nondegenerate} shows
that every critical point is the unique global minimum and is
nondegenerate.

To prove smooth dependence, choose real local coordinates $x$ near
a midpoint $Z$ and smooth metric slices near the two targets.
The equation for the midpoint is
\[
 \partial_x\bigl(E_p(x,Y_1)+E_p(x,Y_2)\bigr)=0.
\]
Its left side is smooth in $(p,x,Y_1,Y_2)$, and its derivative in
$x$ at $Z$ is the positive definite Hessian
\eqref{eq:midpoint-hessian}. The implicit-function theorem gives a
unique smooth local solution $x=x(p,Y_1,Y_2)$. Global uniqueness of
the critical point identifies these local solutions on overlaps.
At $p=1$ use the smooth local extensions from
Proposition~\ref{prop:finite-smooth} and restrict the implicit
solution to $p\geq1$.

\emph{The exponent $p=\infty$.} Properness follows again from
Lemma~\ref{lem:source-proper}. By Proposition~\ref{prop:earle},
$\mathsf J_\infty$ is of class $C^1$ with differential
$-4(\Psi_\infty(X,Y_1)+\Psi_\infty(X,Y_2))$. If $Y_1=Y_2$ the only
critical point is $X=Y_1$. Otherwise a critical point $X$ differs from
both $Y_i$ and satisfies
$\sinh(2d_T(X,Y_1))\Phi_T(X,Y_1)=-\sinh(2d_T(X,Y_2))\Phi_T(X,Y_2)$,
that is, $d_T(X,Y_1)=d_T(X,Y_2)$ and
$\Phi_T(X,Y_1)=-\Phi_T(X,Y_2)$. The Teichm\"uller geodesic through $X$
determined by $\Phi_T(X,Y_1)$ then contains $Y_1$ and $Y_2$ on
opposite sides of $X$ at equal distances, so $X$ is the midpoint of
the geodesic segment from $Y_1$ to $Y_2$; conversely the midpoint is
critical. It is the unique global minimum: the identity
$\cosh2a+\cosh2b=2\cosh(a+b)\cosh(a-b)$ and the triangle inequality
give
$\mathsf J_\infty(X)\geq2\cosh\bigl(d_T(X,Y_1)+d_T(X,Y_2)\bigr)
\geq2\cosh d_T(Y_1,Y_2)$, with equality only at the midpoint.

\emph{Continuity.} Let $(p_j,Y_1^j,Y_2^j)\to(p,Y_1,Y_2)$ and
$Z_j=\midp_{p_j}(Y_1^j,Y_2^j)$. By minimality and
\eqref{eq:basic-squeeze},
$\mathsf J_{p_j}(Z_j)\leq\mathsf J_{p_j}(Y_1^j)
\leq A^{1/p_j}(1+M(Y_1^j,Y_2^j))$, and
Lemma~\ref{lem:source-proper} bounds $d_T(Z_j,Y_1^j)$. Hence the
$Z_j$ lie in a compact set. By the joint continuity in
Theorem~\ref{thm:main}, every limit point satisfies
\eqref{eq:midpoint-equation} for $(p,Y_1,Y_2)$, and is therefore
$\midp_p(Y_1,Y_2)$. This proves (i).

\emph{The pair map.} The map $\mathcal P_p$ is continuous because the
inverse of \eqref{eq:total-map} is continuous. If
$\mathcal P_p(X,q)=(Y_1,Y_2)$, then $X$ satisfies
\eqref{eq:midpoint-equation}, so $X=\midp_p(Y_1,Y_2)$ and
$q=\Psi_p(X,Y_1)$; conversely $(Z,\Psi_p(Z,Y_1))$ with
$Z=\midp_p(Y_1,Y_2)$ is mapped to $(Y_1,Y_2)$. Thus $\mathcal P_p$ is
a bijection with the stated inverse, which is continuous by (i) and
Theorem~\ref{thm:main}. For finite $p$, Theorem~\ref{thm:main}
makes $\mathcal P_p$ smooth, jointly with $p$, and the smoothness of
the midpoint just proved makes its displayed inverse smooth as
well. This proves (ii).

\emph{Minimal maps.} Let $p<\infty$ and write $h_i=h_p(Z,Y_i)$,
$\widehat\sigma_i=\widehat\sigma_p(Z,Y_i)$. In smooth local metric
slices, Proposition~\ref{prop:finite-smooth} and the smooth
midpoint dependence give smooth dependence of $h_i$ and $h_i^{-1}$
in every spatial $C^k$ topology. Composition therefore gives the
asserted smooth dependence of $m_p=h_2\circ h_1^{-1}$. The map
$(h_1,h_2):Z\to(Y_1\times Y_2,\widehat\sigma_1\oplus\widehat\sigma_2)$
is a harmonic embedding, by
Proposition~\ref{prop:harmonic-metric}, and its Hopf differential is
$\Psi_p(Z,Y_1)+\Psi_p(Z,Y_2)=0$. It is therefore conformal, and a
conformal harmonic immersion is minimal. Its image is the graph of
$m_p$. The symmetry under exchange of $Y_1$ and $Y_2$ is clear from
the definition. At $p=1$ the two metrics are the hyperbolic metrics
and this is the description of the minimal Lagrangian diffeomorphism
in \cite{Sch}.

If $Y_1=Y_2$ then $m_p$ is the identity. Otherwise let $p\to\infty$.
By (i), $Z_p=\midp_p(Y_1,Y_2)$ converges to the Teichm\"uller midpoint
$Z_\infty$, which is different from $Y_1$ and $Y_2$. The proof of
Lemma~\ref{lem:joint-direction} shows that $h_p(Z_p,Y_i)$ and their
inverses converge uniformly to the Teichm\"uller maps
$h_T(Z_\infty,Y_i)$ and their inverses. In a natural coordinate for
$\Phi_T(Z_\infty,Y_1)=-\Phi_T(Z_\infty,Y_2)$ the composition
$h_T(Z_\infty,Y_2)\circ h_T(Z_\infty,Y_1)^{-1}$ is an affine stretch,
so it is the Teichm\"uller map from $Y_1$ to $Y_2$. This proves (iii).
\end{proof}

\begin{remark}[Fixed metrics]\label{rem:markovic}
The proof of Lemma~\ref{lem:two-target} uses only that the $h_i$ are
harmonic diffeomorphisms onto closed Riemannian surfaces with
opposite Hopf differentials: the decomposition
\eqref{eq:decomposition} and Proposition~\ref{prop:master} hold for
any harmonic diffeomorphism of surfaces. In that generality the lemma
and the argument for Theorem~\ref{thm:midpoint}\,(i) give the
uniqueness of minimal diffeomorphisms between closed Riemannian
surfaces of genus at least two, which is a theorem of Markovi\'c
\cite{Mar}. For three or more targets the corresponding inequality
fails \cite{Mar2}, and one should not expect uniqueness of critical
points of $\sum_{i=1}^nE_p(X,Y_i)$ for $n\geq3$. What is new in
Theorem~\ref{thm:midpoint} for $1<p<\infty$ is that the two metrics
depend on the unknown surface $Z$; the H\"older step in
\eqref{eq:midpoint-chain} freezes them at a critical point.
\end{remark}
\begin{remark}[Weights]\label{rem:weights}
The same argument applies to
\[
 \mathsf J_{p,s}(X)=(1-s)E_p(X,Y_1)+sE_p(X,Y_2),\qquad 0<s<1.
\]
At a critical point $Z$ the differentials are $q$ and
$-\frac{1-s}{s}q$. The two weighted extremal-length terms in the
master inequality are therefore
$(1-s)\Ext_{X'}(\cF_v(q))$ and
$(1-s)\Ext_{X'}(\cF_h(q))$, whose sum is bounded below by
$2(1-s)\|q\|_1$. For finite $p$ this gives
\[
 \mathsf J_{p,s}(X')-\mathsf J_{p,s}(Z)
 \geq\bigl((1-s)\varepsilon_p(Z,Y_1)
            +s\varepsilon_p(Z,Y_2)\bigr)
       \bigl(E_1(X',Z)-A\bigr).
\]
Properness supplies a critical point, and this estimate proves
uniqueness and a positive definite Hessian exactly as above. The
critical point depends smoothly on $(p,s,Y_1,Y_2)$ for finite $p$.
At $s=0$ and $s=1$ the corresponding energies have their unique
nondegenerate minima at $Y_1$ and $Y_2$, so the implicit-function
theorem extends this path smoothly to these endpoints.
For $p=\infty$ and $Y_1=Y_2$, the unique critical point is
$Y_1$ for every $s$. If $Y_1\ne Y_2$, the critical-point equation
puts the point on the
Teichm\"uller geodesic segment and reads
\[
 (1-s)\sinh\bigl(2d_T(Z,Y_1)\bigr)
 =s\sinh\bigl(2d_T(Z,Y_2)\bigr).
\]
Along the segment the left side increases strictly from zero and the
right side decreases strictly to zero, so there is exactly one such
point. Thus the weighted midpoints trace the Teichm\"uller segment at
the endpoint exponent.
\end{remark}

\subsection{The symmetric energy}
Define
\begin{equation}\label{eq:symmetric-midpoint-energy}
 \mathfrak M_p(Y_1,Y_2)
 =\mathsf J_p\bigl(\midp_p(Y_1,Y_2);Y_1,Y_2\bigr).
\end{equation}
This is symmetric in its two arguments, with
$\mathfrak M_p(Y,Y)=2A^{1/p}$ and
$\mathfrak M_\infty(Y_1,Y_2)=2\cosh d_T(Y_1,Y_2)$.

\begin{proposition}[The mixed Hessian of the symmetric energy]
\label{prop:symmetric-energy}
For finite $p$, the function $\mathfrak M_p$ is smooth, jointly with
$p$, with one-sided smoothness at $1$. If $Z=\midp_p(Y_1,Y_2)$, then
\begin{equation}\label{eq:symmetric-energy-derivative}
 d_{Y_i}\mathfrak M_p=d_YE_p(Z,Y_i),\qquad i=1,2.
\end{equation}
For the canonical symplectic form $\Omega=-d\vartheta$,
\begin{equation}\label{eq:symmetric-energy-symplectic}
 (\mathcal P_p^{-1})^*\Omega
 =\frac14\sum_{a,b}
 \frac{\partial^2\mathfrak M_p}{\partial y_1^a\,\partial y_2^b}
 \,dy_1^a\wedge dy_2^b.
\end{equation}
In particular the mixed Hessian $D_{Y_1}D_{Y_2}\mathfrak M_p$ is
nondegenerate.
\end{proposition}
\begin{proof}
Smoothness follows from Theorem~\ref{thm:midpoint} and
Proposition~\ref{prop:finite-smooth}. Differentiating
\eqref{eq:symmetric-midpoint-energy}, the terms involving $dZ$
combine to
\[
 \bigl(d_XE_p(Z,Y_1)+d_XE_p(Z,Y_2)\bigr)dZ=0,
\]
because $Z$ is the midpoint. This proves
\eqref{eq:symmetric-energy-derivative}.

Put $S=\mathcal P_p^{-1}$ and
$B(Y_1,Y_2)=E_p(Z(Y_1,Y_2),Y_1)$. Since
$S(Y_1,Y_2)=(Z,q)$ with $q=\Psi_p(Z,Y_1)$,
\eqref{eq:root-first-variation} gives, as one-forms on
$\Teich\times\Teich$,
\[
 S^*\vartheta=q\,dZ
 =-\tfrac14d_XE_p(Z,Y_1)\,dZ
 =-\tfrac14dB+\tfrac14d_{Y_1}\mathfrak M_p.
\]
Taking $-d$ yields
$S^*\Omega=-\tfrac14d(d_{Y_1}\mathfrak M_p)$.
The pure $dy_1^a\wedge dy_1^b$ terms vanish by symmetry of the
Hessian, while
$dy_2^b\wedge dy_1^a=-dy_1^a\wedge dy_2^b$, proving
\eqref{eq:symmetric-energy-symplectic}. The left side is symplectic
because $S$ is a diffeomorphism. The matrix of the right side has
only mixed blocks, so its nondegeneracy is equivalent to that of
$D_{Y_1}D_{Y_2}\mathfrak M_p$.
\end{proof}

An intrinsic characterisation of $m_p$ on $Y_1\times Y_2$ remains
open for $1<p<\infty$. The map $m_1$ preserves hyperbolic area and
the Teichm\"uller map preserves the flat areas of its two
differentials, but for finite $p>1$ the areas of the two optimal
metrics need not be equal.

\section{The flat limit of the optimal metrics}\label{sec:flat}
We now describe the optimal metrics $\widehat\sigma_p$ as
$p\to\infty$. They converge to the singular flat metric of the
terminal Teichm\"uller differential, which is the extremal metric of
the Gerstenhaber--Rauch problem. The convergence is smooth away from
the terminal zeros, the conformal densities remain bounded, and the
first curvature correction is explicit and changes sign near every
zero. The entropy identity of Part I determines the $1/p$ correction
to the area-normalised root energy. The first-order terms cancel
when the optimal metric is normalised to have unit area, so the
Gerstenhaber--Rauch values converge with error $o(1/p)$. The same
identities give an explicit first correction to the pointwise
distortion away from the terminal zeros.

\subsection{The terminal flat metric}
Fix a nonconformal marked pair $X,Y$. Write $\Phi_T^X=\Phi_T$ for
the unit differential already used above, and let $\Phi_T^Y$ be
the terminal Teichm\"uller differential on $Y$, normalised by
$\|\Phi_T^Y\|_1=1$. Its phase may be chosen so that natural
coordinates $\xi$ for $\Phi_T^X$ and $\eta$ for $\Phi_T^Y$ satisfy
\begin{equation}\label{eq:unit-affine}
 \eta\circ h_T(\xi)
 =\sqrt{K_{\rm qc}}\operatorname{Re}\xi
   +iK_{\rm qc}^{-1/2}\operatorname{Im}\xi
   +\text{constant}.
\end{equation}
This is the area-preserving normalisation of the usual affine
description. Put $Z_X=Z(\Phi_T^X)$ and
$Z_Y=Z(\Phi_T^Y)=h_T(Z_X)$.

\begin{theorem}[Convergence of the harmonic target metrics]\label{thm:flat-metric}
For each fixed pair $X\ne Y$, the metrics in
\eqref{eq:effective-metric} satisfy
\begin{equation}\label{eq:flat-local}
 \widehat\sigma_p\longrightarrow|\Phi_T^Y|
 \quad\text{in }C^\infty_{\loc}(Y\setminus Z_Y)
 \qquad(p\to\infty).
\end{equation}
Their conformal densities converge globally in $L^1$: if
$|\Phi_T^Y|=r_T\sigma_Y$, then
\begin{equation}\label{eq:flat-global}
 \int_Y|\omega_p-r_T|\,d\sigma_Y\longrightarrow0,
 \qquad
 \operatorname{Area}(Y,\widehat\sigma_p)\longrightarrow1.
\end{equation}
The endpoint map $h_T:X\to(Y,|\Phi_T^Y|)$ is harmonic, including
at the cone points in the sense of harmonic maps to metric spaces.
\end{theorem}
\begin{proof}
By Part I, $h_p\to h_T$ and $f_p\to f_T$ smoothly on compact
sets away from $Z_X$ and $Z_Y$, respectively. Also
$q_p\to a\Phi_T^X$ smoothly, where
$a=k/(1-k^2)$, and $v_p\to v_T=-\log k$ locally smoothly off
$Z_X$. Thus \eqref{eq:effective-pullback} gives convergence of
the pulled-back metrics there. In a unit natural coordinate
$\xi=x+iy$ for $\Phi_T^X$, the limiting tensor is
\[
 2a(\cosh v_T+1)\,dx^2
 +2a(\cosh v_T-1)\,dy^2
 =K_{\rm qc}\,dx^2+K_{\rm qc}^{-1}\,dy^2.
\]
By \eqref{eq:unit-affine}, this is $h_T^*|\Phi_T^Y|$.
Pulling back by $f_p$ and using its local smooth convergence
proves \eqref{eq:flat-local}. In particular
$\omega_p\to r_T$ almost everywhere on $Y$.

The limiting density has integral one. Fatou's lemma and
\eqref{eq:dual-weight} therefore give
\[
 1\leq\liminf_{p\to\infty}\int_Y\omega_p\,d\sigma_Y
 \leq\limsup_{p\to\infty}\int_Y\omega_p\,d\sigma_Y
 \leq\lim_{p\to\infty}A^{1/p}=1.
\]
Since $\min(\omega_p,r_T)\to r_T$ almost everywhere and is
bounded by the integrable function $r_T$, dominated convergence
in the identity
\[
 \int_Y|\omega_p-r_T|\,d\sigma_Y
 =\int_Y\omega_p\,d\sigma_Y+1
   -2\int_Y\min(\omega_p,r_T)\,d\sigma_Y
\]
proves \eqref{eq:flat-global}.
The final assertion is Kuwert's harmonic characterisation of
the Teichm\"uller map for its terminal singular flat metric
\cite{Kuwert}.
\end{proof}

At a zero of order $m$, the limiting metric has cone angle
$(m+2)\pi$. Away from these points, $v_T$ is constant, the
curvature in \eqref{eq:effective-curvature} tends to zero, and
the orthogonal trajectory net becomes the affine net
\eqref{eq:unit-affine}. Thus both endpoints are harmonic maps:
the target metric changes from hyperbolic to singular flat
within the same conformal class. The latter harmonic
interpretation is classical \cite{Kuwert}; varying target metrics
also underlies Mese's solution of the Gerstenhaber--Rauch
variational construction \cite{Mese}. Here the $L^p$ minimisers
select the specific H\"older dual metrics
\eqref{eq:effective-metric} and their convergence above.

\begin{remark}[The conformal pair]\label{rem:conformal-metric}
If $X=Y$, the marked minimiser is conformal, $G_p=A$, and
$\widehat\sigma_p=A^{-1+1/p}\sigma_Y$. Consequently its limit
is $\sigma_Y/A$, rather than a quadratic-differential flat
metric. The metric limits do not extend continuously across the
diagonal.
\end{remark}

For finite $p$, the trajectory directions vary smoothly wherever
$q_p$ is nonzero. The argument does not require zeros to remain
simple, nor does it assert preservation of the global trajectory
pattern. Collisions of zeros and changes of critical trajectories
are compatible with this local description.

\begin{proposition}[Bounded densities]\label{prop:bounded-density}
Let $X\ne Y$. Then
$\sup_{1\leq p<\infty}\sup_Y\omega_p<\infty$, and the bound is uniform
on compact sets of nonconformal pairs. Consequently, for a fixed
pair, $\omega_p\to r_T$ in $L^r(\sigma_Y)$ for every $r<\infty$.
\end{proposition}
\begin{proof}
By \eqref{eq:uniform-weight} and \eqref{eq:effective-metric}, for
$p\geq2$,
\[
 \omega_p\sqrt{\IK_{f_p}^2-1}
 =\frac{\IK_{f_p}^{\,p-1}\sqrt{\IK_{f_p}^2-1}}{G_p^{\,1-1/p}}
 \leq C\,G_p^{1/p}\leq CA^{1/p}M
\]
on $Y$, with $C$ uniform on compact sets of pairs. Put
$\delta=R_1(X,Y)-1$, which is positive because $X\ne Y$. Where
$\IK_{f_p}\geq1+\delta$, the displayed inequality bounds $\omega_p$
by $CA^{1/p}M/\sqrt{(1+\delta)^2-1}$. Where $\IK_{f_p}<1+\delta$ we
have $\omega_p=(\IK_{f_p}/E_p)^{p-1}\leq1$, since
$E_p=A^{1/p}R_p\geq R_1=1+\delta$. For $1\leq p\leq2$ the weights are
bounded by smooth dependence on the parameters. Since $r_T$ is
bounded, the $L^r$ convergence follows from the almost everywhere
convergence in Theorem~\ref{thm:flat-metric} and dominated
convergence.
\end{proof}

\begin{remark}[Joint convergence off the diagonal]\label{rem:joint-L1}
The global statement \eqref{eq:flat-global} holds jointly in the
pair. Let $p_j\to\infty$ and $(X_j,Y_j)\to(X,Y)$ with $X\ne Y$, in
smooth metric slices. The proof of Lemma~\ref{lem:joint-direction}
gives, along subsequences, almost everywhere convergence of the
first derivatives of $h_j=h_{p_j}(X_j,Y_j)$ to those of $h_T$, and the
differentials $\Psi_{p_j}(X_j,Y_j)$ converge to $\Psi_\infty(X,Y)$ by
Theorem~\ref{thm:main}. The Teichm\"uller map is harmonic for
$|\Phi_T^Y|=r_T\sigma_Y$ with Hopf differential $\Psi_\infty$, so the
Hopf identity of Proposition~\ref{prop:harmonic-metric} gives
$\omega_{p_j}\circ h_j\to r_T\circ h_T$ almost everywhere on $X$.
The maps $f_j$ are uniformly quasiconformal and converge uniformly,
hence $\omega_{p_j}\to r_T$ in measure on $Y$, and the argument for
\eqref{eq:flat-global} applies; by
Proposition~\ref{prop:bounded-density} the convergence holds in every
$L^r$, $r<\infty$. Only the local smooth convergence
\eqref{eq:flat-local}, and with it the curvature statements below,
are tied to a fixed pair through the corresponding theorem of Part I.
\end{remark}

The convergence to a singular flat metric does not preserve
nonpositive curvature along the deformation. We first locate the
regions where negativity is automatic, and then compute the first
curvature correction at infinity.

\subsection{Negativity at finite exponents}\label{sec:curvature-sign}
We use the Laplacian convention
$\Delta_{\sigma_Y}=\rho_Y^{-1}(\partial_u^2+\partial_v^2)$.
The conformal curvature formula applied to
\eqref{eq:effective-metric} gives
\begin{equation}\label{eq:conformal-curvature}
 \widehat\kappa_p
 =-\omega_p^{-1}
 \left(1+\frac{p-1}{2}
                 \Delta_{\sigma_Y}\log\IK_{f_p}\right).
\end{equation}
For a fixed pair, $\widehat\kappa_1=-1$ and smooth parameter
dependence on the compact surface implies strict negativity for
$1\leq p\leq1+\varepsilon$, for some $\varepsilon>0$.

At a zero $z$ of $\Psi_p$, the Ahlfors--Hopf identity and the
positive Jacobian give $(h_p)_{\bar z}=0$. Thus
$\IK_{f_p}(h_p(z))=1$ is a minimum of the distortion, and
\eqref{eq:conformal-curvature} yields
\begin{equation}\label{eq:negative-at-zero}
 \widehat\kappa_p(h_p(z))\leq-c_p<0.
\end{equation}
These are the images of the finite-exponent zeros, which need not
coincide with the terminal zeros. If $X=Y$, the explicit metric in
Remark~\ref{rem:conformal-metric} has constant curvature
$-A^{1-1/p}$ for every finite $p$.

\subsection{The first curvature correction}
Fix $X\ne Y$, put $d=d_T(X,Y)$ and $\Lambda=e^{2d}$, and retain
the unit terminal differential $\Phi_T^Y$ and its zero set $Z_Y$.
In a natural coordinate $\eta=u+iv$ for $\Phi_T^Y$, write
\[
 \sigma_Y=\rho(\eta)|d\eta|^2,\qquad \psi=\log\rho.
\]
The phase of $\Phi_T^Y$ is fixed by \eqref{eq:unit-affine}.

\begin{theorem}[Curvature correction and change of sign]\label{thm:curvature-profile}
There is a smooth function $\mathcal R_{X,Y}$ on $Y\setminus Z_Y$
such that
\begin{equation}\label{eq:curvature-limit}
 (p-1)\widehat\kappa_p\longrightarrow\mathcal R_{X,Y}
 \quad\text{in }C^\infty_{\loc}(Y\setminus Z_Y).
\end{equation}
In the terminal natural coordinate above it is
\begin{equation}\label{eq:curvature-profile}
 \mathcal R_{X,Y}
 =-\frac{\cosh(2d)}{2\sinh^2(2d)}
       \left(\Lambda\psi_{uu}+\Lambda^{-1}\psi_{vv}\right).
\end{equation}
At a terminal zero of order $m$, choose the natural coordinate
centred at that zero on a sector, and write $\eta=re^{i\theta}$.
Then
\begin{equation}\label{eq:curvature-sectors}
 \mathcal R_{X,Y}(re^{i\theta})
 =-\frac{2m}{m+2}\coth(2d)\frac{\cos(2\theta)}{r^2}
   +o(r^{-2}).
\end{equation}
Every neighbourhood of a terminal zero consequently contains points
of positive and negative curvature for all sufficiently large finite
$p$. In particular, the intermediate metrics do not remain
nonpositively curved for any nonconformal marked pair.
\end{theorem}
\begin{proof}
Work first on a fixed source patch away from $Z_X$, in a natural
coordinate $\xi=x+iy$ for $\Phi_T^X$. Write
\[
 q_p=\Psi_p=\varphi_p\,d\xi^2,\qquad
 v_p=-\log|\mu_{h_p}|,\qquad
 \ell_p=\log(\omega_p\circ h_p).
\]
The limiting constants are
\[
 v_T=-\log k,\qquad S=\sinh v_T,\qquad C=\cosh v_T,
 \qquad a=\frac{k}{1-k^2}=\frac1{2S}.
\]
We have $\varphi_p\to a$ and $v_p\to v_T$ smoothly on compact
subsets. Theorem~\ref{thm:flat-metric} and the local smooth
convergence of $h_p$ also give
\begin{equation}\label{eq:log-weight-limit}
 \ell_p\longrightarrow\ell_T=\log(r_T\circ h_T)
 \quad\text{locally smoothly},\qquad
 |\Phi_T^Y|=r_T\sigma_Y.
\end{equation}

Put $F(v)=\log\coth v$, $S_p=\sinh v_p$ and $C_p=\cosh v_p$.
The definition of $\omega_p$ gives the exact identity
\[
 \ell_p=(p-1)F(v_p)-\log c_p.
\]
Since $F'=-1/(\sinh v\cosh v)$ and
$F''=(\cosh^2v+\sinh^2v)/(\sinh^2v\cosh^2v)$,
differentiation gives
\[
 \Delta_\xi v_p
 =-\frac{S_pC_p}{p-1}\Delta_\xi\ell_p
  +\frac{S_pC_p(C_p^2+S_p^2)}{(p-1)^2}
                                      |\nabla_\xi\ell_p|^2.
\]
The natural coordinate for $q_p$ is conformal to $\xi$, so
\eqref{eq:effective-curvature} reads
\[
 \widehat\kappa_p\circ h_p
 =-\frac{\Delta_\xi v_p}{4|\varphi_p|S_p}.
\]
Consequently
\begin{equation}\label{eq:scaled-curvature-exact}
 (p-1)\widehat\kappa_p\circ h_p
 =\frac{C_p}{4|\varphi_p|}
 \left(\Delta_\xi\ell_p-
       \frac{C_p^2+S_p^2}{p-1}|\nabla_\xi\ell_p|^2\right).
\end{equation}
All factors converge smoothly on compact subsets, and the last
term tends to zero. Thus the limit is $(C/(4a))\Delta_\xi\ell_T$.
This step needs no rate of convergence for $h_p$ or $\omega_p$.

By \eqref{eq:unit-affine}, $\ell_T=-\psi\circ h_T$ and
\[
 \Delta_\xi\ell_T
 =-\left(\Lambda\psi_{uu}+\Lambda^{-1}\psi_{vv}\right)
       \circ h_T.
\]
Moreover $C/(4a)=SC/2=\cosh(2d)/(2\sinh^2(2d))$.
Composing with the locally smoothly converging inverses $f_p$
proves \eqref{eq:curvature-limit}--\eqref{eq:curvature-profile}
on the fixed target. Compact containment away from $Z_X$ and
$Z_Y$ follows from uniform convergence of the maps.

At a zero of order $m$, choose an ordinary holomorphic coordinate
with $\Phi_T^Y=z^m\,dz^2$ and write
$\sigma_Y=s(z)|dz|^2$, where $s$ is smooth and positive.
On a sector the centred natural coordinate is
\[
 \eta=\frac{2}{m+2}z^{(m+2)/2}.
\]
Writing $b=2m/(m+2)$ and $\delta=2/(m+2)$, we obtain
\[
 \psi(\eta)=-b\log|\eta|+\text{constant}
                         +\log s(z(\eta)).
\]
The second derivatives of the last term are
$O(r^{\delta-2})=o(r^{-2})$ on sectors. Therefore
\[
 \Lambda\psi_{uu}+\Lambda^{-1}\psi_{vv}
 =b(\Lambda-\Lambda^{-1})\frac{\cos(2\theta)}{r^2}
   +o(r^{-2}).
\]
Using $\Lambda-\Lambda^{-1}=2\sinh(2d)$ proves
\eqref{eq:curvature-sectors}. The profile is positive along
sufficiently short vertical rays and negative along horizontal
rays. Choose fixed points in these sectors before letting $p$
tend to infinity; \eqref{eq:curvature-limit} transfers their signs
to $\widehat\kappa_p$. Finally, every nonzero quadratic
differential on a closed genus-$g$ surface has $4g-4>0$ zeros.
\end{proof}

In the ordinary coordinate $z$, the leading angular factor is
$\cos((m+2)\arg z)$, up to the choice of angular origin.
Thus the profile has $m+2$ positive and $m+2$ negative sectors,
corresponding to the vertical and horizontal prongs. This describes
fixed regions away from the terminal zeros; it is not a uniform
description down to the moving finite-exponent zero cores, where
\eqref{eq:negative-at-zero} applies.

\begin{remark}[An invariant form of the profile]\label{rem:profile-form}
In the terminal natural coordinate, $r_T=1/\rho=e^{-\psi}$. Since
$\sigma_Y$ has curvature $-1$, $\psi_{uu}+\psi_{vv}=2e^{\psi}$, and
$\psi_{uu}-\psi_{vv}=4\operatorname{Re}\partial_\eta^2\psi$. Writing
$\Lambda^{\pm1}=\cosh2d\pm\sinh2d$ in \eqref{eq:curvature-profile}
gives
\begin{equation}\label{eq:profile-invariant}
 \mathcal R_{X,Y}=-\frac{\coth^2(2d)}{r_T}
 -2\coth(2d)\operatorname{Re}\bigl(\partial_\eta^2\log\rho\bigr).
\end{equation}
The first term is negative and isotropic. The change of sign comes
only from the second term, and \eqref{eq:curvature-sectors} is read
off from $\partial_\eta^2\log\rho\sim b/(2\eta^2)$ with $b=2m/(m+2)$.
\end{remark}

\subsection{Curvature charges and the transition exponent}
\begin{corollary}\label{cor:curvature-charge}
Let $D\subset Y$ be a fixed smoothly bounded topological disk with
$\partial D\cap Z_Y=\varnothing$. Then
\begin{equation}\label{eq:curvature-charge}
 \lim_{p\to\infty}\int_D\widehat\kappa_p\,d\widehat\sigma_p
 =-\pi\sum_{z\in D}\operatorname{ord}_z\Phi_T^Y.
\end{equation}
\end{corollary}
\begin{proof}
Gauss--Bonnet expresses the left integral as $2\pi$ minus the
positively oriented boundary geodesic-curvature integral. The
metrics converge smoothly on a collar of $\partial D$, so these
boundary integrals converge. The limiting flat metric has cone
angle $(m+2)\pi$ at a zero of order $m$. Applying Gauss--Bonnet
after excising small circles about the cone points gives limiting
boundary integral $2\pi+\pi\sum_{z\in D}m_z$, as required.
\end{proof}

The total curvature is always $2\pi\chi(Y)=-A$. Formula
\eqref{eq:curvature-charge} identifies the limiting signed charges;
no bound on the total variation of the curvature measures, or weak
convergence of those signed measures, is asserted here.

For $X\ne Y$ define
\begin{equation}\label{eq:transition-exponent}
 p_{\rm pos}(X,Y)
 =\inf\{p>1:\max_Y\widehat\kappa_p>0\}.
\end{equation}
The finite-exponent negativity and
Theorem~\ref{thm:curvature-profile} show that
$1<p_{\rm pos}(X,Y)<\infty$.
This number and the profile $\mathcal R_{X,Y}$ are invariant under
simultaneous change of marking, with the profile transported to
the corresponding target surface. Moreover,
\begin{equation}\label{eq:transition-diagonal}
 p_{\rm pos}(X,Y)\longrightarrow\infty
 \quad\text{as }(X,Y)\longrightarrow(X_0,X_0),\quad X\ne Y.
\end{equation}
Indeed, for every finite $P$, the conformal metrics have strictly
negative curvature uniformly for $1\leq p\leq P$. Smooth
parameter dependence and compactness give the same sign for all
pairs sufficiently close to $(X_0,X_0)$ on this exponent interval.
No monotonicity of the curvature sign, or continuity of
$p_{\rm pos}$ off the diagonal, is claimed.

\subsection{Entropy and the minimum energy}\label{sec:entropy}
We record an entropy reformulation of the minimum-energy
differentiation formula established in Part I
\cite[Section 5]{MYI}. Part I also proves monotonicity of the
area-normalised root energy by H\"older's inequality. The formula
below identifies its derivative and gives strict monotonicity
off the diagonal.

For fixed $X,Y$ set
\begin{equation}\label{eq:entropy-data}
 R_p=\left(\frac{G_p}{A}\right)^{1/p},\qquad
 d\nu_p=\frac{\IK_{f_p}^{p}}{G_p}\,d\sigma_Y,
 \qquad d\lambda_Y=\frac{d\sigma_Y}{A}.
\end{equation}
Both $\nu_p$ and $\lambda_Y$ are probability measures; $\nu_p$
is the measure already used in Section~\ref{sec:joint}.
For probability measures define the relative entropy by
\[
 D_{\rm KL}(\nu\Vert\lambda)
 =\int\log\left(\frac{d\nu}{d\lambda}\right)\,d\nu
\]
when the displayed integral is defined. All densities here are
smooth and positive for finite $p$.

\begin{proposition}[Entropy identity]\label{prop:entropy}
For every finite $p$, with a right derivative at $p=1$,
\begin{equation}\label{eq:entropy-speed}
 \frac{d}{dp}\log R_p
 =\frac1{p^2}D_{\rm KL}(\nu_p\Vert\lambda_Y).
\end{equation}
The derivative is strictly positive if $X\ne Y$, and vanishes
identically if $X=Y$. Furthermore,
\begin{equation}\label{eq:entropy-integral}
 \int_1^\infty\frac{D_{\rm KL}(\nu_p\Vert\lambda_Y)}{p^2}\,dp
 =\log\frac{\cosh(2d_T(X,Y))}{G_1(X,Y)/A}.
\end{equation}
\end{proposition}
\begin{proof}
The envelope identity from Part I is
\[
 G_p'=\int_Y\IK_{f_p}^{p}\log\IK_{f_p}\,d\sigma_Y.
\]
Its justification uses smooth dependence of $f_p$ and stationarity
at fixed exponent, so the term arising from the variation of the
minimiser vanishes. Since
$d\nu_p/d\lambda_Y=A\IK_{f_p}^{p}/G_p$, we have
\[
 D_{\rm KL}(\nu_p\Vert\lambda_Y)
 =p\frac{G_p'}{G_p}-\log(G_p/A).
\]
Differentiating $\log R_p=p^{-1}\log(G_p/A)$ proves
\eqref{eq:entropy-speed}.

Relative entropy is nonnegative, with equality precisely when
the two probability densities agree. Equality here would force
$\IK_{f_p}$ to be constant. If $X\ne Y$, the nonzero differential
$\Theta_p$ has a zero, and the Ahlfors--Hopf identity gives
$\IK_{h_p}=1$ there. Constant distortion would therefore be one
everywhere, contradicting nonconformality. If $X=Y$, then
$G_p=A$ and $\nu_p=\lambda_Y$.

Integrate \eqref{eq:entropy-speed} from $1$ to a finite $P$ and
then use $R_P\to M=\cosh(2d_T(X,Y))$. This gives
\eqref{eq:entropy-integral} without interchanging a derivative
and the infinite-exponent limit.
\end{proof}

For a fixed nonconformal pair, the probability measures themselves
converge in total variation to the terminal unit flat area:
\begin{equation}\label{eq:entropy-measure-limit}
 \nu_p\longrightarrow |\Phi_T^Y|.
\end{equation}
Indeed their densities relative to $d\sigma_Y$ are
$\IK_{f_p}\omega_p/G_p^{1/p}$. Away from $Z_Y$ these converge
to $Mr_T/M=r_T$, and both the densities and $r_T$ have integral
one. The same dominated-minimum argument as in
\eqref{eq:flat-global} proves their $L^1$ convergence.

\begin{proposition}[Entropy limit and the rate of convergence]
\label{prop:entropy-limit}
Let $X\ne Y$. As $p\to\infty$,
\begin{equation}\label{eq:entropy-limit}
 D_{\rm KL}(\nu_p\Vert\lambda_Y)\longrightarrow
 D_\infty:=D_{\rm KL}\bigl(|\Phi_T^Y|\,\big\Vert\,\lambda_Y\bigr)
 =\int_Yr_T\log(A\,r_T)\,d\sigma_Y\in(0,\infty),
\end{equation}
and
\begin{equation}\label{eq:rate}
 \log R_p=\log M-\frac{D_\infty}{p}+o\Bigl(\frac1p\Bigr).
\end{equation}
\end{proposition}
\begin{proof}
The density of $\nu_p$ with respect to $\sigma_Y$ is
$n_p=\IK_{f_p}\omega_p/E_p$. By \eqref{eq:basic-squeeze} and
Proposition~\ref{prop:bounded-density} it is bounded uniformly in
$p\geq2$, and it converges to $r_T$ almost everywhere. The function
$t\mapsto t\log(At)$ is continuous on bounded subsets of
$[0,\infty)$, so dominated convergence gives
\eqref{eq:entropy-limit}. The limit is finite because $r_T$ is
bounded, and positive because $r_T$ vanishes at the zeros of
$\Phi_T^Y$ and is therefore not the constant $1/A$. Integrating
\eqref{eq:entropy-speed} from $p$ to infinity and using
$R_p\to M$,
\[
 \log M-\log R_p
 =\int_p^\infty\frac{D_{\rm KL}(\nu_s\Vert\lambda_Y)}{s^2}\,ds
 =\frac{D_\infty}{p}+o\Bigl(\frac1p\Bigr).
\]
\end{proof}

Thus the area-normalised mean distortion $R_p$ of the $L^p$
minimiser tends to the extremal distortion $M$ from below at the
exact rate $1/p$, with a constant given by the relative entropy of
the Teichm\"uller flat area with respect to hyperbolic area. 

\begin{corollary}[Area normalisation and the maximising values]
\label{cor:GR-rate}
Fix $X\ne Y$, and put
\[
 H_T=\int_Yr_T\log r_T\,d\sigma_Y=D_\infty-\log A,
 \qquad
 \mathfrak a_p=\int_Y\omega_p\,d\sigma_Y,
 \qquad
 s_p=\mathfrak r_X(\omega_p)=\frac{E_p}{\mathfrak a_p}.
\]
Then
\begin{equation}\label{eq:optimal-area-rate}
 \mathfrak a_p=1-\frac{H_T}{p-1}+o\Bigl(\frac1p\Bigr),
\end{equation}
and the area-normalised Gerstenhaber--Rauch values satisfy
\begin{equation}\label{eq:GR-value-rate}
 0\leq\log M-\log s_p=o\Bigl(\frac1p\Bigr).
\end{equation}
Thus the first-order entropy term in the root energy cancels when
one divides by the area of the optimal metric.
\end{corollary}
\begin{proof}
The formula for $s_p$ was proved in Corollary~\ref{cor:GR}.
By Proposition~\ref{prop:bounded-density}, there is a constant $B$
such that $0<\omega_p\leq B$ for $p\geq2$. Set
$\delta_p=1/(p-1)$. For $0\leq t\leq B$ and
$0\leq\varepsilon\leq1$, Taylor's formula in the exponent gives
\[
 t^{1+\varepsilon}=t+\varepsilon t\log t+O(\varepsilon^2),
\]
with a remainder uniform in $t$. Indeed, the second derivative in
the exponent is $t^{1+\theta}(\log t)^2$, uniformly bounded for
$0\leq t\leq B$ and $0\leq\theta\leq1$: on $0<t\leq1$ it is at
most $t(\log t)^2$, which tends to zero at $0$, and on $1\leq t\leq B$
it is bounded by compactness. At $t=0$ we use the continuous
extensions of $t\log t$ and $t(\log t)^2$ by zero.

Since $p'=1+\delta_p$ and
$\int_Y\omega_p^{p'}\,d\sigma_Y=1$, integration yields
\[
 1=\mathfrak a_p+\delta_p\int_Y\omega_p\log\omega_p\,d\sigma_Y
       +O(\delta_p^2).
\]
The densities converge almost everywhere to $r_T$ and remain
uniformly bounded. The continuous function $t\mapsto t\log t$ is
bounded on $[0,B]$, so dominated convergence gives
\[
 \int_Y\omega_p\log\omega_p\,d\sigma_Y\longrightarrow H_T.
\]
This proves \eqref{eq:optimal-area-rate}, and consequently
$\log \mathfrak a_p=-H_T/p+o(1/p)$. On the other hand,
$E_p=A^{1/p}R_p$ and Proposition~\ref{prop:entropy-limit} give
\[
 \log E_p=\log M+\frac{\log A-D_\infty}{p}
                  +o\Bigl(\frac1p\Bigr)
          =\log M-\frac{H_T}{p}+o\Bigl(\frac1p\Bigr).
\]
Subtracting $\log \mathfrak a_p$ proves the asymptotic statement in
\eqref{eq:GR-value-rate}; its nonnegativity follows from
$s_p\leq M$ in Corollary~\ref{cor:GR}.
\end{proof}

\begin{corollary}[The first distortion correction]
\label{cor:distortion-profile}
For a fixed nonconformal pair $X,Y$, with $H_T$ as above,
\begin{equation}\label{eq:distortion-profile}
 \begin{split}
 p\log\frac{\IK_{f_p}}{M}&\longrightarrow\log r_T-H_T,\\
 p\left(\frac{\IK_{f_p}}{M}-1\right)&\longrightarrow\log r_T-H_T
 \end{split}
 \qquad\text{in }C^\infty_{\loc}(Y\setminus Z_Y).
\end{equation}
\end{corollary}
\begin{proof}
The definition of the optimal density gives the exact identity
\[
 \log\IK_{f_p}=\log E_p+\frac{\log\omega_p}{p-1}.
\]
The preceding proof shows that
$p(\log E_p-\log M)\to-H_T$. By
Theorem~\ref{thm:flat-metric}, $\omega_p\to r_T$ locally smoothly
off $Z_Y$. Since $r_T>0$ there, their logarithms have the same
convergence. Therefore
\[
 a_p:=p\log\frac{\IK_{f_p}}M
 =p(\log E_p-\log M)+\frac{p}{p-1}\log\omega_p
 \longrightarrow\log r_T-H_T
\]
in every local smooth norm. Finally,
\[
 p\left(\frac{\IK_{f_p}}M-1\right)
 =a_p\int_0^1e^{t a_p/p}\,dt.
\]
On each compact subset of $Y\setminus Z_Y$, the integral converges
to $1$ in every smooth norm, because $a_p$ is bounded in those norms.
This proves the second limit. No assertion is made at the terminal
zeros, where $\log r_T$ is singular.
\end{proof}

Together with Corollary~\ref{cor:GR} and
Theorem~\ref{thm:flat-metric}, the root-energy asymptotic and
Corollary~\ref{cor:GR-rate} complete the proof of
Corollary~\ref{cor:intro-GR}.

\section{Generating functions, transport and questions}\label{sec:questions}
This section records the structures on $\Teich\times\Teich$ and on
$T^*\Teich$ that follow formally from Theorem~\ref{thm:main} and
Theorem~\ref{thm:energy-gradient}, explains what happens to them at
$p=\infty$, and collects open problems.

\subsection{The geometry of the cost \texorpdfstring{$E_p$}{Ep}}
For finite $p$ the map $\mathcal C_p$ of
\eqref{eq:product-coordinates} is a diffeomorphism and
$\mathcal C_p^*\vartheta=-\tfrac14d_XE_p$. Thus $E_p$ is a generating
function, and the general theory of generating functions applies.
Write $\mathsf H_p=D_XD_YE_p$ for the mixed Hessian, a bilinear form
on $T_X\Teich\times T_Y\Teich$ which is defined without choosing a
connection. All exterior derivatives below are on $\Teich\times\Teich$
with $p$ fixed.

\begin{proposition}[Product symplectic form and neutral metric]
\label{prop:product-geometry}
For $1\leq p<\infty$, the form
\begin{equation}\label{eq:product-symplectic}
 \Omega_p:=\mathcal C_p^*\Omega
 =\tfrac14d(d_XE_p)
 =-\tfrac14\sum_{i,j}
       \frac{\partial^2 E_p}{\partial x^i\partial y^j}
          \,dx^i\wedge dy^j
\end{equation}
is an exact symplectic form on $\Teich\times\Teich$, and both factor
foliations are Lagrangian. If $J(u,v)=(u,-v)$ is the product
involution, then
\begin{equation}\label{eq:product-neutral-metric}
 \mathbf g_p(U,V):=\Omega_p(JU,V)
 =-\tfrac14\bigl(\mathsf H_p(u,v')+\mathsf H_p(u',v)\bigr),\qquad
 U=(u,v),\quad V=(u',v'),
\end{equation}
is a smooth pseudo-Riemannian metric of signature $(n,n)$, where
$n=6g-6$, and the factor distributions are null. These structures
vary smoothly with finite $p$ and are invariant under the diagonal
action of the mapping class group. If $\delta(X)=(X,X)$ is the
diagonal embedding, then
\begin{equation}\label{eq:product-diagonal-WP}
 \delta^*\mathbf g_p=2A^{1/p-1}g_{\rm WP}.
\end{equation}
\end{proposition}
\begin{proof}
Since $\Omega=-d\vartheta$, differentiating
$\mathcal C_p^*\vartheta=-d_XE_p/4$ proves
\eqref{eq:product-symplectic}; the $dx^i\wedge dx^j$ terms vanish by
symmetry of the pure source Hessian. Nondegeneracy follows from
Theorem~\ref{thm:nondegenerate}, which says that $\mathsf H_p$ is
nondegenerate, or directly from the diffeomorphism $\mathcal C_p$.
The slices with $Y$ fixed map to the graphs $\mathcal L_{p,Y}$, and
those with $X$ fixed map to cotangent fibres, so both are Lagrangian.
Formula \eqref{eq:product-neutral-metric} is symmetric with matrix
$-\frac14\bigl(\begin{smallmatrix}0&\mathsf H_p\\
\mathsf H_p^{\mathsf T}&0\end{smallmatrix}\bigr)$; an invertible mixed
block gives signature $(n,n)$ and makes each factor null. Invariance
follows from the equivariance
$\Psi_p(aX,aY)=a_\#\Psi_p(X,Y)$ for $a\in\Mod$, a consequence of
uniqueness of the minimisers. Finally, differentiating
\eqref{eq:root-first-variation} in $Y$ and applying
Corollary~\ref{cor:diagonal-derivative} gives
$\mathsf H_p(\mu,\nu)=-4A^{1/p-1}g_{\rm WP}(\mu,\nu)$ on the diagonal,
and \eqref{eq:product-diagonal-WP} follows with $U=(\mu,\mu)$,
$V=(\nu,\nu)$.
\end{proof}

For the area-normalised energy $R_p=A^{-1/p}E_p$ the diagonal
restriction is $\frac2Ag_{\rm WP}$, independent of the exponent. The
two transverse Lagrangian foliations and $\Omega_p$ form a
bi-Lagrangian structure, equivalently, with $J$ and $\mathbf g_p$, a
para-K\"ahler structure; see \cite[Section 2.2]{LS}. This is also the
pseudo-Riemannian structure that Kim and McCann \cite{KM} attach to a
cost function in optimal transportation. In that language,
Theorem~\ref{thm:main} says that the cost $E_p$ on
$\Teich\times\Teich$ satisfies the twist condition in the variable
$X$ and is non-degenerate. With the convention
$-D_XE_p(X,\exp_X^{E_p}(\xi))=\xi$, its cost-exponential satisfies
\[
 (\Psi_p^X)^{-1}(q)=\exp_X^{E_p}(4q).
\]
Our metric $\mathbf g_p$ is one half of the pseudo-metric assigned
to $E_p$ in \cite{KM}. Its unnormalised curvature expression on a
mixed plane, spanned by $(u,0)$ and $(0,v)$, is therefore one half
of their cross-curvature, with the same sign. Here unnormalised
means that the curvature tensor is evaluated on these four vectors
without dividing by the squared area of the plane. Weak
Ma--Trudinger--Wang regularity, or A3w, requires nonnegativity only
when
\[
 D_XD_YE_p(u,v)=0,
\]
equivalently when $(u,v)$ is null for $\mathbf g_p$.
Nonnegative cross-curvature on all mixed pairs is a stronger
condition; see \cite[Definition~2.3]{KM}.
These structures exist for every function on the product
with injective source derivative and nondegenerate mixed Hessian;
what is specific to $E_p$ is the content of
Sections~\ref{sec:harmonic-metrics}--\ref{sec:midpoints}. No
identification with other bi-Lagrangian structures of
Teichm\"uller theory is asserted.

\subsection{Transport between the coordinates}\label{sec:transport}
For $p,r\in[1,\infty]$, define
\begin{equation}\label{eq:transport}
 \mathcal U_{r,p}(X,q)=
 \left(X,\Psi_r^X\bigl((\Psi_p^X)^{-1}(q)\bigr)\right),
 \qquad\mathcal U_{r,p}=\mathcal C_r\circ\mathcal C_p^{-1}.
\end{equation}

\begin{corollary}\label{cor:transport}
The maps $\mathcal U_{r,p}:\Q\to\Q$ are fibre-preserving
homeomorphisms, jointly continuous in $(r,p,X,q)$. They fix the
zero section, commute with the action of the mapping class group, and
satisfy
\[
 \mathcal U_{p,p}=\id,\qquad
 \mathcal U_{s,r}\circ\mathcal U_{r,p}=\mathcal U_{s,p},
 \qquad
 \mathcal U_{r,p}^{-1}=\mathcal U_{p,r}.
\]
For finite $p,r$ they are smooth diffeomorphisms, jointly smooth in
$(r,p,X,q)$ with one-sided smoothness at $1$, and
\begin{equation}\label{eq:transport-lagrangians}
 \mathcal U_{r,p}(\mathcal L_{p,Y})=\mathcal L_{r,Y},
 \qquad
 D_{\rm vert}\mathcal U_{r,p}\big|_{(X,0)}=A^{1/r-1/p}\operatorname{Id}.
\end{equation}
\end{corollary}
\begin{proof}
Joint continuity follows from \eqref{eq:total-map} and its
continuous inverse, and the identities by cancelling the intermediate
coordinate maps. The zero differential corresponds to $Y=X$ at every
exponent. The smooth assertions follow from the smooth
parameter-dependent inverse in Theorem~\ref{thm:main}, the first
identity in \eqref{eq:transport-lagrangians} from the definition of
the graphs, and the second from
Corollary~\ref{cor:diagonal-derivative}.
\end{proof}

Thus $\mathcal U_{p,1}$, $1\leq p\leq\infty$, is an isotopy from the
identity to the homeomorphism $\mathcal U_{\infty,1}$ which carries
Wolf's harmonic coordinates to the Teichm\"uller coordinates and the
exact Lagrangian graphs $\mathcal L_{1,Y}$ to the graphs
$\mathcal L_{\infty,Y}$. It does not preserve the canonical
symplectic form. Indeed, a smooth symplectomorphism of $T^*\Teich$
covering the identity of the base and fixing the zero section is the
identity: in local cotangent coordinates it is
$(x,q)\mapsto(x,F(x,q))$, preservation of
$\sum_idx^i\wedge dq_i$ forces $D_qF=I$, hence $F=q+\alpha(x)$ with
$d\alpha=0$, and $\alpha=0$ on the zero section. Since $A>1$, the
second identity in \eqref{eq:transport-lagrangians} shows that every
transport between distinct finite exponents is different from the
identity. The precise relation is
$\mathcal C_p^*(\mathcal U_{r,p}^*\Omega)=\Omega_r$.

\subsection{The endpoint \texorpdfstring{$p=\infty$}{p = infinity}}
At $p=\infty$ the coordinate map $\mathcal C_\infty$ is a
homeomorphism, and by Proposition~\ref{prop:earle} the graphs
$\mathcal L_{\infty,Y}$ are still graphs of exact one-forms, with
primitive $-\frac14\cosh(2d_T(\,\cdot\,,Y))$. Smoothness is lost in
two ways.

On the diagonal, Corollary~\ref{cor:critical} gives, for a tangent
vector $\mu$ at $Y$ and surfaces $X_\varepsilon$ with
$\frac{d}{d\varepsilon}X_\varepsilon=\mu$ at $X_0=Y$,
\begin{equation}\label{eq:diagonal-expansions}
 R_p(X_\varepsilon,Y)=1+\frac2A\|\mu\|_{\rm WP}^2\,\varepsilon^2
   +o(\varepsilon^2)\quad(p<\infty),
 \qquad
 R_\infty(X_\varepsilon,Y)=1+2\|\mu\|_T^2\,\varepsilon^2
   +o(\varepsilon^2),
\end{equation}
where $\|\mu\|_T$ is the Teichm\"uller norm. Monotonicity of $R_p$ in
$p$ is, at this order, Linch's inequality
$\|\mu\|_{\rm WP}^2\leq A\|\mu\|_T^2$ \cite{Linch}. The limits
$p\to\infty$ and $X\to Y$ therefore do not commute at second order.
Since the Teichm\"uller norm is not induced by an inner product
\cite{Royden}, the function $E_\infty(\,\cdot\,,Y)$ is not of class
$C^2$ at $Y$. Consequently $\mathcal C_\infty$ is not of class $C^1$
in any neighbourhood of the diagonal, and $\mathcal U_{\infty,p}$ is
not of class $C^1$ in any neighbourhood of the zero section, for any
finite $p$.

Off the diagonal the Teichm\"uller distance is of class $C^2$ by a
theorem of Rees \cite{Rees1}, but not $C^{2+\varepsilon}$ in general
\cite{Rees2}. Thus $\Psi_\infty$ is $C^1$ there and in general no
better, the form $\Omega_\infty=\mathcal C_\infty^*\Omega$ is a
continuous closed two-form given by the mixed second derivatives of
$\cosh(2d_T)$, and its nondegeneracy is equivalent to the
invertibility of the derivative of Teichm\"uller's map
$Y\mapsto\Psi_\infty(X,Y)$. We do not know whether this holds. In
summary, the harmonic and the Teichm\"uller pictures are related by
the canonical homeomorphism $\mathcal U_{\infty,1}$, which intertwines
the two families of Lagrangian graphs, but not by a diffeomorphism;
the canonical objects that vary well with the exponent are the
optimal metrics, the midpoints $\midp_p$ and the minimal maps $m_p$.

The expansions \eqref{eq:diagonal-expansions} suggest the scale at
which the two regimes meet. For a map with small Beltrami coefficient
$\varepsilon\nu$ we have
$\IK^p=\exp(2p\varepsilon^2|\nu|^2+O(p\varepsilon^4))$, so the $L^p$
problem near the diagonal sees more than the $L^2$ norm of $\nu$
only when $p\varepsilon^2$ is of order one. Formally, for
$\mathsf t=p\varepsilon^2$ fixed and $\varepsilon\to0$,
\begin{equation}\label{eq:double-scaling}
 \log R_p(X_\varepsilon,Y)
 =2\varepsilon^2\Lambda_{\mathsf t}(\mu)+o(\varepsilon^2),
 \qquad
 \Lambda_{\mathsf t}(\mu)=\frac1{2\mathsf t}\log\min_{\nu\sim\mu}
 \frac1A\int_Ye^{2\mathsf t|\nu|^2}\,d\sigma_Y ,
\end{equation}
the minimum being over Beltrami differentials infinitesimally
equivalent to $\mu$. The functional $\Lambda_{\mathsf t}$
interpolates between $\|\mu\|_{\rm WP}^2/A$ as $\mathsf t\to0$ and
$\|\mu\|_T^2$ as $\mathsf t\to\infty$, and its minimiser
$\nu_{\mathsf t}$ satisfies
$e^{2\mathsf t|\nu|^2}\rho_Y\overline\nu\,dz^2\in Q(Y)$, an
infinitesimal problem of exponential type as in \cite{MY3}. We have
not justified \eqref{eq:double-scaling}. With
\eqref{eq:conformal-curvature} it leads to the following prediction
for the growth rate left open in \eqref{eq:transition-diagonal}.

\begin{conjecture}\label{conj:transition}
As $X\to Y$, the transition exponent satisfies
$p_{\rm pos}(X,Y)\asymp d_T(X,Y)^{-2}$. More precisely,
$\varepsilon^2p_{\rm pos}(X_\varepsilon,Y)$ converges to the least
$\mathsf t>0$ for which
$1+\mathsf t\,\Delta_{\sigma_Y}|\nu_{\mathsf t}|^2$ vanishes somewhere
on $Y$.
\end{conjecture}

\subsection{Degeneration}\label{sec:degeneration}
For each $p$ the homeomorphism $\Psi_p^X:\Teich\to Q(X)$ compactifies
$\Teich$ by the sphere of rays of $Q(X)$. At $p=1$ this is Thurston's
compactification, by a theorem of Wolf \cite{Wolf}: along the ray
$Y_t=(\Psi_1^X)^{-1}(tq)$ the hyperbolic surfaces converge to the
projective class of the vertical foliation $\cF_v(q)$. At $p=\infty$
the rays are Teichm\"uller rays and the compactification is
Teichm\"uller's, which is different \cite{Ke}. If the vertical
trajectories of $q$ are closed, with cylinders of heights $H_i$
around core curves $\gamma_i$, so that $\cF_v(q)=\sum_iH_i\gamma_i$,
then by Masur's theorem \cite{Mas} the Teichm\"uller ray converges in
Thurston's compactification to the barycentre
$[\gamma_1+\dots+\gamma_k]$, whatever the heights.

For $1<p<\infty$ the results of Section~\ref{sec:collar} point to
the second behaviour. By \eqref{eq:ray-lower}, along
$Y_t=(\Psi_p^X)^{-1}(tq)$ no closed geodesic is shorter than a
constant multiple of $t^{-p'}$, and the collar--cylinder model
suggests that the core curves are pinched at exactly this rate,
$\ell_{Y_t}(\gamma_i)\asymp t^{-p'}$, with the heights entering only
the constants. For harmonic maps, in contrast, the same model gives
$\log(1/\ell_{Y_t}(\gamma_i))\sim H_i\sqrt t$, in accordance with
Wolf's theorem: the weights of the limiting foliation are the
limiting ratios of these logarithms.

\begin{conjecture}\label{conj:compactification}
Let $1<p<\infty$ and let $q\in Q(X)$ have closed vertical
trajectories with core curves $\gamma_1,\dots,\gamma_k$. Then
$(\Psi_p^X)^{-1}(tq)$ converges to $[\gamma_1+\dots+\gamma_k]$ in
Thurston's compactification as $t\to\infty$. In particular, among the
compactifications of $\Teich$ by the rays of $\Psi_p^X$,
$1\leq p\leq\infty$, only the harmonic one is Thurston's.
\end{conjecture}

Two things are missing for a proof. The first is an upper bound for
$\ell_{Y_t}(\gamma_i)$ matching \eqref{eq:ray-lower}; this should
follow from the comparison principle of
Remark~\ref{rem:multiplier-free}, with the one-dimensional solutions
of Section~\ref{sec:collar} that blow up on the boundary of a
cylinder as barriers. The second is control of the complement of the
collars: that no other curve becomes short and that the twists about
the $\gamma_i$ remain bounded relative to $\log t$. The decomposition
\eqref{eq:decomposition} bounds the area of the conformal part by
$A^{1/p}$ uniformly along a ray, which is a natural starting point.

\subsection{Further questions}
The strict Levi estimate and the nondegenerate midpoint theorem
settle the finite-exponent questions of strict plurisubharmonicity
and smooth midpoint dependence. The following questions remain.
\begin{enumerate}
\item[\textup{(1)}] What are the optimal quantitative lower bounds for
 the Levi form in \eqref{eq:levi}, particularly as $p\to\infty$ or
 the pair degenerates?
\item[\textup{(2)}] Is there an intrinsic characterisation of the
 minimal maps $m_p$ on $Y_1\times Y_2$ for $1<p<\infty$?
\item[\textup{(3)}] What is the sign of the cross-curvature of
 $\mathbf g_p$? The restriction of the area-normalised metric to the
 diagonal is $\frac2Ag_{\rm WP}$ for every finite $p$, so the
 dependence on $p$ records geometry beyond this restriction; the
 second fundamental form of the diagonal is another accessible
 invariant.
\item[\textup{(4)}] Describe the rescaled geometry of
 $\widehat\sigma_p$ near the terminal zeros, where a negatively
 curved core coexists with the alternating signs of the outer
 profile. Formula \eqref{eq:curvature-limit} controls fixed compact
 sets away from those zeros, but does not determine the shrinking
 spatial scale of the core.
\item[\textup{(5)}] Is $\Omega_\infty$ nondegenerate off the diagonal?
 Are the coordinate maps differentiable in the parameter at
 $p=\infty$?
\item[\textup{(6)}] Prove Conjectures~\ref{conj:transition}
 and~\ref{conj:compactification}.
\end{enumerate}

\end{document}